\documentclass[11pt]{article}
\usepackage[a4paper,margin=3cm]{geometry}
\usepackage{amsmath,amssymb,amsfonts,amsthm}
\usepackage[authoryear,round]{natbib}
\usepackage{bibunits}
\usepackage{booktabs}
\usepackage{tikz}

\usepackage{color}   
\usepackage[usenames,dvipsnames]{xcolor}

\usepackage{hyperref}
\defaultbibliographystyle{plainnat}
\defaultbibliography{Paper}

\makeatletter
\AddToHook{env/bibunit/begin}{%
  \edef\@extra@b@citeb{.bu\number\numexpr\@bibunitauxcnt+1\relax}%
  \let\@extra@binfo\@extra@b@citeb
}
\makeatother
\hypersetup{colorlinks=true,
citecolor=Bittersweet,
linkcolor=Bittersweet,
urlcolor=Bittersweet
}

\newsavebox\sbsBoxA \newsavebox\sbsBoxB
\newlength\sbsWA    \newlength\sbsWB

\usepackage{enumitem}

\numberwithin{equation}{section}
\newtheorem{theorem}{Theorem}[section]
\newtheorem{proposition}[theorem]{Proposition}
\newtheorem{corollary}[theorem]{Corollary}
\newtheorem{lemma}[theorem]{Lemma}
\theoremstyle{definition}
\newtheorem{definition}[theorem]{Definition}
\theoremstyle{remark}

\newcommand{\R}{\mathbb R}
\newcommand{\Z}{\mathbb Z}
\newcommand{\M}{\mathcal M}
\newcommand{\HH}{\mathcal H}
\newcommand{\Sph}{\mathbb S}
\newcommand{\RP}{\mathbb {RP}}
\newcommand{\Hyp}{\mathbb H}
\newcommand{\Ddai}{D_{\mathrm{free}}}
\newcommand{\Danch}{D_{\mathrm{anch}}}

\newcommand{\dd}{\,\mathrm d}
\DeclareMathOperator{\Exp}{Exp}
\DeclareMathOperator{\Log}{Log}
\DeclareMathOperator{\Cut}{Cut}
\DeclareMathOperator{\argmax}{arg\,max}

\DeclareMathOperator{\arccosh}{arccosh}
\newcommand{\Ang}{\mathcal A}
\DeclareMathOperator{\tr}{tr}
\DeclareMathOperator{\supp}{supp}
\DeclareMathOperator{\Sympp}{Sym^+}
\DeclareMathOperator{\diag}{diag}

\newif\ifmain
\newif\ifsupp
\maintrue
\supptrue

\title{Halfspace Depth on Metric Spaces: Axioms and Geometry}
\author{Ga\"etan Louvet and Davy Paindaveine\thanks{Address for correspondence: Davy Paindaveine, Universit\'e libre de Bruxelles, ECARES--CP114/04, 50 Avenue F.\,D. Roosevelt, B-1050 Brussels, Belgium. Email: \href{mailto:Davy.Paindaveine@ulb.be}{Davy.Paindaveine@ulb.be}.}\\[6pt] \normalsize ECARES and Department of Mathematics, Universit\'e libre de Bruxelles}
\date{}

\begin{document}
\ifmain
\begin{bibunit}
\maketitle

\begin{abstract}
We formulate construction-independent analogues of the classical depth axioms for data in general metric spaces, relying on notions of angular symmetry and Pareto betweenness that require neither a linear nor a geodesic structure. We show that free-site metric halfspace depth may assign zero depth to the unique midpoint of two arbitrarily close, equally weighted observations. This motivates the study of anchored halfspace depth, in which one of the two sites defining a metric halfspace is fixed at the point whose depth is evaluated. We establish maximality at angular centers on uniquely geodesic Polish spaces and on complete connected Riemannian manifolds without boundary; on the latter, anchored depth at an angular center equals $1/2$ whenever the distribution has no atom at that center. Among such Riemannian manifolds, agreement of anchored and free-site depths for all equally weighted two-point distributions characterizes, up to rescaling, Euclidean spaces, round spheres, and real hyperbolic spaces; on these spaces, agreement holds for every probability distribution. A localization principle yields monotonicity and exact computational reductions in more general geometries. We establish bounds of order $n^{-1/2}$ for the expected uniform error of sample anchored depth, uniformly over distributions on several object spaces, and derive a sharp lower bound for an addition breakdown point that remains meaningful on bounded spaces. Applications to conformal prediction for sleep profiles on the flat torus and to robust assessment of measurement variability in crystal orientation data illustrate the statistical relevance of anchoring.
\end{abstract}
\noindent\textit{Keywords:} Angular symmetry; betweenness; halfspace depth; manifolds; metric spaces; object data; statistical depth.

\section{Introduction}
\label{sec:introduction}

A statistical depth assigns to each point a nonnegative value measuring its centrality relative to a probability distribution. It thereby provides a center-outward ordering without selecting a preferred coordinate system or direction. Deepest points play the role of multivariate medians, upper depth regions describe central portions of the distribution, and empirical depth rankings support visualization, classification, hypothesis testing, and outlier detection. In Euclidean spaces, the axiomatic framework of \citet{ZuoSerfling2000} formalizes this notion of centrality through ($P_1$) affine invariance, ($P_2$) maximality at a center of symmetry, ($P_3$) monotonicity on halflines originating from a deepest point, and ($P_4$) vanishing at infinity. Tukey's halfspace depth \citep{Tukey1975} is the canonical example satisfying these requirements.

For object data, the observations may instead be directions, axes, rotations, covariance matrices, shapes, trees, or other objects taking values in a non-Euclidean space; see, for instance, \citet{MarronAlonso2014}. In such problems, the choice of geometry is part of the statistical formulation, and treating the objects as Euclidean vectors may distort that geometry. This has motivated several notions of depth defined directly on metric spaces, possibly equipped with additional geometric structure, including metric halfspace, metric Oja, lens, spatial, and spherical depths \citep{CholaquidisEtAl2023,DaiLopezPintado2023,FraimanEtAl2019,GeenensEtAl2023,Virta2026,ZamanifarizhandiVirta2026}. These proposals rely on different geometric notions of centrality. An essential question is therefore not only how to construct a depth on an object space, but also how to assess whether its deepest points and upper level sets reflect the geometry of the distribution.

We take as our starting point the metric halfspace depth of \citet{DaiLopezPintado2023}. For a Borel probability measure $P$ on the metric space~$(\M,d)$, this depth is
\begin{equation}
 \Ddai(x;P)
 =
 \inf_{\substack{x'\ne x''\\x\in H_{x',x''}}}
 P[H_{x',x''}]
 ,
\label{eq:free}
\end{equation}
where
$
H_{x',x''}
 :=
 \{y\in\M:d(y,x')\leq d(y,x'')\}$ 
 is the closed two-site Voronoi cell associated to~$x',x''\in\M$. We refer to \eqref{eq:free} as the \emph{free-site halfspace depth}: both sites may vary freely, subject only to the requirement that their cell contains the point $x$ whose depth is being evaluated. 
In $\R^d$ with the Euclidean distance, $H_{x',x''}$ is the closed halfspace that contains~$x'$ and whose boundary hyperplane is  the bisector of $x'$ and $x''$. Conversely, every closed Euclidean halfspace is given by~$H_{x',x''}$ for some~$x',x''$. On $\R^d$, the free-site halfspace depth thus reduces to the \citet{Tukey1975} halfspace depth. On $\Sph^d=\{x\in\R^{d+1}:\|x\|^2=\langle x, x\rangle=1\}$, it similarly reduces to the angular halfspace depth of \citet{LiuSingh1992}.

In some metric spaces, however, a two-point configuration reveals a failure of the resulting centrality. Consider the real projective plane $\RP^2=\Sph^2/\{u\sim-u\}$, equipped with its usual distance
$
d([u],[v])=\arccos|\langle u, v\rangle|
$, which is the natural space for axial data. For orthonormal vectors $e_1,e_2,e_3$ in $\R^3$, let
\begin{equation}
 \theta=[e_1],
 \quad
 y_\pm=[(\cos r)e_1\pm(\sin r)e_2],
 \quad
P_r=\tfrac12\delta_{y_-}+\tfrac12\delta_{y_+},
 \quad
 \textrm{ with }
 \
 0<r<\frac{\pi}{4}
.
\label{eq:axial-example}
\end{equation}
Then, $\theta$ is the midpoint of the unique minimizing geodesic between~$y_-$ and~$y_+$, but
\begin{equation}
 0
 =
 \Ddai(\theta;P_r)
 <
\Ddai(y_-;P_r)=\Ddai(y_+;P_r)=\frac12
.
\label{eq:axial-motivation}
\end{equation}
Thus, the unambiguous intrinsic midpoint~$\theta$ is less deep than~$y_-$ and~$y_+$, even when these are arbitrarily close (note that~$d(y_-,y_+)=2r$). The same phenomenon occurs on the flat torus $\mathbb T^2=\mathbb R^2/\mathbb Z^2$, equipped with the quotient distance $d(u+\mathbb Z^2,v+\mathbb Z^2)=\min_{k\in\mathbb Z^2}\|u-v-k\|$. Figure~\ref{fig:free-site-halfspaces} shows, in each space, how the freedom to move both sites produces a cell~$H_{x',x''}$ containing the midpoint~$\theta$ while excluding both~$y_\pm$.


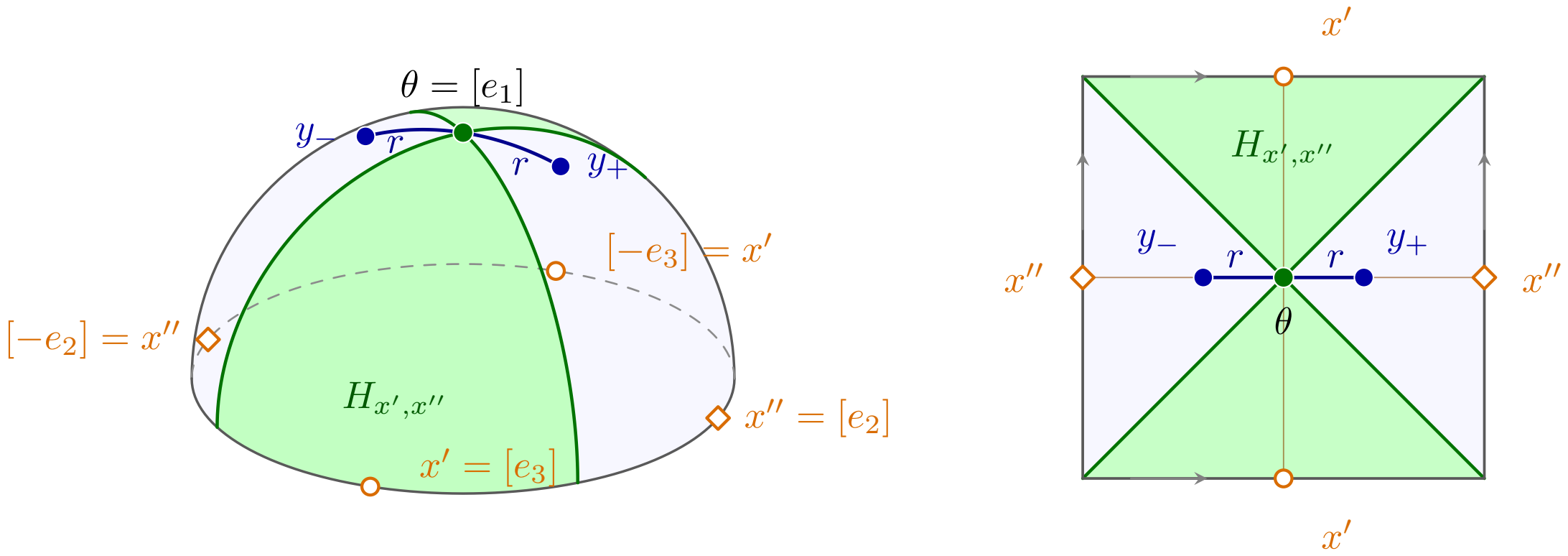
\begin{figure}[htbp]
\centering
\def\figUnitLeft{2.5cm}    
\def\figUnitRight{3.7cm}   
\def\figSpaceLeft{0pt}     
\def\figSpaceGap{2em}      
\def\figSpaceRight{0pt}    
\hspace*{\figSpaceLeft}%
\begin{tikzpicture}[
  x=\figUnitLeft,y=\figUnitLeft,
  baseline=(current bounding box.center),
  line cap=round,line join=round,
  font=\small
]
\pgfmathsetmacro{\rpTilt}{25}
\pgfmathsetmacro{\rpRotation}{20}
\pgfmathsetmacro{\rpSinTilt}{sin(\rpTilt)}
\pgfmathsetmacro{\rpCosTilt}{cos(\rpTilt)}
\pgfmathsetmacro{\rpSinRotation}{sin(\rpRotation)}
\pgfmathsetmacro{\rpCosRotation}{cos(\rpRotation)}
\pgfmathsetmacro{\rpR}{22.5} 

\pgfmathsetmacro{\rpFrontRight}{45+\rpRotation}
\pgfmathsetmacro{\rpFrontLeft}{135+\rpRotation}
\pgfmathsetmacro{\rpRearLeft}{225+\rpRotation}
\pgfmathsetmacro{\rpRearRight}{315+\rpRotation}

\pgfmathsetmacro{\rpRearLeftLatitude}{
  atan(-\rpCosTilt*sin(\rpRearLeft)/\rpSinTilt)}
\pgfmathsetmacro{\rpRearRightLatitude}{
  atan(-\rpCosTilt*sin(\rpRearRight)/\rpSinTilt)}

\pgfmathsetmacro{\rpRearLeftX}{
  cos(\rpRearLeftLatitude)*cos(\rpRearLeft)}
\pgfmathsetmacro{\rpRearLeftY}{
  \rpCosTilt*sin(\rpRearLeftLatitude)
  -\rpSinTilt*cos(\rpRearLeftLatitude)*sin(\rpRearLeft)}

\pgfmathsetmacro{\rpRearRightX}{
  cos(\rpRearRightLatitude)*cos(\rpRearRight)}
\pgfmathsetmacro{\rpRearRightY}{
  \rpCosTilt*sin(\rpRearRightLatitude)
  -\rpSinTilt*cos(\rpRearRightLatitude)*sin(\rpRearRight)}

\pgfmathsetmacro{\rpRearLeftAngle}{
  180+atan(\rpRearLeftY/\rpRearLeftX)}
\pgfmathsetmacro{\rpRearRightAngle}{
  atan(\rpRearRightY/\rpRearRightX)}

\coordinate (north) at (0,\rpCosTilt);

\coordinate (yplus) at
 ({sin(\rpR)*\rpCosRotation},
  {\rpCosTilt*cos(\rpR)
   -\rpSinTilt*sin(\rpR)*\rpSinRotation});

\coordinate (yminus) at
 ({-sin(\rpR)*\rpCosRotation},
  {\rpCosTilt*cos(\rpR)
   +\rpSinTilt*sin(\rpR)*\rpSinRotation});

\coordinate (xprime) at
 ({cos(90+\rpRotation)},
  {-\rpSinTilt*sin(90+\rpRotation)});

\coordinate (xprimeAnti) at
 ({cos(270+\rpRotation)},
  {-\rpSinTilt*sin(270+\rpRotation)});

\coordinate (xsecond) at
 ({cos(\rpRotation)},
  {-\rpSinTilt*sin(\rpRotation)});

\coordinate (xsecondAnti) at
 ({cos(180+\rpRotation)},
  {-\rpSinTilt*sin(180+\rpRotation)});

\fill[blue!3] (1,0)
 plot[domain=0:180,variable=\p,samples=81]
   ({cos(\p)},{sin(\p)})
 plot[domain=180:360,variable=\p,samples=81]
   ({cos(\p)},{\rpSinTilt*sin(\p)})
 -- cycle;

\fill[green!18]
 (north)
 -- plot[
      domain=90:\rpRearLeftLatitude,
      variable=\l,
      samples=61
    ]
 ({cos(\l)*cos(\rpRearLeft)},
  {\rpCosTilt*sin(\l)
   -\rpSinTilt*cos(\l)*sin(\rpRearLeft)})
 -- plot[domain=0:1,variable=\t,samples=61]
 ({cos(\rpRearLeftAngle
       -\t*(\rpRearLeftAngle-\rpRearRightAngle))},
  {sin(\rpRearLeftAngle
       -\t*(\rpRearLeftAngle-\rpRearRightAngle))})
 -- plot[
      domain=\rpRearRightLatitude:90,
      variable=\l,
      samples=61
    ]
 ({cos(\l)*cos(\rpRearRight)},
  {\rpCosTilt*sin(\l)
   -\rpSinTilt*cos(\l)*sin(\rpRearRight)})
 -- cycle;

\fill[green!24]
 (north)
 -- plot[domain=90:0,variable=\l,samples=61]
 ({cos(\l)*cos(\rpFrontLeft)},
  {\rpCosTilt*sin(\l)
   -\rpSinTilt*cos(\l)*sin(\rpFrontLeft)})
 -- plot[
      domain=\rpFrontLeft:\rpFrontRight,
      variable=\p,
      samples=61
    ]
 ({cos(\p)},{-\rpSinTilt*sin(\p)})
 -- plot[domain=0:90,variable=\l,samples=61]
 ({cos(\l)*cos(\rpFrontRight)},
  {\rpCosTilt*sin(\l)
   -\rpSinTilt*cos(\l)*sin(\rpFrontRight)})
 -- cycle;

\draw[black!65,line width=.65pt]
 plot[domain=0:180,variable=\p,samples=81]
   ({cos(\p)},{sin(\p)});

\draw[black!65,line width=.65pt]
 plot[domain=180:360,variable=\p,samples=81]
   ({cos(\p)},{\rpSinTilt*sin(\p)});

\draw[black!45,dashed,line width=.5pt]
 plot[domain=0:180,variable=\p,samples=81]
   ({cos(\p)},{\rpSinTilt*sin(\p)});

\draw[green!45!black,line width=.85pt]
 plot[domain=90:0,variable=\l,samples=61]
 ({cos(\l)*cos(\rpFrontLeft)},
  {\rpCosTilt*sin(\l)
   -\rpSinTilt*cos(\l)*sin(\rpFrontLeft)});

\draw[green!45!black,line width=.85pt]
 plot[domain=90:0,variable=\l,samples=61]
 ({cos(\l)*cos(\rpFrontRight)},
  {\rpCosTilt*sin(\l)
   -\rpSinTilt*cos(\l)*sin(\rpFrontRight)});

\draw[green!45!black,line width=.85pt]
 plot[
   domain=90:\rpRearLeftLatitude,
   variable=\l,
   samples=61
 ]
 ({cos(\l)*cos(\rpRearLeft)},
  {\rpCosTilt*sin(\l)
   -\rpSinTilt*cos(\l)*sin(\rpRearLeft)});

\draw[green!45!black,line width=.85pt]
 plot[
   domain=90:\rpRearRightLatitude,
   variable=\l,
   samples=61
 ]
 ({cos(\l)*cos(\rpRearRight)},
  {\rpCosTilt*sin(\l)
   -\rpSinTilt*cos(\l)*sin(\rpRearRight)});

\draw[blue!55!black,line width=.9pt]
 plot[domain=-\rpR:\rpR,variable=\q,samples=61]
 ({sin(\q)*\rpCosRotation},
  {\rpCosTilt*cos(\q)
   -\rpSinTilt*sin(\q)*\rpSinRotation});

\filldraw[
  fill=blue!65!black,
  draw=white,
  line width=.4pt
] (yplus) circle[radius=2.5pt];

\filldraw[
  fill=blue!65!black,
  draw=white,
  line width=.4pt
] (yminus) circle[radius=2.5pt];

\node[right=3pt,text=blue!65!black]
  at (yplus) {$y_+$};

\node[left=3pt,text=blue!65!black]
  at (yminus) {$y_-$};

\node[above right=1pt,text=blue!55!black]
  at ({sin(.3*\rpR)*\rpCosRotation},
      {\rpCosTilt*cos(1.75*\rpR)
       -\rpSinTilt*sin(.3*\rpR)*\rpSinRotation})
  {$r$};

\node[above left=1pt,text=blue!55!black]
  at ({-sin(.4*\rpR)*\rpCosRotation},
      {\rpCosTilt*cos(1.6*\rpR)       +\rpSinTilt*sin(.55*\rpR)*\rpSinRotation})
  {$r$};

\filldraw[
  fill=green!45!black,
  draw=white,
  line width=.4pt
] (north) circle[radius=2.6pt];

\node[above=3pt]
  at (north) {$\theta=[e_1]$};


  
\draw[
  fill=white,
  draw=orange!85!black,
  line width=.8pt
] (xprime) circle[radius=2.2pt];

\draw[
  fill=white,
  draw=orange!85!black,
  line width=.8pt
] (xprimeAnti) circle[radius=2.2pt];

\def\rpXprimeLabelXShift{9pt}
\def\rpXprimeLabelYShift{5pt}
\def\rpXprimeAntiLabelXShift{9pt}
\def\rpXprimeAntiLabelYShift{5pt}

\node[
  anchor=west,
  xshift=\rpXprimeLabelXShift,
  yshift=\rpXprimeLabelYShift,
  text=orange!85!black
] at (xprime) {$x'=[e_3]$};

\node[
  anchor=west,
  xshift=\rpXprimeAntiLabelXShift,
  yshift=\rpXprimeAntiLabelYShift,
  text=orange!85!black
] at (xprimeAnti) {$[-e_3]=x'$};

\node[
  rectangle,
  rotate=45,
  fill=white,
  draw=orange!85!black,
  line width=.8pt,
  inner sep=2.1pt
] at (xsecond) {};

\node[
  rectangle,
  rotate=45,
  fill=white,
  draw=orange!85!black,
  line width=.8pt,
  inner sep=2.1pt
] at (xsecondAnti) {};

\node[right=3pt,text=orange!85!black]
  at (xsecond) {$x''=[e_2]$};

\node[left=3pt,text=orange!85!black]
  at (xsecondAnti) {$[-e_2]=x''$};

\node[text=green!35!black]
  at (-.25,-.08) {$H_{x',x''}$};
\end{tikzpicture}%
\hspace*{\figSpaceGap}%
\begin{tikzpicture}[
  x=\figUnitRight,y=\figUnitRight,
  baseline=(current bounding box.center),
  line cap=round,line join=round,
  font=\small,
  >=stealth
]
\coordinate (theta) at (.5,.5);
\coordinate (yminus) at (.3,.5);
\coordinate (yplus) at (.7,.5);

\coordinate (xprime) at (.5,0);
\coordinate (xprimeRep) at (.5,1);
\coordinate (xsecond) at (0,.5);
\coordinate (xsecondRep) at (1,.5);

\def\torusXpXShift{6pt}
\def\torusXpYShift{-7pt}
\def\torusXpRepXShift{6pt}
\def\torusXpRepYShift{7pt}

\def\torusXsXShift{-6pt}
\def\torusXsYShift{0pt}
\def\torusXsRepXShift{6pt}
\def\torusXsRepYShift{0pt}

\fill[blue!3] (0,0) rectangle (1,1);

\fill[green!22]
  (0,0) -- (theta) -- (1,0) -- cycle;

\fill[green!22]
  (0,1) -- (theta) -- (1,1) -- cycle;

\draw[green!45!black,line width=.85pt]
  (0,0) -- (theta) -- (1,0);

\draw[green!45!black,line width=.85pt]
  (0,1) -- (theta) -- (1,1);

\draw[orange!55!black,line width=.35pt,opacity=.6]
  (xprime) -- (xprimeRep);

\draw[orange!55!black,line width=.35pt,opacity=.6]
  (xsecond) -- (xsecondRep);

\draw[black!65,line width=.7pt]
  (0,0) rectangle (1,1);

\draw[black!50,line width=.5pt,->]
  (.12,0) -- (.31,0);

\draw[black!50,line width=.5pt,->]
  (.12,1) -- (.31,1);

\draw[black!50,line width=.5pt,->]
  (0,.62) -- (0,.81);

\draw[black!50,line width=.5pt,->]
  (1,.62) -- (1,.81);

\draw[blue!55!black,line width=.9pt]
  (yminus) -- (yplus);

\filldraw[
  fill=blue!65!black,
  draw=white,
  line width=.4pt
] (yminus) circle[radius=2.5pt];

\filldraw[
  fill=blue!65!black,
  draw=white,
  line width=.4pt
] (yplus) circle[radius=2.5pt];

\node[above left=2pt,text=blue!65!black]
  at (yminus) {$y_-$};

\node[above right=2pt,text=blue!65!black]
  at (yplus) {$y_+$};

\node[above=2pt,text=blue!55!black]
  at (.38,.47) {$r$};

\node[above=2pt,text=blue!55!black]
  at (.63,.47) {$r$};

\filldraw[
  fill=green!45!black,
  draw=white,
  line width=.4pt
] (theta) circle[radius=2.6pt];

\node[below=4pt]
  at (theta) {$\theta$};

\draw[
  fill=white,
  draw=orange!85!black,
  line width=.8pt
] (xprime) circle[radius=2.2pt];

\draw[
  fill=white,
  draw=orange!85!black,
  line width=.8pt
] (xprimeRep) circle[radius=2.2pt];

\node[
  anchor=north west,
  xshift=\torusXpXShift,
  yshift=\torusXpYShift,
  text=orange!85!black
] at (xprime) {$x'$};

\node[
  anchor=south west,
  xshift=\torusXpRepXShift,
  yshift=\torusXpRepYShift,
  text=orange!85!black
] at (xprimeRep) {$x'$};

\node[
  rectangle,
  rotate=45,
  fill=white,
  draw=orange!85!black,
  line width=.8pt,
  inner sep=2.1pt
] at (xsecond) {};

\node[
  rectangle,
  rotate=45,
  fill=white,
  draw=orange!85!black,
  line width=.8pt,
  inner sep=2.1pt
] at (xsecondRep) {};

\node[
  anchor=east,
  xshift=\torusXsXShift,
  yshift=\torusXsYShift,
  text=orange!85!black
] at (xsecond) {$x''$};

\node[
  anchor=west,
  xshift=\torusXsRepXShift,
  yshift=\torusXsRepYShift,
  text=orange!85!black
] at (xsecondRep) {$x''$};

\node[text=green!35!black]
  at (.5,.82) {$H_{x',x''}$};
\end{tikzpicture}%
\hspace*{\figSpaceRight}

\caption{(Left:) The northern-hemisphere model of~$\RP^2$, with antipodal equatorial points identified and $\theta=[e_1]$ at the north pole. The shaded halfspace~$H_{x',x''}$ corresponds to~$x'=[e_3]$ and $x''=[e_2]$. The observations~$y_\pm$ are drawn with~$r=\tfrac{\pi}{8}$. (Right:) The flat torus $\mathbb T^2=\mathbb R^2/\mathbb Z^2$, represented by the unit square~$[0,1]^2$ with opposite edges identified. The shaded halfspace~$H_{x',x''}$ corresponds to~$x'=[(\tfrac12,0)]$ and~$x''=[(0,\tfrac12)]$, while~$\theta=[(\tfrac12,\tfrac12)]$ and~$y_\pm=[(\tfrac12\pm r,\tfrac12)]$, with~$r=0.2$. In both panels, the blue curve is the unique minimizing geodesic joining~$y_-$ and~$y_+$, with midpoint~$\theta$ and total length~$2r$. For~$P_r=\tfrac12\delta_{y_-}+\tfrac12\delta_{y_+}$, the shaded halfspace yields~$\Ddai(\theta;P_r)=0$, whereas~$\Ddai(y_\pm;P_r)=\tfrac12$, since every halfspace containing~$y_\pm$ has mass at least~$\tfrac12$, with equality for~$H_{y_\pm,y_\mp}$.}
\label{fig:free-site-halfspaces}
\end{figure}


It is worth noting that, despite the undesirable behavior it exhibits in both examples, the free-site depth satisfies the properties formulated in \citet{DaiLopezPintado2023} as extensions to metric spaces of properties $(P_1)$--$(P_4)$ in the axiomatic framework of \citet{ZuoSerfling2000}. This is largely because some of these properties depend on the particular halfspace depth construction. (1) Maximality is required only when there is a unique center of halfspace symmetry, yet being a center of halfspace symmetry is equivalent to having free-site depth at least one half. In both examples above, the midpoint~$\theta$ therefore does not qualify as a center of symmetry, whereas both~$y_-$ and~$y_+$ do, so that the maximality requirement imposes no restriction. (2) Monotonicity is required only under the additional assumption that every metric halfspace intersecting a geodesic segment joining a deepest point to an arbitrary point contains at least one of its endpoints; this assumption fails in both examples above, where the shaded halfspace contains the midpoint of the geodesic joining the deepest points~$y_-$ and~$y_+$ but excludes both endpoints. These considerations illustrate the limitations of using construction-dependent properties to assess whether a depth adequately reflects the intrinsic geometry of the distribution.

This motivates a first objective of the present paper: to formulate desirable properties of depth for object data using only the geometry of the observation space and the distribution, rather than the sets generating a particular candidate depth. The central geometric ingredient is \emph{betweenness}. On an arbitrary metric space, we formalize it through Pareto segments: a point lies between two observations if no other point is weakly closer to both and strictly closer to at least one. On a geodesic space, this Pareto segment coincides with the union of the minimizing geodesics joining the two observations.

We then say that~$P$ is \emph{angularly symmetric} about $\theta$ if two random elements with common marginal distribution $P$ can be coupled so that $\theta$ lies between them almost surely. This definition involves neither halfspaces nor a candidate depth. In Euclidean space, it recovers the usual notion of angular symmetry when~$P$ has no atom at~$\theta$. It can also distinguish between candidate centers that are fixed by the same symmetry transformations. For example, for a non-uniform von Mises--Fisher distribution with modal direction~$\theta$, the modal and antimodal poles determine the same rotational axis, whereas the distribution is angularly symmetric in our sense about $\theta$ and not about $-\theta$. Betweenness therefore distinguishes the pole around which the probability mass is concentrated from its antipode.

On this basis, we propose four desirable properties: ($P_1$) geometric invariance, ($P_2$) maximality at angular centers, ($P_3$) monotonicity along Pareto betweenness, and ($P_4$) vanishing at the periphery. The last property includes a concentration requirement: if a sequence of distributions converges weakly to a point mass, depth must vanish uniformly away from that point. This clause makes the requirement informative on compact spaces, too. Since angular centers and Pareto segments are defined independently of any depth notion, the proposed maximality and monotonicity properties provide common criteria for assessing different depth constructions.

Our second objective is to investigate the depth obtained by \emph{anchoring} one of the two sites at the point whose depth is evaluated, namely
\begin{equation}
\Danch(x;P)
 :=
 \inf_{z\in\M\setminus\{x\}}
 P[H_{x,z}]
 =
 \inf_{z\in\M\setminus\{x\}}
 \mathbb{P}[d(X,x)\leq d(X,z)]
,
\qquad X\sim P.
\label{eq:anchored}
\end{equation}
On~$\R^d$ equipped with the Euclidean distance, this depth also reduces to Tukey's halfspace depth, as shown by \citet{Carrizosa1996}, who briefly suggested its extension to non-Euclidean distances without investigating its statistical properties in that setting. We develop here a systematic theory of the resulting depth for object data, starting with its assessment against the proposed desirable properties. In the two-point examples above, anchoring prevents a halfspace anchored at the midpoint~$\theta$ from excluding both~$y_\pm$: any point on the minimizing geodesic from~$y_-$ to~$y_+$, including~$\theta$, has anchored depth~$1/2$ and is deepest.

The main contributions of the paper are as follows.

\begin{enumerate}
\item[{\rm (i)}] We develop construction-independent desirable properties for depth on metric spaces. The corresponding notions of Pareto betweenness and angular symmetry extend their classical Euclidean counterparts while remaining meaningful without a linear or geodesic structure. The two-point examples above show that these properties discriminate between depth constructions that satisfy the previously available requirements (Section~\ref{sec:P1-P4}).

\item[{\rm (ii)}] We provide a detailed investigation of anchored halfspace depth. It satisfies geometric invariance and peripheral decay on arbitrary metric spaces, including the concentration requirement on compact spaces. Its depth function is upper semicontinuous and, on proper spaces, attains its maximum and has compact positive upper regions. Most importantly, on every complete connected finite-dimensional Riemannian manifold without boundary, and on every uniquely geodesic Polish space, every angular center is deepest. The result gives sharp coupling-dependent bounds and requires no density, moment, or zero-bisector-mass assumption. On Riemannian manifolds, the anchored depth at an angular center is exactly $1/2$ whenever the underlying distribution has no atom at that center (Section~\ref{sec:Danch}).

\item[{\rm (iii)}] We determine how the behavior of anchored depth is governed by the geometry of the observation space. On Euclidean, real hyperbolic, and spherical spaces, anchored and free-site depths agree for every probability distribution and have Pareto-convex upper regions. Conversely, among complete connected Riemannian manifolds without boundary, agreement for all equally weighted two-point distributions already characterizes, up to rescaling, precisely these three model geometries. We also establish a general centerpoint theorem based on Helly numbers and derive explicit centerpoint bounds on the three model spaces. Beyond these geometries, we establish a localization principle that provides sufficient conditions for Pareto-convexity of anchored depth regions and permits exact reductions to classical halfspace depths. We also show through counterexamples that monotonicity need not hold without suitable geometric assumptions (Sections~\ref{secDaiAnch} and~\ref{sec:monotonicity}).

\item[{\rm (iv)}] Anchoring simplifies the computation of sample depth by reducing the optimization over two sites~$x',x''$ to a search over a single challenger~$z$. The localization results yield further computational reductions, allowing exact computation through classical halfspace depth algorithms in suitable coordinates. We establish bounds of order $n^{-1/2}$ for the expected uniform error of sample anchored depth, uniformly over probability distributions on several object spaces. We also derive consistency results for sample medians and depth regions and investigate the asymptotic behavior of depth approximations based on finitely many challengers, including those using the observations themselves (Section~\ref{sec:sample}).

\item[{\rm (v)}] We study the robustness of anchored medians under additive contamination. We bound their maximum bias without any moment, density, or symmetry assumption, and introduce a distance-based addition breakdown point that remains informative on compact spaces. We establish a sharp lower bound for this breakdown point in terms of the maximal and residual depths. When the residual depth vanishes, a maximal depth of at least $1/2$ yields the classical $1/3$ lower bound for depth-based medians. The general bound is shown to be sharp even on spheres (Section~\ref{sec:robustness}).

\item[{\rm (vi)}] Finally, we illustrate the practical relevance of anchoring through two real data applications, both exploiting exact computational reductions to Tukey's halfspace depth. In the first, we consider conformal prediction for sleep profiles on the flat torus, where anchored depth yields the smallest mean prediction region area among the depths considered at the same marginal coverage, whereas fine approximations of free-site depth frequently return the entire torus. In the second, we use anchored depth regions to assess robustly the variability of repeated crystal orientation measurements on~$\mathrm{SO}(3)$, revealing substantial variability near potential grain boundaries even after depth trimming. In contrast, the corresponding trimmed free-site depth regions are empty at most measurement locations (Section~\ref{sec:realdata}).
\end{enumerate}

Proofs are collected in the supplementary material.

For the sake of convenience, we introduce here the notation used throughout the paper. For a set or condition~$A$, $\mathbb{I}[A]$ stands for the indicator function of~$A$. The symbols $\langle\cdot,\cdot\rangle$ and $\|\cdot\|$ stand for the Euclidean inner product and norm. We write $P[A]$ for the probability that a measurable event $A$ occurs. For a point~$x$, $\delta_x$ denotes the Dirac probability measure at $x$. Denoting by~$B_{z,r}$ the ball centered at~$z$ and of radius~$r$, the support of a probability measure $P$ is $\supp(P)=\{z\in\mathcal M : P[B_{z,r}]>0\text{ for every }r>0\}$. If $f$ is a measurable map, then~$f_\#P$ denotes the pushforward of~$P$ under~$f$, and $X\sim P$ means that the random element~$X$ has distribution~$P$. We denote equality in distribution by~$\overset{d}{=}$. Throughout, we assume that the ambient metric space $(\M,d)$
contains at least two points.


\section{Desirable properties for depth on object spaces}
\label{sec:P1-P4}

The maximality and monotonicity requirements discussed in the introduction call for notions of betweenness and symmetry that are defined independently of the depth under consideration. We first introduce the corresponding geometric concepts and then use them to formulate four desirable properties for depth on object spaces.

\subsection{Segments and angular symmetry}

Let $(\M,d)$ be a metric space. We define the \emph{Pareto segment} with endpoints $x,x'\in\M$ as
\begin{equation}
 [x,x']_d:=\{y\in\M:y\textrm{ is Pareto-minimal with respect to }d(x,\cdot)\textrm{ and }d(x',\cdot)\}.
\label{eq:ParetoSegment}
\end{equation}
In other words, $y\in[x,x']_d$ if and only if there is no $z\in\M$ such that $d(x,z)\leq d(x,y)$ and $d(x',z)\leq d(x',y)$, with at least one of these inequalities being strict. The corresponding \emph{metric segment} is
\begin{equation}
 [x,x']^m_d:=\{y\in\M:d(x,x')=d(x,y)+d(y,x')\}.
\label{eq:MetricSegment}
\end{equation}

\begin{proposition}
\label{PropSegments}
Let $(\M,d)$ be a metric space, let $x,x'\in\M$, and put $L=d(x,x')$. Then the following statements hold.
\begin{enumerate}
\item[{\rm (i)}] We have $[x,x']^m_d\subseteq[x,x']_d$.
\item[{\rm (ii)}] If $(\M,d)$ is geodesic, then $[x,x']^m_d=[x,x']_d$. This common segment is the union of the sets $c([0,L])$ over all unit-speed minimizing geodesics $c:[0,L]\to\M$ from $x$ to ~$x'$, and it is path-connected.
\item[{\rm (iii)}] If $(\M,d)$ is uniquely geodesic, then $[x,x']_d=\gamma([0,L])$, where $\gamma:[0,L]\to\M$ is the unique unit-speed minimizing geodesic from $x$ to $x'$. More precisely, every $y\in[x,x']_d$ satisfies $y=\gamma(d(x,y))$; in particular, two points of $[x,x']_d$ at the same distance from~$x$ coincide.
\end{enumerate}
\end{proposition}

The inclusion in Proposition~\ref{PropSegments}(i) may be strict, and outside the geodesic setting neither segment need be path-connected.\footnote{For instance, for $\R^d$ equipped with the metric $d(x,x')=\|x-x'\|^p$, with $0<p<1$, one has $\{x,x'\}=[x,x']^m_d\subsetneq[x,x']_d=\{(1-\lambda)x+\lambda x':\lambda\in[0,1]\}$ whenever $x\neq x'$. For $\R^d$ equipped with the discrete metric $d(x,x')=\mathbb{I}[x\neq x']$, one has $[x,x']^m_d=[x,x']_d=\{x,x'\}$ whenever $x\neq x'$.} On a geodesic space, however, Pareto betweenness coincides with ordinary metric betweenness. In $\R^d$ and in Hadamard manifolds, $[x,x']_d$ is the unique minimizing geodesic segment joining its endpoints. On $\Sph^d$, it is the unique minimizing segment when $x$ and $x'$ are not antipodal, whereas $[x,-x]_d=\Sph^d$.

Pareto segments allow us to introduce the following metric-space version of angular symmetry.

\begin{definition}
\label{def:angular}
Let $(\M,d)$ be a Polish\footnote{A metric space is called Polish if it is separable and complete. This assumption ensures that the event in \eqref{eq:angular-coupling} is measurable in the completion of every coupling $\pi$. Indeed, for fixed $\theta$, the complement of $A_\theta:=\{(x,x')\in\M\times\M:\theta\in[x,x']_d\}$ is the projection onto $\M\times\M$ of the Borel set of triples $(x,x',z)\in\M^3$ such that $d(x,z)\leq d(x,\theta)$ and $d(x',z)\leq d(x',\theta)$, with at least one strict inequality. Hence, $A_\theta^c$ is analytic, so $A_\theta$ is coanalytic and therefore universally measurable. If $\M$ is geodesic, then
$
A_\theta=\{(x,x')\in\M\times\M:d(x,x')=d(x,\theta)+d(\theta,x')\}$,
which is closed by continuity of the distance. In that case, $A_\theta$ is Borel measurable and no completion is needed.} metric space and let $\theta\in\M$. A Borel probability measure $P$ on $(\M,d)$ is \emph{angularly symmetric about $\theta$} if there exists a self-coupling $\pi$ of $P$, that is, a probability measure on $\M\times\M$ with both marginals equal to $P$, such that
\begin{equation}
 \pi[\{(x,x'):\theta\in[x,x']_d\}]=1.
\label{eq:angular-coupling}
\end{equation}
The set of all such centers $\theta$ is denoted by $\Ang(P)$.
\end{definition}

The paired observations in this definition have the same marginal distribution $P$ but are typically dependent. For instance, if $P$ is centrally symmetric about $\theta$ in $\R^d$ and $X\sim P$, then $X':=2\theta-X$ also has distribution $P$, so $(X,X')$ is a self-coupling of $P$ for which $\theta$ is the midpoint of $[X,X']_d$ almost surely. More general dependent couplings are constructed in the proof of the following result, which relates Definition~\ref{def:angular} to familiar forms of angular and rotational symmetry.

\begin{proposition}
\label{prop:angular-symmetry-example}
The following statements hold.
\begin{enumerate}
\item[{\rm (i)}] Let $\M$ be a finite-dimensional Hadamard manifold, let $\theta\in\M$, and let $P$ be a Borel probability measure on $\M$ such that $P[\{\theta\}]=0$. Then, $\theta\in\Ang(P)$ if and only if
$$
-\frac{\Log_\theta(X)}{\|\Log_\theta(X)\|_\theta}\overset{d}{=}\frac{\Log_\theta(X)}{\|\Log_\theta(X)\|_\theta},\qquad X\sim P.
$$
\item[{\rm (ii)}] Let $\M=\Sph^d$, endowed with its geodesic distance, and let $\theta\in\Sph^d$. Let $P$ be the distribution of
$
X=R\theta+\sqrt{1-R^2}\,S$,
where $R=\langle\theta,X\rangle$ stochastically dominates $-R$, $S\in T_\theta\Sph^d$ satisfies $\|S\|_\theta=1$ and $-S\overset{d}{=}S$, and $R$ and $S$ are independent. Then, $\theta\in\Ang(P)$. If, moreover, $-R\not\overset{d}{=}R$, then $-\theta\notin\Ang(P)$.
\end{enumerate}
\end{proposition}

Since $\R^d$ with its Euclidean metric is a finite-dimensional Hadamard manifold and $\Log_\theta(x)=x-\theta$, Proposition~\ref{prop:angular-symmetry-example}(i) recovers the usual notion of angular symmetry from \citet{Liu1990} and \citet{ZuoSerfling2000Symmetry} when $P[\{\theta\}]=0$: in that case, $\theta\in\Ang(P)$ if and only if
$$
-\frac{X-\theta}{\|X-\theta\|}\overset{d}{=}\frac{X-\theta}{\|X-\theta\|}.
$$
When $P[\{\theta\}]>0$, our notion differs from the classical extension considered in \citet{RousseeuwStruyf2004}, which removes the mass at $\theta$ and requires the conditional directional distribution away from $\theta$ to be antipodally symmetric. Our endpoint convention instead allows mass at $\theta$ to balance otherwise unmatched directions. For example, on~$\R$, $P=0.6\delta_0+0.4\delta_1$ is not angularly symmetric about $0$ in the classical sense, since its only nonzero direction from~$0$ is $+1$, but $0\in\Ang(P)$ under Definition~\ref{def:angular}: an admissible coupling assigns masses $0.4$, $0.2$, and $0.4$ to $(1,0)$, $(0,0)$, and $(0,1)$, respectively. On~$\R$, the angular centers in Definition~\ref{def:angular} are precisely the medians of $P$.

Proposition~\ref{prop:angular-symmetry-example}(ii) covers the common case of rotational symmetry on the sphere. To see this, assume for simplicity that $P$ has a density, with respect to Riemannian volume on~$\Sph^d$, proportional to $x\mapsto g(\langle\theta,x\rangle)$, where $g$ is positive, continuous, and nondecreasing on $[-1,1]$. In the tangent-normal decomposition of Proposition~\ref{prop:angular-symmetry-example}(ii), $S$ is then uniformly distributed on the unit sphere of $T_\theta\Sph^d$ and is independent of $R$, while the density of $R$ is proportional to $(1-r^2)^{(d-2)/2}g(r)$. The variable $R$ stochastically dominates $-R$, and therefore $\theta\in\Ang(P)$. If $g(r)>g(-r)$ for some $r\in(0,1]$, then $R\not\overset{d}{=}-R$, so $-\theta\notin\Ang(P)$. In particular, for every non-uniform von Mises--Fisher distribution with modal direction $\theta$, one has $\theta\in\Ang(P)$ but $-\theta\notin\Ang(P)$. The betweenness component of Definition~\ref{def:angular} therefore distinguishes the modal direction from its antipode, even though the two poles determine the same axis of rotational symmetry.

The coupling constructed for the von Mises--Fisher distribution is induced by a deterministic involution, obtained by pairing opposite tangent directions through antithetic radial quantiles, but this involution is not an isometry. More generally, Definition~\ref{def:angular} does not require the coupling to be deterministic or, when it is deterministic, to be induced by an involution. To illustrate this, let $\M$ be the metric tripod obtained by identifying the origins of three copies of $[0,1]$, equipped with the path metric. Denote the common origin by $\theta$ and the three other endpoints by $a_1,a_2,a_3$, and put $P=\frac13\sum_{i=1}^3\delta_{a_i}$. Then, $\pi=\frac16\sum_{i\neq j}\delta_{(a_i,a_j)}$ is a self-coupling of $P$, which makes~$\theta$ an angular symmetry center because the unique minimizing geodesic joining $a_i$ to $a_j$ passes through $\theta$ whenever $i\neq j$. This coupling is not induced by a deterministic map: conditionally on its first coordinate being $a_i$, its second coordinate is uniform over the pair of the other two endpoints. Moreover, any involution preserving $P$ restricts to an involution of $\{a_1,a_2,a_3\}$ and therefore fixes at least one endpoint, $a_i$ say; such an involution cannot induce an admissible coupling, since $\theta\notin[a_i,a_i]_d=\{a_i\}$. In contrast, the cyclic permutation $a_1\mapsto a_2\mapsto a_3\mapsto a_1$ induces an admissible deterministic coupling. Thus, admissible couplings need not be deterministic, and deterministic admissible couplings need not be induced by involutions. This example also illustrates that Definition~\ref{def:angular} applies to geodesic spaces that are not manifolds.


\subsection{Desirable properties}

For a candidate depth $D$, write $R_\alpha(P):=\{x\in\M:D(x;P)\geq\alpha\}$. We propose the following four desirable properties, with $(\M,d)$ assumed Polish for $(P_2)$.

\begin{enumerate}
\item[$(P_1)$] \emph{Geometric invariance.} For every bijective isometry\footnote{A map $f:(\M,d)\to(\mathcal N,e)$ is an isometry if $e(f(x),f(x'))=d(x,x')$ for all $x,x'\in\M$. An isometry is automatically injective and is called a bijective isometry when it is also surjective.} $f:(\M,d)\to(\mathcal N,e)$,
$$
D_{\M}(x;P)=D_{\mathcal N}(f(x);f_\#P).
$$
Multiplication of all distances by a common positive constant leaves depth unchanged. In Euclidean spaces, we retain the stronger classical requirement of invariance under nonsingular affine transformations.
\item[$(P_2)$] \emph{Maximality at angular centers.} Every angular center is deepest:
$$
 \Ang(P)\subseteq\argmax_{x\in\M}D(x;P).
$$
This condition is vacuous when $\Ang(P)$ is empty. 
\item[$(P_3)$] \emph{Monotonicity along betweenness.} If $x_*$ is a deepest point and $w\in[x_*,x]_d$, then
$
D(w;P)\geq D(x;P)$.
Equivalently, every upper region is Pareto-star-shaped about every deepest point: if $x_*$ is deepest and $x\in R_\alpha(P)$, then $[x_*,x]_d\subseteq R_\alpha(P)$.
\item[$(P_4)$] \emph{Vanishing at the periphery.} For every $\mu\in\M$,
$$
\lim_{R\to\infty}\sup_{d(x,\mu)\geq R}D(x;P)=0,
$$
with $\sup\emptyset=0$. In addition, if $P_k$ converges weakly to $\delta_\mu$, then, for every $\varepsilon>0$,
\begin{equation}
 \lim_{k\to\infty}\sup_{d(x,\mu)\geq\varepsilon}D(x;P_k)=0.
\label{eq:concentration-axiom}
\end{equation}
\end{enumerate}


The four properties adapt the classical framework of \citet{ZuoSerfling2000} to object spaces. Properties $(P_1)$--$(P_3)$ provide common geometric requirements for assessing depth notions independently of their particular construction: the transformations considered in $(P_1)$, the angular centers in $(P_2)$, and the Pareto segments in $(P_3)$ are all defined without reference to the depth under consideration. In contrast, the maximality and monotonicity requirements formulated in \citet{DaiLopezPintado2023} depend on the family of metric halfspaces. The two-point examples in the introduction illustrate the additional discriminatory power of our properties $(P_2)$ and $(P_3)$: there, the midpoint~$\theta$ is an angular center (as witnessed by the coupling that pairs each atom with the other one), yet $\Ddai(\theta;P_r)=0<\Ddai(y_\pm;P_r)=1/2$. This violates $(P_2)$ and, since both atoms are deepest points, also $(P_3)$. Finally, the second clause of $(P_4)$ supplements the classical vanishing-at-infinity requirement with a concentration requirement that is informative also on compact spaces.


\section{Basic properties and maximality of anchored halfspace depth}
\label{sec:Danch}

We first establish some basic properties of anchored halfspace depth and then investigate maximality at angular centers.

\subsection{Basic properties}

The anchored halfspace depth in~\eqref{eq:anchored} has a simple preference interpretation: $\Danch(x;P)$ is the infimum, over all challengers~$z\neq x$, of the probability that a random element with distribution~$P$ weakly prefers~$x$ to~$z$, where preference means smaller distance. Since $x\in H_{x,z}$ for every $z\neq x$,
\begin{equation}
 \Ddai(x;P)\leq\Danch(x;P)
 \qquad\textrm{for every }x\in\M.
\label{RelationDaiAnch}
\end{equation}
Equality need not hold, as shown by the examples from the introduction.

The following properties hold without imposing a manifold or geodesic structure.

\begin{proposition}
\label{prop:basic}
For every Borel probability measure $P$ on $\M$, the anchored halfspace depth satisfies $(P_1)$ and $(P_4)$.
\end{proposition}

Invariance under isometries follows because a bijective isometry maps every anchored cell $H_{x,z}$ onto the corresponding cell $H_{f(x),f(z)}$. Invariance under positive rescaling of the distance is immediate, whereas affine invariance in Euclidean spaces follows from the agreement with Tukey's halfspace depth (Theorem~\ref{thm:mainDaiAnch}(ii)).
The peripheral behavior follows from the bound
\begin{equation}
 \Danch(x;P)\leq P[\{y\in\M:d(y,\mu)\geq d(x,\mu)/2\}],
\label{eq:anchored-tail-bound}
\end{equation}
which is valid for every $x\neq\mu$. Indeed, if $y\in H_{x,\mu}$, then $d(y,x)\leq d(y,\mu)$ and hence $d(x,\mu)\leq2d(y,\mu)$. The same bound also yields the concentration clause in $(P_4)$ when $P_k$ converges weakly to a point mass. No moment, density, or zero-bisector-mass assumption is needed. Since $\Ddai(x;P)\leq\Danch(x;P)$, free-site halfspace depth also satisfies $(P_4)$, including its concentration requirement.

Recall that a metric space is \emph{proper} if all its closed bounded subsets are compact. Complete connected finite-dimensional Riemannian manifolds are proper.

\begin{proposition}
\label{prop:UpperSemicontinuity}
Let~$P$ be a Borel probability measure on $\M$. Then,
(i) the function $x\mapsto\Danch(x;P)$ is upper semicontinuous.
(ii) If, moreover, $\M$ is proper, then this function attains its maximum, and the depth region~$R_\alpha(P)=\{x\in\M:\Danch(x;P)\geq\alpha\}$ is compact for every~$\alpha>0$.
\end{proposition}

Thus, on proper metric spaces, anchored deepest points always exist, and anchored depth regions are compact at every positive depth level.

\subsection{Maximality at angular centers}

We turn to $(P_2)$. The following result provides quantitative bounds on anchored depth at and away from an angular center, without requiring uniqueness of the minimizing geodesic between paired observations.

\begin{theorem}
\label{thm:angular-maximality}
Let $\M$ be either a complete connected finite-dimensional Riemannian manifold without boundary or a uniquely geodesic Polish metric space. Let $P$ be a Borel probability measure on $\M$ such that $\Ang(P)\neq\emptyset$. For any $\theta\in\Ang(P)$ and any corresponding self-coupling $\pi$,
\begin{equation}
 \Danch(\theta;P)\geq\frac{1+m_\pi}{2}
 \qquad\textrm{and}\qquad
 \Danch(x;P)\leq\frac{1-m_\pi}{2}
 \quad\textrm{for every }x\neq\theta,
\label{eq:angular-bounds}
\end{equation}
where $m_\pi:=\pi[\{(\theta,\theta)\}]$. Consequently, $\Danch$ satisfies $(P_2)$ on these spaces. If an admissible coupling satisfies $m_\pi>0$, then $\theta$ is the unique deepest point. If $\M$ is a complete connected finite-dimensional Riemannian manifold without boundary and $P[\{\theta\}]=0$, then $\Danch(\theta;P)=1/2$.
\end{theorem}

The lower bound in \eqref{eq:angular-bounds} holds on every metric space. If $\theta\in[y,y']_d$, no challenger can be strictly closer than $\theta$ to both $y$ and $y'$, so at least one member of each coupled pair belongs to every anchored cell $H_{\theta,z}$. A diagonal pair $(\theta,\theta)$ contributes both observations, which yields the additional term $m_\pi/2$. While the upper bound away from $\theta$ requires further geometry, note that Theorem~\ref{thm:angular-maximality} involves no moment, density, support, or zero-bisector-mass assumption.

We always have $m_\pi\leq P[\{\theta\}]$, but equality need not hold because mass at $\theta$ may be paired with a noncentral atom. The distribution $P=0.6\delta_0+0.4\delta_1$ considered in Section~\ref{sec:P1-P4} illustrates this point: for the coupling assigning masses $0.2$, $0.4$, and $0.4$ to $(0,0)$, $(0,1)$, and $(1,0)$, respectively, one has $m_\pi=0.2<P[\{0\}]=0.6$, while
$$
\Danch(0;P)=0.6=\frac{1+m_\pi}{2}<\frac{1+P[\{0\}]}{2}.
$$
Thus, the lower bound in \eqref{eq:angular-bounds} cannot generally be strengthened by replacing $m_\pi$ with $P[\{\theta\}]$. The upper bound is also attained in this example, since $\Danch(1;P)=0.4$. This example illustrates again the distinction, in the presence of an atom at~$\theta$, between our notion of angular symmetry and the classical notion, for which angular symmetry at~$\theta$ implies that the Tukey depth of~$\theta$ is equal to~$(1+P\{\theta\})/2$; see Theorem~1 of~\cite{RousseeuwStruyf2004}.

The equality $\Danch(\theta;P)=1/2$ in the absence of an atom at~$\theta$ thus provides a Riemannian analogue of the classical result on the Tukey depth of an angular symmetry center. This equality does not extend to arbitrary uniquely geodesic spaces. Indeed, for the distribution on the metric tripod considered in Section~\ref{sec:P1-P4}, it is easy to check that $\Danch(\theta;P)=2/3$ and $\Danch(x;P)=1/3$ for every~$x\neq\theta$, although $P[\{\theta\}]=0$.

Propositions~\ref{prop:basic} and \ref{prop:UpperSemicontinuity} show that anchored depth satisfies $(P_1)$ and $(P_4)$ and has well-behaved upper regions under broad conditions, while Theorem~\ref{thm:angular-maximality} establishes $(P_2)$ on large classes of geodesic spaces. Property $(P_3)$ is more sensitive to geometry: it holds universally on the canonical model spaces and under suitable support-localization conditions, but it can fail on other manifolds. The following two sections investigate this geometric dependence.


\section{Canonical model spaces and geometric characterization}
\label{secDaiAnch}

We now consider the Euclidean, spherical, and real hyperbolic spaces. On these canonical model spaces, anchored and free-site halfspace depths agree for every probability distribution. Quite remarkably, among complete connected Riemannian manifolds, these are the only spaces on which such universal agreement holds.

\subsection{Agreement on the canonical model spaces}
\label{secAgreement}

We consider the following three metric spaces.

\begin{enumerate}
\item[{\rm (a)}] \emph{Euclidean space:}  $\M=\R^d$ with $d(y,y')=\|y-y'\|$.
\item[{\rm (b)}] \emph{Spherical space:}  $\M=\Sph^d=\{y\in\R^{d+1}:\|y\|=1\}$ with the geodesic distance $d(y,y')=\arccos\langle y,y'\rangle\in[0,\pi]$.
\item[{\rm (c)}] \emph{Hyperbolic space:}  $\M=\Hyp^d=\{y=(y_0,y_1,\ldots,y_d)\in\R^{d+1}:\langle y,y\rangle_L=-1,\ y_0>0\}$, where
$$
\langle y,y'\rangle_L=-y_0y'_0+\sum_{j=1}^d y_jy'_j
$$
is the Lorentzian bilinear form, equipped with the hyperbolic distance $d(y,y')=\arccosh(-\langle y,y'\rangle_L)$ of constant curvature $-1$ \citep[Chapter~3]{Ratcliffe2019}. Recall that $-\langle y,y'\rangle_L\geq1$ for all $y,y'\in\Hyp^d$.
\end{enumerate}

We then have the following result.

\begin{theorem}
\label{thm:mainDaiAnch}
(i) On each of the spaces $\R^d$, $\Hyp^d$ and $\Sph^d$, one has $\Danch(x;P)=\Ddai(x;P)$ for every $x$ and for every Borel probability measure~$P$ on the corresponding space.
(ii) On~$\R^d$, these depths reduce to the halfspace depth from \cite{Tukey1975}, whereas, on $\Sph^d$, they reduce to the angular halfspace depth from \cite{LiuSingh1992}.
\end{theorem}

The equality holds for arbitrary Borel probability measures, including discrete distributions and distributions charging metric bisectors. Multiplying the distance by a positive constant leaves all metric halfspaces unchanged, so Theorem~\ref{thm:mainDaiAnch} extends to spheres of arbitrary positive constant curvature and hyperbolic spaces of arbitrary negative constant curvature.

\subsection{A geometric characterization of universal agreement}

To establish the converse to Theorem~\ref{thm:mainDaiAnch}, we first provide a complete description of the anchored depth function for equally weighted two-point distributions on geodesic spaces.

\begin{proposition}
\label{prop:two-points}
Let $(\M,d)$ be geodesic and let $P=(\delta_y+\delta_{y'})/2$, with~$y\ne y'$. Then,
(i) $\Danch(x;P)=\tfrac12\mathbb{I}[x\in[y,y']_d]$;
(ii) if $y$ and $y'$ are joined by a unique minimizing geodesic, then~$\Danch$ satisfies~$(P_3)$ at~$P$.
\end{proposition}

We refer to page~\pageref{beomitted} for an example showing that the geodesic assumption cannot be removed in~(i). More importantly, the following theorem shows that universal agreement between the two depths is a highly restrictive geometric property.

\begin{theorem}
\label{thm:characterizationDaiAnch}
Let $(\M,d)$ be a complete connected smooth finite-dimensional Riemannian manifold without boundary and of dimension $d$. Assume that $\Ddai(x;P)=\Danch(x;P)$ for every $x\in\M$ and every Borel probability measure $P$ on $\M$. Then, up to multiplication of the distance by a positive constant, $(\M,d)$ is isometric to $\R^d$, $\Hyp^d$, or $\Sph^d$.
\end{theorem}

Together, Theorems~\ref{thm:mainDaiAnch} and \ref{thm:characterizationDaiAnch} characterize the complete connected Riemannian manifolds on which anchoring never changes metric halfspace depth: up to rescaling, these are precisely the Euclidean, real hyperbolic, and spherical spaces. Interestingly, the assumption in Theorem~\ref{thm:characterizationDaiAnch} can be substantially weakened: inspection of the proof indeed shows that it is enough to require
$
\Ddai\left(x;\frac12(\delta_u+\delta_v)\right)=\Danch\left(x;\frac12(\delta_u+\delta_v)\right)
$
for every $x,u,v\in\M$ with~$u\neq v$. Thus, the geometry of the manifold is already determined by the behavior of the two depths on equally weighted two-point distributions.

\subsection{Convex depth regions and monotonicity}

A depth $D(\cdot;P)$ is called \emph{Pareto-quasi-concave} if
$
D(w;P)\geq\min\{D(x_0;P),D(x_1;P)\}
$
whenever $w\in[x_0,x_1]_d$, or equivalently, if all its upper depth regions are Pareto-convex.

\begin{corollary}
\label{cor:P3models}
On $\R^d$, $\Hyp^d$, and $\Sph^d$, the common depth  $\Danch(\cdot;P)=\Ddai(\cdot;P)$ is Pareto-quasi-concave for every Borel probability measure $P$ on the corresponding space. Consequently, all its upper depth regions are Pareto-convex, and the two depths satisfy $(P_3)$ on all three spaces.
\end{corollary}

Since the three model spaces are geodesic, Proposition~\ref{PropSegments} shows that Pareto-convexity is equivalent here to strong geodesic convexity: an upper depth region contains every minimizing geodesic segment joining any two of its points. The qualification ``every'' is relevant on $\Sph^d$, where antipodal points are joined by multiple minimizing geodesics.

For $\R^d$ and $\Sph^d$, the conclusions of Corollary~\ref{cor:P3models} are essentially known. In Euclidean space, quasi-concavity of Tukey's halfspace depth was established in Proposition~1 of \citet{RousseeuwRuts1999}, while spherical convexity of angular-halfspace-depth regions was recently obtained in Theorem~4 of \citet{NagyLaketa2025}. Corollary~\ref{cor:P3models} additionally provides the corresponding result on real hyperbolic spaces and expresses all three conclusions through the common Pareto-betweenness formulation of $(P_3)$.


\subsection{Centerpoint guarantees via Helly numbers}

Proposition~\ref{prop:UpperSemicontinuity}(ii) ensures that every proper metric space admits an anchored halfspace deepest point, but the result remains silent about the corresponding maximal depth, and the lower bound in Theorem~\ref{thm:angular-maximality} applies for angularly symmetric distributions only. We now give a separate condition providing a lower bound on this maximal depth.
The relevant combinatorial parameter is the Helly number of the class
$
\HH:=\{H_{y,z}:y,z\in\M,\ y\neq z\}
$
 of metric halfspaces, which depends only on the metric space~$(\M,d)$ and not on~$P$.

\begin{definition}
\label{def:hellynum}
The Helly number $h(\M)$ is the smallest positive integer~$h$ such that, for every finite family $H_1,\ldots,H_N\in\HH$, if every subfamily of at most $h$ sets has a nonempty intersection, then $\bigcap_{i=1}^N H_i\neq\emptyset$. If no such finite integer~$h$ exists, then we set $h(\M)=\infty$.
\end{definition}

\begin{proposition}
\label{prop:centerpoint}
Let $(\M,d)$ be a metric space with $h(\M)<\infty$, and let $P$ be a Borel probability measure on $\M$. Assume either that $\M$ is compact or that $\M$ is geodesic and proper. Then,
$
\max_{x\in\M}\Danch(x;P)\geq
1/h(\M).
$
\end{proposition}

Unlike Theorem~\ref{thm:angular-maximality}, Proposition~\ref{prop:centerpoint} requires no symmetry assumption and applies to every Borel probability measure. The geometric assumptions provide the compactness needed to pass from the finite Helly property to the full family of sufficiently large-probability halfspaces. The Helly numbers from Definition~\ref{def:hellynum} can be computed exactly on the three model spaces.

\begin{proposition}
\label{PropHellyNumbers}
Equip $\R^d$, $\Hyp^d$, and $\Sph^d$ with the distances introduced in Section~\ref{secAgreement}. Then,
(i) $h(\R^d)=d+1$,
(ii) $h(\Hyp^d)=d+1$, and
(iii) $h(\Sph^d)=2d+2$.
\end{proposition}

Combining this result with the centerpoint theorem in Proposition~\ref{prop:centerpoint} gives
$$
\max_{x\in\R^d}\Danch(x;P)\geq\frac{1}{d+1},
\quad
\max_{x\in\Hyp^d}\Danch(x;P)\geq\frac{1}{d+1},
\quad
\textrm{and}
\ \
\max_{x\in\Sph^d}\Danch(x;P)\geq\frac{1}{2d+2}
$$
for every Borel probability measure $P$. The first inequality recovers the classical centerpoint theorem for Tukey's halfspace depth; see Lemma~6.3 in \cite{DonohoGasko1992} or Proposition~9 in \cite{RousseeuwRuts1999}.
Note that Helly numbers are unchanged if the distance~$d$ is replaced by $f\circ d$, where $f$ is strictly increasing and $f\circ d$ is again a metric. Indeed, such a transformation leaves every comparison $d(y,x)\leq d(y,z)$, and hence every metric halfspace, unchanged. In particular, the same Helly numbers are obtained for spheres of arbitrary positive constant curvature, real hyperbolic spaces of arbitrary negative constant curvature, and $\Sph^d$ equipped with the chordal distance.


\section{Monotonicity beyond the model spaces}
\label{sec:monotonicity}

Section~\ref{secDaiAnch} established universal agreement of anchored and free-site depths, universal monotonicity along betweenness, and explicit centerpoint bounds on the canonical model spaces. We now investigate conditions under which monotonicity holds beyond these spaces. Rather than imposing geometric conditions on the entire ambient space, we consider distributions supported on subsets with suitable geometry. This is motivated by the fact that object data often concentrate on relatively small subsets, whose geometry may be more tractable than that of the ambient space.

\subsection{The localization principle}
\label{subseclocalizing}

Let $C$ be a nonempty subset of a metric space $(\M,d)$. We say that $C$ is \emph{localizing} if, for every $z\notin C$, there exists $q\in C$ such that
\begin{equation}
\label{eq:domination-convex}
d(y,q)<d(y,z)
\quad\textrm{for every }y\in C.
\end{equation}
Thus, every site outside $C$ is uniformly dominated on $C$ by a site belonging to $C$. For a probability measure $P$ satisfying $P[C]=1$, let $\Danch^C(x;P)$ denote the anchored depth computed in the metric space $(C,d|_{C\times C})$,\footnote{Since $P[C]=1$, the measure $P$ may be regarded as a Borel probability measure on $C$.} so that the competing sites are restricted to $C$.

\begin{proposition}
\label{prop:localization}
Let $(\M,d)$ be a metric space, let $C\subseteq\M$ be nonempty and localizing, and let $P$ be a Borel probability measure on~$\M$ satisfying $P[C]=1$. Then,
(i) with the intrinsic depth on a singleton defined as one\footnote{For $C=\{x\}$, there is no admissible challenger in $C\setminus\{x\}$, and we then set $\Danch^C(x;P):=1$.},
\begin{equation}
\label{eq:localization-general}
\Danch(x;P)
=
\Bigg\{
\begin{array}{ll}
\Danch^C(x;P) & \textrm{if }x\in C \\
0 & \textrm{otherwise};
\end{array}
\end{equation}
(ii)
Pareto segments between points of $C$ are the same whether they are computed in $C$ or in $\M$;
(iii)
if the upper regions of $\Danch^C(\cdot;P)$ are Pareto-convex in $C$, then the upper regions of $\Danch(\cdot;P)$ are Pareto-convex in $\M$, and $\Danch$ satisfies $(P_3)$ at~$P$.
\end{proposition}

The localization identity has two implications that together explain why the ambient space has no effect on the depth ordering. First, points outside~$C$ receive zero depth because each such point has a challenger in~$C$ that is strictly closer to every point in~$C$. Second, when the depth of a point in $C$ is evaluated, every external competitor can be replaced by an internal competitor without increasing the probability of the resulting anchored cell.

The localization condition also has strong geometric consequences. It forces $C$ to be closed and Pareto-convex and, in a geodesic space, strongly geodesically convex (for the sake of completeness, we prove this in~Proposition~\ref{prop:localizing-geometry}). In the canonical model spaces, these necessary conditions are also sufficient.

\begin{proposition}
\label{prop:domination-models}
Let $\cal{X}$ be $\R^k$, $\Hyp^k_\kappa$ with $\kappa<0$, or $\Sph^k_\kappa$ with $\kappa>0$. Then, a nonempty subset $C\subseteq \cal{X}$ is localizing if and only if it is closed and strongly geodesically convex. In the spherical case, any such set is either the whole sphere or is contained in an open hemisphere.
\end{proposition}

If $\M$ is a complete CAT(0) space, then its nonempty localizing subsets are also precisely its closed geodesically convex subsets. Indeed, for such a subset $C$, the metric projection $\pi_C(z)$ satisfies
$
\{d(y,z)\}^2
\geq
\{d(y,\pi_C(z))\}^2+\{d(z,\pi_C(z))\}^2$ for
$y\in C$ and $z\notin C$,
and hence provides the dominating site~$q$ required in~\eqref{eq:domination-convex}.

Combining Propositions~\ref{prop:localization}--\ref{prop:domination-models} with the results of Section~\ref{secDaiAnch} now gives the following transfer principle.

\begin{corollary}
\label{cor:positive}
Let $C$ be a localizing subset of $(\M,d)$ and let $P$ be a Borel probability measure on~$\M$ satisfying $P[C]=1$. Assume that there exists an isometry $\Psi:C\to C'$ onto a closed strongly geodesically convex subset $C'\subseteq \cal{X}$, where~$\cal{X}$ is one of $\R^k$, $\Hyp^k_\kappa$ with $\kappa<0$, or $\Sph^k_\kappa$ with $\kappa>0$. Then, (i) denoting by $\Danch^{\cal{X}}$ the anchored depth computed in~$\cal{X}$, one has
\begin{equation}
\label{eq:model-support-depth}
\Danch(x;P)
=
\Bigg\{
\begin{array}{ll}
\Danch^{\cal{X}}(\Psi(x);\Psi_\#P)
& \textrm{if }x\in C\\
0 & \textrm{otherwise};
\end{array}
\end{equation}
(ii) all upper depth regions of~$P$ are Pareto-convex and $\Danch$ satisfies $(P_3)$ at $P$. 
\end{corollary}

Thus, anchored depth can be computed exactly through the corresponding model-space depth even when the ambient space is not itself a canonical model space. It suffices that the distribution be supported on a localizing subset that is isometric to a closed strongly geodesically convex subset of such a space.

\subsection{Localizing supports in object spaces}

We now apply the localization principle to the projective space, to rectangular flat tori, and to the space of symmetric positive-definite matrices. In each case, the task is geometric: we identify a support~$C$ that is localizing in the ambient  space~$\M$ and is intrinsically isometric to a closed strongly geodesically convex subset~$C'$ of a canonical model space~$\mathcal{X}$. 

\paragraph{Acute-cone supports in projective spaces.}

Equip $\RP^d$ with
$
d([u],[v])
=
\arccos|\langle u,v\rangle|$,
$u,v\in\Sph^d$, and let $p:\Sph^d\to\RP^d:u\mapsto [u]$ be the canonical projection. We then have the following result.

\begin{proposition}
\label{prop:projective-acute}
Let $K\subseteq\R^{d+1}$ be a nonzero $($i.e., $K\neq \{0\})$ closed convex cone that is \emph{strictly acute} in the sense that~$\langle u,v\rangle>0$ for all $u,v\in K\setminus\{0\}$. Put~$C:=p(C')$, with~$C':=K\cap\Sph^d$. Then, $C$ is localizing in $\RP^d$, $C'$ is a closed strongly geodesically convex subset of $\Sph^d$, and $p|_{C'}:C'\to C$, hence also its inverse map~$\Psi:C\to C'$, is a bijective isometry.
\end{proposition}

If~$P$ is supported in such a set~$C$, then it follows that Corollary~\ref{cor:positive} and Theorem~\ref{thm:mainDaiAnch}(ii) identify the ambient anchored depth on~$C$ with the angular halfspace depth of the lifted distribution on~$C'$, and Corollary~\ref{cor:positive} ensures that all upper depth regions are Pareto-convex and that $\Danch$ satisfies $(P_3)$ at $P$. 
In particular, this applies to probability measures~$P$ supported in closed projective balls~$C=\bar{B}_{[u],r}$ of radius~$r<\pi/4$, that are associated with acute cones of the form
$
K_{u,r}
=
\{
v\in\R^{d+1}:
\langle u,v\rangle\geq\|v\|\cos r
\}$. The acute-cone result in Proposition~\ref{prop:projective-acute} actually allows for nonradial supports that are not contained in such a small ball. For instance, for~$d\geq2$, the result applies to probability measures that are supported on
$C_r:=p(K_r\cap\Sph^d)$, 
where 
$
K_r
:=
\big\{
\lambda_0 u_0
+\lambda_1 u_1
+\lambda_2 u_2
:
\lambda_0,\lambda_1,\lambda_2\geq 0
\big\}
$
involves
$
u_k
:=
\big(\cos(\tfrac{2\pi k}{3})\sin r,\sin(\tfrac{2\pi k}{3})\sin r,\cos r,0,\ldots,0\big)$,
$k=0,1,2$,
with $\pi/4<r<\arccos(1/\sqrt3)$. Indeed, then $\langle u_k,u_\ell\rangle=(3(\cos r)^2-1)/2>0$ for $k\neq \ell$, so $K_r$ is strictly acute. The smallest spherical ball containing $u_0,u_1,u_2$ has radius $r>\pi/4$; moreover, their positive pairwise inner products force any lifts lying in a common spherical ball of radius $\pi/4$ to have the same signs. Thus, $C_r$ is not contained in any projective ball of radius~$\pi/4$.

Interestingly, the acute-cone construction admits a converse (Theorem~\ref{thm:projective-characterization}), which shows that the only projective supports for which localization can be combined with a spherical representation are obtained from a strictly acute convex cone as above. Thus, strict acuteness is not merely a convenient sufficient condition for applying our localization device; it describes exactly the projective supports that are both protected from external sites and intrinsically spherical.

\paragraph{Rectangular supports on flat tori.}

With~$L_1,\ldots,L_d>0$, consider the rectangular flat torus
$$
\M=\R^d/\Lambda,
\quad
\
\textrm{ where }
\Lambda=L_1\Z\times\cdots\times L_d\Z
,
$$
equipped with the distance
$
d(p(u),p(v))
=
\min_{\lambda\in\Lambda}\|u-v-\lambda\|$, where $p:\R^d\to\M$ is the quotient map. We have the following result.

\begin{proposition}
\label{prop:torus-box}
Fix $v\in\R^d$, choose $0<r_i<L_i/4$ for $i=1,\ldots,d$, and put
$
C=p(C')
$,
with
$
C'
=
v+\prod_{i=1}^d
\,
[-r_i,r_i]
$.
Then, $C$ is localizing in~$\M$, $C'$ is a closed strongly geodesically convex subset of $\R^d$, and $p|_{C'}:C'\to C$, hence also its inverse map~$\Psi:C\to C'$, is a bijective isometry.
\end{proposition}

Corollary~\ref{cor:positive} therefore immediately gives the following exact reduction. For every Borel probability measure $P$ on~$\M$ satisfying $P[C]=1$,
\begin{equation}
\label{eq:torus-box-Tukey}
\Danch(x;P)
=
\Bigg\{
\begin{array}{ll}
D_T(\Psi(x);\Psi_\#P)
& \textrm{if }x\in C\\
0 & \textrm{otherwise},
\end{array}
\end{equation}
where~$D_T$ denotes the Tukey depth. Consequently, all upper depth regions are Pareto-convex and $\Danch$ satisfies $(P_3)$ at~$P$. The bounds $r_i<L_i/4$ are sharp within this family of boxes (if $r_i=L_i/4$ for some coordinate, then the localization condition fails).


\paragraph{Flat and hyperbolic supports for positive-definite matrices.}

Equip $\Sympp(p)$, $p\geq2$, with the affine-invariant Riemannian distance
\begin{equation}
\label{eq:spd-metric}
d(A,B):=\|\log(A^{-1/2}BA^{-1/2})\|_F,
\end{equation}
where~$\|A\|_F:=\sqrt{{\rm tr}[AA^\top]}$ is the Frobenius norm. Unlike the projective space and flat tori, $\Sympp(p)$ is a Hadamard manifold, which allows for localizing sets that are unbounded. Two examples are as follows. 

\begin{proposition}
\label{prop:spd-flats}
For any nonsingular $p\times p$ matrix~$g$, the set
$
C_g
=
\bigl\{g\diag(e^{s_1},\ldots,e^{s_p})g^\top:\ s\in\R^p
\bigr\}
$ is localizing in $\Sympp(p)$, and the map
$
\Psi:C_g\to\R^p
:
g\diag(e^{s_1},\ldots,e^{s_p})g^\top
\mapsto
s$, 
is a well-defined bijective isometry onto $\R^p$.
\end{proposition}

\begin{proposition}]
\label{prop:spd-det}
For any $s>0$, the set $C_s=\{A\in\Sympp(2):\det A=s\}$ is localizing in $\Sympp(2)$, and there exist a bijection $\Phi:C_s\to\Hyp^2$ and a constant $\lambda>0$ such that $d(A,B)=\lambda d_{\Hyp^2}(\Phi(A),\Phi(B))$ for all $A,B\in C_s$.
\end{proposition}

By Corollary~\ref{cor:positive} and Theorem~\ref{thm:mainDaiAnch}, using the invariance of the halfspaces under positive rescaling of the distance, we obtain
$$
\Danch(A;P)
=
\Bigg\{
\begin{array}{ll}
D_T(\Psi(A);\Psi_\#P)
& \textrm{if }A\in C_g\\
0 & \textrm{otherwise}
\end{array}
$$
and
$$
\Danch(A;P)
=
\Bigg\{
\begin{array}{ll}
\Danch^{\Hyp^2}(\Phi(A);\Phi_\#P)
& \textrm{if }A\in C_s\\
0 & \textrm{otherwise}
,
\end{array}
$$
provided that~$P$ is supported in the corresponding localizing set. Thus, the first reduction is to Tukey's halfspace depth on~$\R^p$, and the second is to the anchored halfspace depth on the hyperbolic plane, and in both cases, all upper depth regions are geodesically convex, and $(P_3)$ holds at~$P$.
The flat supports~$C_g$ arise, for example, when the objects of interest are covariance matrices $A_j=\operatorname{Cov}[X_j]$, where $X_j$ is a random vector describing multivariate measurements in group~$j=1,\ldots,m$. If~$X_j=gZ_j$ for every~$j$, with a common nonsingular matrix~$g$, and each~$Z_j$ has uncorrelated components with positive variances, then $A_j\in C_g$ and $\Psi(A_j)$ records the log-variances of the components of~$Z_j$. When $g$ is orthogonal, this is the \emph{common principal components} model, and these coordinates are the log-eigenvalues of~$A_j$ in the shared eigenbasis. The reduction to Tukey depth thus ranks covariance matrices by how typical their component variances are jointly.
The hyperbolic supports~$C_1$ arise when the statistical target is a bivariate shape matrix, that is, a scatter matrix normalized to have determinant one. Such normalization preserves eigenvalue ratios and principal-axis directions, so that the shape matrix is the parameter of interest in PCA. The hyperbolic halfspace depth therefore ranks the resulting shapes by centrality, accounting jointly for elongation and orientation independently of the overall scale.


\subsection{Beyond localization}
\label{subsecNonlocalizing}

The localizing assumptions above are sufficient conditions under which the anchored depth is monotone along Pareto segments, but they are not necessary. The following result provides an example with full support on the projective space~$\RP^2$.

\begin{proposition}
\label{prop:quadratic-profile}
On $\RP^2$, let~$P$ have density $f([y])=3(\theta^\top y)^2$ relative to the uniform probability measure, with~$\theta,y\in\Sph^2$. Then, (i) for $r=d([\theta],x)$,
\begin{equation}
\label{eq:quadratic-profile}
\Danch(x;P)
=
\left\{
\begin{array}{ll}
\frac12-\frac{\sin(2r)}{\pi} 
& \textrm{if }r\in[0,\frac{\pi}{4}]\\[1mm]
\frac12-\frac1\pi & \textrm{if }r\in(\frac{\pi}{4},\frac{\pi}{2}],
\end{array}
\right.
\end{equation}
so that~$[\theta]$ is the unique deepest point; (ii) every upper depth region is Pareto-convex, so that $(P_3)$ holds at~$P$.
\end{proposition}

The density is positive away from the projective line orthogonal to~$\theta$, so $P$ has full support. Since localizing sets are closed, the only localizing set of full $P$-mass is $\RP^2$ itself, which falls outside the isometry hypothesis of Corollary~\ref{cor:positive}. Further full-support examples on flat tori and projective spaces can be obtained by mixing a law covered by Corollary~\ref{cor:positive} with a fraction $\varepsilon\in(0,1)$ of the uniform law. This mixture then has full support and it can be checked that it preserves the original depth ordering, hence also~$(P_3)$.

Without localization, monotonicity can also fail. This occurs in flat tori, projective spaces, and spaces of positive-definite matrices; see Proposition \ref{prop:P3-failures}, where, in  each of these spaces, we provide a distribution
$
P
=
\frac14 \delta_y+\frac12 \delta_{x_*}+\frac14 \delta_{y'}
$
at which~$(P_3)$ fails. In each case, $(P_2)$ actually holds (with~$x_*$ being an angular symmetry center), which shows that~$(P_2)$ and $(P_3)$ correspond to genuinely different requirements.



\section{Robustness of the anchored median}
\label{sec:robustness}

An \emph{anchored median} of a Borel probability measure~$P$ on~$\M$ is a point of the set
$$
S(P)=\argmax_{x\in\M}\Danch(x;P).
$$
This set is nonempty whenever~$\M$ is proper (Proposition~\ref{prop:UpperSemicontinuity}) or~$P$ is finitely supported (since $\Danch(\cdot\,;P)$ then takes only finitely many values). We study the robustness of these medians under contamination by \emph{adding} mass: for~$\varepsilon\geq0$ and a contaminating probability measure~$Q$, we consider the anchored medians of the finite measure $P+\varepsilon Q$, of total mass~$1+\varepsilon$.\footnote{For finite Borel measures~$\mu$, we set $\Danch(x;\mu)=\inf_{z\neq x}\mu[H_{x,z}]$ and~$S(\mu)=\argmax_{x\in\M}\Danch(x;\mu)$.} The contamination represents a fraction $\eta=\varepsilon/(1+\varepsilon)$ of the total mass, yielding the equivalent mixture parametrization $(1-\eta)P+\eta Q=(P+\varepsilon Q)/(1+\varepsilon)$, which has the same medians as $P+\varepsilon Q$ by positive homogeneity of~$\Danch(x;\cdot)$.

We first quantify how far a given amount of contamination can move an anchored median from the clean median set, and then define the breakdown point through this maximum bias. In contrast with the classical definition, our breakdown point remains meaningful on bounded spaces.

\subsection{Maximum bias}

For $x\in\M$ and a nonempty set $A\subseteq\M$, we write $d(x,A)=\inf_{a\in A}d(x,a)$.

\begin{definition}
\label{def:maxbias}
Let~$\varepsilon \geq 0$ and $P$ be a Borel probability measure on $\M$ with $S(P)\neq\varnothing$. The \emph{maximum bias} of the anchored median set at~$P$ is
\[
B(\varepsilon;P)
:=
\sup_{Q} \sup_{x\in S(P+\varepsilon Q)}d(x,S(P)),
\]
where the first supremum is over all probability measures $Q$ on $\M$ for which $S(P+\varepsilon Q)\neq \emptyset$.
\end{definition}

The maximum bias measures how far an $\varepsilon$-contaminated median can lie from the set of original medians. It is nondecreasing in $\varepsilon$ (Lemma~\ref{lem:bias-max}). The following result provides two upper bounds on~$B(\varepsilon;P)$.

\begin{theorem}
\label{thm:maxbias}
Let $P$ be a Borel probability measure on $\M$ with $S(P)\neq\varnothing$, and let $0\leq\varepsilon<m_P:=\max_{x\in\M} \Danch(x;P)$. Put
$
r_\varepsilon
:=
\sup\big\{d(x,S(P)): x\in R_{m_P-\varepsilon}(P)\big\}
$
and
$$
\rho_\varepsilon
:=
\inf_{\theta\in S(P)} \inf\big\{\rho>0: \mathbb{P}[d(X,\theta)\geq\rho]<m_P-\varepsilon\big\}.
$$
Then, $\rho_\varepsilon$ is finite, and $B(\varepsilon;P)\leq r_\varepsilon\leq2\rho_\varepsilon$.
\end{theorem}

The bound~$r_\varepsilon$ is attained in~$\R^d$, $d\geq 2$. Indeed, for $P$ spherically symmetric about the origin, with a continuous and strictly increasing marginal distribution function $F_1$, we have $r_\varepsilon=F_1^{-1}(\frac12+\varepsilon)$, or equivalently, $F_1^{-1}(\{1+\eta\}/\{2(1-\eta)\})$ in the mixture parametrization. This is exactly the maximum bias of Tukey's median for spherical distributions; see~(28) in \citet{ChenTyler2002}.
The bound~$r_\varepsilon$ is thus sharp, but it is rarely explicit. In contrast, the bound $2\rho_\varepsilon$ is explicit. When $S(P)=\{\theta\}$, $\rho_\varepsilon$ is the upper $(1-m_P+\varepsilon)$-quantile of the distance $R=d(X,\theta)$, namely $\inf\{r\geq0:F_R(r)>1-m_P+\varepsilon\}$, so that $2\rho_\varepsilon$ depends on $P$ only through~$m_P$ and  the law of $d(X,\theta)$. It shows that the bias remains finite for every $\varepsilon<m_P$, without any moment, density or symmetry assumption. 

\subsection{Breakdown point}

Beyond being nondecreasing in $\varepsilon$, the maximum bias always reaches its largest possible value at every~$\varepsilon\geq1$, with~$B(1;P)=\sup_{z\in\M}d(z,S(P))$ (Lemma~\ref{lem:bias-max}). This is the largest displacement from the original median set permitted by the geometry of~$\M$. Following the distance-based approach of \citet[Section~2]{HeSimpson1992}, we therefore define breakdown through attainment of this largest possible bias.

\begin{definition}
\label{def:breakdown}
Let $P$ be a Borel probability measure on $\M$ with $S(P)\neq\varnothing$. Then, 
\begin{equation}
    \label{BDP}
\mathrm{BP}_{\mathrm{add}}(P)
:=
\inf
\Big\{\frac{\varepsilon}{1+\varepsilon}:
0\leq\varepsilon\leq1
,
\,
B(\varepsilon;P)=B(1;P)\Big\}
\end{equation}
is the \emph{(addition) breakdown point} of~$S(P)$.
\end{definition}

The breakdown point is the smallest contaminated fraction that can move an anchored median as far from the original median set as~$\M$ allows. Since the set in~(\ref{BDP}) is an interval containing $\varepsilon=1$, we have $\mathrm{BP}_{\mathrm{add}}(P)\leq\frac12$, the classical upper bound for addition breakdown points. When $\M$ is unbounded, $S(P)$ is bounded as soon as the maximal depth $m_P$ is positive (see the proof of Theorem~\ref{thm:breakdown} below), in which case $B(1;P)=\infty$, and $\mathrm{BP}_{\mathrm{add}}(P)$ is the classical breakdown point, the smallest contaminated fraction that can carry the median arbitrarily far. When $\M$ is bounded (\emph{e.g.}, $\Sph^d$, $\RP^d$ or a flat torus), the classical breakdown point is trivial, since no estimator can be carried arbitrarily far, whereas $\mathrm{BP}_{\mathrm{add}}(P)$ remains informative. When the anchored median $\theta$ is unique, $B(1;P)=\sup_zd(z,\theta)$ is the diameter of $\M$ on compact homogeneous spaces. On $\Sph^d$, $\mathrm{BP}_{\mathrm{add}}(P)$ is then the smallest contaminated fraction that can bring the unique median~$\theta$ arbitrarily close to its antipode. In this case, $\mathrm{BP}_{\mathrm{add}}(P)$ is the breakdown point of \citet[Section~2]{HeSimpson1992}. 

For an empirical measure $P_n$, adding $\ell\geq1$ arbitrary points $y_1,\ldots,y_\ell$ amounts to taking $\varepsilon=\ell/n$ and $Q=Q_\ell=\ell^{-1}\sum_{j=1}^{\ell}\delta_{y_j}$. Define the corresponding maximum bias by
$$
B_{n,\ell}
:=
\sup_{Q_\ell}
\sup_{x\in S(P_n+\frac{\ell}{n}Q_\ell)}
d(x,S(P_n)),
$$
with $B_{n,0}:=0$. The finite-sample addition breakdown point is
then
$$
\mathrm{BP}_n
:=
\min\left\{
\frac{\ell}{n+\ell}:
\ell\in\{0,\ldots,n\},\,
B_{n,\ell}=B(1;P_n)
\right\}.
$$
Since $B_{n,\ell}\leq B(\frac{\ell}{n};P_n)$, we have $\mathrm{BP}_n\geq\mathrm{BP}_{\mathrm{add}}(P_n)$.\footnote{In particular, every lower bound on $\mathrm{BP}_{\mathrm{add}}(P)$, such as the one in Theorem~\ref{thm:breakdown}, applied with $P=P_n$, is also a lower bound on~$\mathrm{BP}_n$.} Both inequalities may be strict because the finite-sample definition allows only empirical measures based on $\ell$ added observations. When $\M$ is unbounded, $\mathrm{BP}_n$ is the addition breakdown point used by \citet{DonohoGasko1992} for the Tukey median and by \citet{DaiLopezPintado2023} for their metric halfspace median.

When $B(1;P)= \sup_{z\in\M}d(z,S(P))>0$, which excludes $S(P)=\M$, define the \emph{residual depth} of $P$ by
$
D_\infty:=\lim_{\delta\nearrow B(1;P)}\ \sup\big\{\Danch(x;P): d(x,S(P))\geq\delta\big\}
$
(the limit of a nonincreasing function of $\delta$). We then have the following result.

\begin{theorem}
\label{thm:breakdown}
Let $P$ be a Borel probability measure on $\M$ with $S(P)\neq\varnothing$, and assume that $B(1;P)>0$. Then,
\[
\mathrm{BP}_{\mathrm{add}}(P)\geq\frac{m_P-D_\infty}{1+m_P-D_\infty},
\quad \text{ where }\ 
D_\infty\leq\inf_{\theta\in S(P)}
P[d(X,\theta)\geq B(1;P)/2]
.
\]
If $\M$ is unbounded, then this holds with $D_\infty=0$.
\end{theorem}

Breakdown thus requires adding at least mass $m_P-D_\infty$, the gap between the maximal and residual depths under $P$. 
The residual depth $D_\infty$ vanishes on unbounded spaces, and on bounded ones as soon as $P[d(X,\theta)\geq B(1;P)/2]=0$ for some $\theta\in S(P)$. On $\Sph^d$, for instance, this holds when the anchored median $\theta$ is unique and $P$ is supported in the open hemisphere centered at~$\theta$.
In these cases, if $m_P\geq\frac12$, Theorem~\ref{thm:breakdown} gives $\mathrm{BP}_{\mathrm{add}}(P)\geq\frac13$. This recovers the familiar $\frac13$ lower bound for depth-based medians under symmetry, \emph{e.g.}, for the Tukey median under central symmetry \citep{DonohoGasko1992} and for the metric halfspace median under halfspace symmetry \citep[Corollary~1]{DaiLopezPintado2023}. By Theorem~\ref{thm:angular-maximality}, $m_P\geq\frac12$ as soon as $P$ admits an angular center. When $D_\infty>0$, the lower bound is smaller, but it remains positive on compact spaces whenever $S(P)\neq\M$. Indeed, upper semicontinuity (Proposition~\ref{prop:UpperSemicontinuity}) makes $S(P)$ closed, so that $B(1;P)>0$, and the nonempty set $K=\{x\in\M:d(x,S(P))\geq B(1;P)/2\}$ is compact and disjoint from $S(P)$. Upper semicontinuity therefore yields
$$
D_\infty\leq\max_{x\in K}\Danch(x;P)<m_P,
$$
which gives $\mathrm{BP}_{\mathrm{add}}(P)>0$. Thus, the proposed breakdown point remains informative on compact spaces whenever~$S(P)$ is a proper subset of~$\M$.

The lower bound is sharp even on compact spaces. To see this, let $U$ be the uniform probability measure on the unit sphere~$\Sph^d$, and consider
$P=(1-w)U+w\delta_\theta$, with $0<w\leq1$. Every anchored cell is a closed hemisphere and has $U$-probability $1/2$. Every cell anchored at~$\theta$ contains~$\theta$, whereas, for $x\neq\theta$, the cell $H_{x,\theta}$ excludes~$\theta$. Hence,
$$
\Danch(x;P)=
\Bigg\{
\begin{array}{ll}
(1+w)/2 & \textrm{if }x=\theta \\
(1-w)/2 & \textrm{if }x\neq\theta.
\end{array}
$$
Consequently, $S(P)=\{\theta\}$, $B(1;P)=\pi$, $m_P=(1+w)/2$ and $D_\infty=(1-w)/2$, so Theorem~\ref{thm:breakdown} gives $\mathrm{BP}_{\mathrm{add}}(P)\geq w/(1+w)$. Conversely, it is easy to check that for any contamination $\varepsilon Q$ with $\varepsilon<w$, $\theta$ remains the unique median, while
$$
\Danch(x;P+w\delta_{-\theta})=\frac{1+w}{2}
\quad\text{for every }x\in\Sph^d.
$$
In particular, the antipode~$-\theta$ is then a contaminated median of~$P+w\delta_{-\theta}$, so that~$B(w;P)=\pi$ and  $\mathrm{BP}_{\mathrm{add}}(P)=w/(1+w)$. This example also illustrates the role of residual depth: the breakdown point tends to zero as $w\to 0$, although the maximal depth tends to $1/2$.


\section{Sample case}
\label{sec:sample}

Let $X_1,\ldots,X_n$ be observations in $(\M,d)$ and let $P_n=n^{-1}\sum_{i=1}^n\delta_{X_i}$ be their empirical probability measure. As hinted in the previous section, the sample anchored halfspace depth of $x\in\M$ is simply obtained by evaluating \eqref{eq:anchored} at $P_n$. Thus,
\begin{equation}
 D_n(x):=\Danch(x;P_n)
 =
 \frac1n
 \min_{z\in\M\setminus\{x\}}\sum_{i=1}^n
       \mathbb{I}[d(X_i,x)\leq d(X_i,z)].
 \label{eq:sample-anchored}
\end{equation}
The minimum is attained since the count being minimized takes values in $\{0,\ldots,n\}$. For the same reason, the set of sample anchored medians $S(P_n)=\argmax_{x\in\M}D_n(x)$ is nonempty.


\subsection{Computation}
\label{subsec:sample-computation}

By Theorem~\ref{thm:mainDaiAnch}, $D_n(x)$ coincides with the Tukey depth on $\R^d$ and with the angular halfspace depth of \citet{LiuSingh1992} on $\Sph^d$. Exact algorithms for these two cases are given by \citet{DyckerhoffMozharovskyi2016} and \citet{DyckerhoffNagy2025}, respectively. In the hyperboloid coordinates of Section~\ref{secDaiAnch}, the Klein map $\kappa(y_0,\bar y)=\bar y/y_0$ reduces the computation on $\Hyp^d$ to the Euclidean Tukey depth via $D_n(x)=D_T(\kappa(x);\kappa_\#P_n)$. These algorithms also apply when the sample lies in a localizing set $C$ satisfying Corollary~\ref{cor:positive}. For $x\in C$, one computes the model-space depth of $\Psi(x)$ under $\Psi_\#P_n$, whereas, for $x\notin C$, the depth is zero. In particular, a projective sample under Proposition~\ref{prop:projective-acute} can be lifted to a common open hemisphere, a toroidal sample in a box from Proposition~\ref{prop:torus-box} can be represented in the corresponding Euclidean box, and a sample of positive-definite matrices in a flat from Proposition~\ref{prop:spd-flats} can be expressed in logarithmic diagonal coordinates. For the fixed-determinant $2\times2$ matrices of Proposition~\ref{prop:spd-det}, the hyperbolic representation followed by the Klein map allows for exact computation through bivariate Tukey depth.

On a general metric space, computing $D_n(x)$ requires minimizing over a single challenger~$z$. The free-site depth $\Ddai(x;P_n)$ requires minimizing over pairs of sites $(a,b)$ subject to $x\in H_{a,b}$. For challengers $z_1,\ldots,z_m\in\M\setminus\{x\}$, define
\begin{equation}
D_{n,m}(x):=\min_{1\leq j\leq m}P_n[H_{x,z_j}].
\label{eq:sample-challengers}
\end{equation}
As challengers are added, $D_{n,m}(x)$ is nonincreasing and remains at least $D_n(x)$. For fixed~$n$ and~$x$, if $(z_j)_{j\geq 1}$ is dense in $\M\setminus\{x\}$, then $D_{n,m}(x)=D_n(x)$ for all sufficiently large $m$. Indeed, let $z$ minimize the count in \eqref{eq:sample-anchored}. Each observation excluded from $H_{x,z}$ is strictly closer to $z$ than to $x$; by continuity of the distance and finiteness of the sample, all such observations remain excluded throughout a common neighborhood of $z$, so every challenger in that neighborhood also minimizes the count. A convenient choice is to use the observations themselves as challengers, particularly when only pairwise distances are available. However, this restriction can affect the depth even in $\R^2$: consider the depth of the origin with respect to a sample consisting of the observations $(1,1)$ and $(1,-1)$. Using both observations as challengers yields an approximate depth of $1/2$, whereas the challenger $(1,0)$ gives the exact depth zero. Proposition~\ref{prop:sample-observed-challengers} below characterizes when using observations as challengers consistently estimates the population depth~$D(x)$.


\subsection{Asymptotics}
\label{subsec:sample-asymptotics}

Let $X_1,X_2,\ldots$ be independent with common Borel distribution $P$, and write $D(x)=\Danch(x;P)$. Recall that $\HH$ denotes the class of all metric halfspaces, and put $\HH_x=\{H_{x,z}:z\ne x\}$. With $\delta_n(x):=\sup_{H\in\HH_x}|P_n[H]-P[H]|$, we have $P[H]-\delta_n(x)\leq P_n[H]\leq P[H]+\delta_n(x)$ for every $H\in\HH_x$. Taking infima over $\HH_x$ gives $D(x)-\delta_n(x)\leq D_n(x)\leq D(x)+\delta_n(x)$, hence $|D_n(x)-D(x)|\leq\delta_n(x)$. Since $\HH_x\subseteq\HH$ for every $x$, it follows that 
\begin{equation} 
e_n(P):=\sup_{x\in\M}|D_n(x)-D(x)|
\leq\sup_{H\in\HH}|P_n[H]-P[H]|. 
\label{eq:sample-uniform-bound} 
\end{equation} 
Thus, if $\HH$ is $P$-Glivenko--Cantelli, then $D_n(x)\to D(x)$ almost surely, uniformly over $x\in\M$. The following theorem gives a rate for the expected uniform error that holds uniformly over all Borel probability measures $P$ on each of the spaces considered.

\begin{theorem}\label{thm:sample-geometries} 
Let $\M$ be $\R^d$, $\Hyp^d$, $\Sph^d$, $\RP^d$, a rectangular flat torus $\R^d/(L_1\Z\times\cdots\times L_d\Z)$ with $L_1,\ldots,L_d>0$, or $\Sympp(p)$ equipped with the affine-invariant distance~\eqref{eq:spd-metric}. Then, there exists a finite constant $C_{\M}$ such that, for every positive integer~$n$, 
\begin{equation} 
\sup_P \mathbb{E}_P[e_n(P)]\leq \frac{C_{\M}}{\sqrt n}, 
\label{eq:sample-mean-rate} 
\end{equation} 
where the supremum is over all Borel probability measures on $\M$. More generally, if a metric space $\M$ contains a localizing set $C$ satisfying the hypotheses of Corollary~\ref{cor:positive}, then \eqref{eq:sample-mean-rate} holds with the supremum restricted to laws satisfying $P[C]=1$ and with $C_{\M}$ replaced by the constant for the corresponding model space. In both settings, $e_n(P)\to0$ almost surely for each $P$ in the corresponding supremum. 
\end{theorem}

For free-site depth, Theorem~2 of \citet{DaiLopezPintado2023} provides a root-$n$ bound in expectation under entropy conditions on $\HH$, and their Proposition~3 verifies finite Vapnik--Chervonenkis dimension for spheres and the space of three-leaf phylogenetic trees. The proof of Theorem~\ref{thm:sample-geometries} verifies finite VC dimension also for the full classes of metric halfspaces on projective spaces, rectangular flat tori, and affine-invariant positive-definite matrices. On these spaces the bound therefore holds for arbitrary $P$, including laws with full support. Since free-site depth uses the same class $\HH$, this verification also gives the corresponding bound for free-site depth on these spaces.

\begin{corollary}
\label{cor:sample-medians}
Assume that $\M$ is proper and that $e_n(P)\to0$ almost surely. Then, 
$$
 \max_{x\in\M}D_n(x)\to  m_P
\quad
\textrm{ and }
\quad
 \sup_{x\in S(P_n)}d(x,S(P))\to 0
$$
almost surely (in particular, if $S(P)=\{\theta\}$, then every sequence of sample anchored medians converges to $\theta$ almost surely). If $\alpha>0$ satisfies $ \varnothing\ne R_\alpha(P)=\overline{\{x\in\M:D(x)>\alpha\}}$, then $R_\alpha(P_n)\to R_\alpha(P)$  in Hausdorff distance  almost surely.
\end{corollary}

The assertion about medians allows~$S(P)$ to contain more than one point. The condition on~$\alpha$ ensures that every point of the population region can be approximated by points of strictly greater depth. We refer to \citet{NagyLaketa2025} for related results on angular halfspace depth.

The finite search in \eqref{eq:sample-challengers} admits the following pointwise guarantee on any separable metric space.

\begin{proposition}
\label{prop:sample-growing-search} 
Fix $x\in\M$ and let $\mathcal Z_x$ be a countable dense subset of $\M\setminus\{x\}$. Fix an enumeration $(z_j)_{j\geq1}$ of $\mathcal Z_x$, with repetitions if necessary. If $m_n\to\infty$ and $\log m_n=o(n)$, then $D_{n,m_n}(x)\to D(x)$ almost surely. The same conclusion holds for a random challenger sequence that is independent of the observations and almost surely dense in $\M\setminus\{x\}$. 
\end{proposition}

In particular, $m_n=n$ yields a pointwise strongly consistent estimate using $n^2$ distance comparisons per query. When the observations themselves are used as challengers, the same sample determines both the challengers and the empirical cell probabilities. Define
$$
 \widetilde D_n(x):=\min_{i=1,\ldots,n}
 P_n[H_{x,X_i}]
 ,
$$
where we let~$H_{x,x}=\M$ (if~$X_i=x$, then $P_n[H_{x,X_i}]=1$, hence can be omitted whenever another challenger is available). We have the following result. 

\begin{proposition}
\label{prop:sample-observed-challengers}
Let $(\M,d)$ be separable and fix $x\in\M$. Then,
\begin{equation}
 \widetilde D_n(x)\to
 \operatorname*{ess\,inf}_{z\sim P} P[H_{x,z}]
 \quad\text{almost surely}.
 \label{eq:sample-observed-limit}
\end{equation}
Consequently, $\widetilde D_n(x)\to D(x)$ almost surely if and only if
\begin{equation}
 P[\{z:P[H_{x,z}]\leq D(x)+t\}]>0
 \quad\text{for every }t>0.
 \label{eq:sample-near-optimal}
\end{equation}
In particular, this is the case whenever $\supp(P)$ is a localizing subset of $\M$, which includes the case
$\supp(P)=\M$.
\end{proposition}

Full support of $P$ thus suffices for \eqref{eq:sample-near-optimal}, even when the infimum defining $D(x)$ is unattained and $P$ assigns positive mass to metric bisectors.


\section{Real data examples}
\label{sec:realdata}

We illustrate the practical usefulness of the anchored halfspace depth in two applications, namely (1) conformal prediction for sleep data on the flat torus and (2) robust assessment of measurement variability in crystal orientation data on~$\mathrm{SO}(3)$.


\subsection{Conformal prediction on the flat torus}
\label{sec:realdataFlatTorus}

We consider school-day sleep schedules from the \emph{Sleepmore in Seattle} study of \citet{DunsterEtAl2018}. Each observation consists of a student's mean sleep-onset and wake times across recorded school nights. Both coordinates are measured in hours modulo 24, so the sample space is the flat torus $\M=\R^2/(24\Z)^2$, equipped with its quotient Euclidean distance. We use the 94 students observed in 2016 as a fixed reference sample. Our aim is to predict the joint sleep profile of a student from the 2017 cohort, which comprises 84 different students.

Each depth is computed with respect to the empirical distribution $P_{2016}$ of the reference sample. This sample lies in a clock rectangle of width less than 12 hours in each coordinate. Equation~(\ref{eq:torus-box-Tukey}) therefore gives an exact computation of $\Danch$ via planar Tukey depth in the corresponding clock chart.
For the free-site halfspace depth $\Ddai$ of \citet{DaiLopezPintado2023}, we combine the exact anchored bound with a search over pairs in a finite site set~$S$: with~$H_{a,b}=\{y\in\M:d(y,a)\leq d(y,b)\}$, the resulting score is
\[
\widetilde D_S(x)
=
\min\Bigg\{
  \Danch(x;P_{2016}),
  \min_{\substack{a,b\in S,\ a\ne b\\ x\in H_{a,b}}}
  P_{2016}[H_{a,b}]
\Bigg\}
\qquad
\big(\geq \Ddai(x;P_{2016})\big)
,
\]
where the inner minimum is taken as one if no such~$H_{a,b}$ contains~$x$. 
The set~$S=S_m$ used is the union of (i) a regular $m\times m$ grid on the torus and (ii) the four translates of each of the 94 reference observations by $(0,0)$, $(12,0)$, $(0,12)$, and $(12,12)$, with coordinates taken modulo 24. For each of the values~$m=16,64,256,1024$ used in this section, the grid and reference-based sites are distinct, so $\# S_m=m^2+4\times 94$.

Figure~\ref{fig:seattle-depth-regions} illustrates the geometry of the resulting depth regions on the reference sample. For each target proportion $q\in\{0.2,0.4,0.6,0.8,1\}$, we plot the smallest depth region containing at least $\lceil94q\rceil$ reference observations. The anchored regions are nested convex polygons, and the region containing all 94 observations is their convex hull, of area $19.39\,\mathrm{h}^2$. For this illustration, the free-site approximation uses the finest site set~$S_{1024}$. The resulting regions are more irregular. The region for the $60\%$ target contains 70 of the 94 reference observations ($74.5\%$), and the $80\%$ and $100\%$ targets select the same region. The latter region, which is the positive-depth region of~$\widetilde D_{S_{1024}}$, is disconnected, with some of its
components so small that they are entirely hidden by the plotting
symbols of the observations they contain. This explains why several
peripheral observations in Panel~(b) appear to lie outside the
region despite the reported $100\%$ inclusion.

\begin{figure}[t]
\centering
\includegraphics[width=\linewidth]{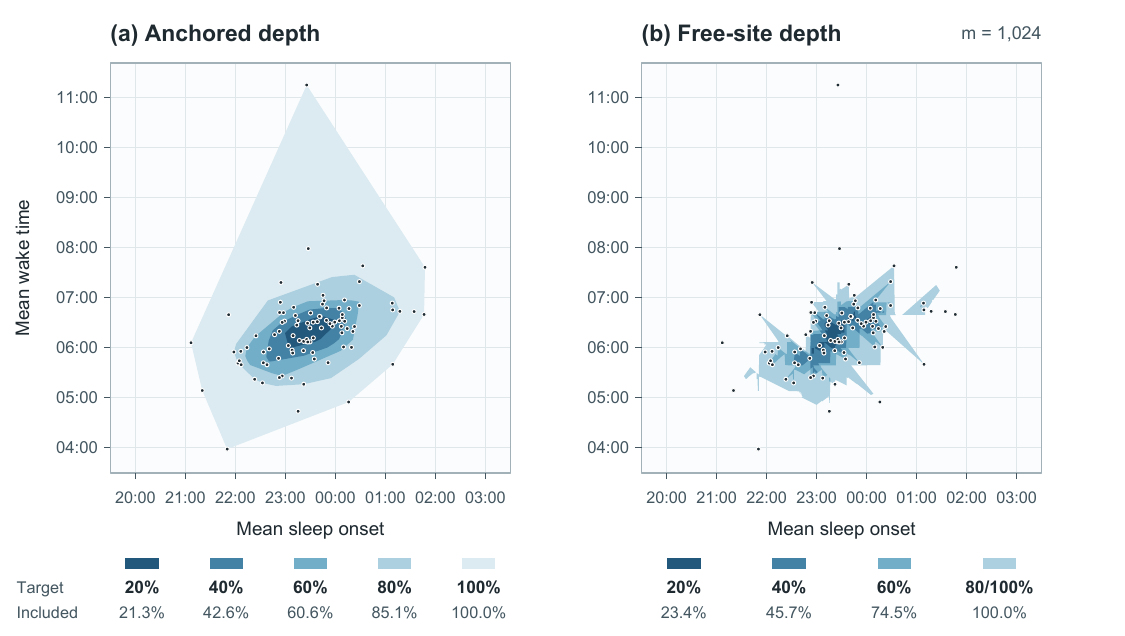}
\caption{Depth regions for the 94 school-day sleep observations from 2016. Panel~(a) shows exact anchored depth regions. Panel~(b) shows upper level sets of the free-site approximation $\widetilde D_S$ for the finest site set~$S_{1024}$. For each target percentage, we display the smallest upper level set containing at least that percentage of the reference observations. The actual proportions of observations included are also given.}
\label{fig:seattle-depth-regions}
\end{figure}

Let us turn to conformal prediction. Fix a depth $D$ and write $x_1,\ldots,x_{84}$ for the observations in the 2017 cohort. For $u\in(0,1)$ and a calibration index set $c\subseteq\{1,\ldots,84\}$ with $|c|=42$, define the prediction region $R_D(u,c):=\{x\in\M:p_D(x;u,c)>0.1\}$, where
$$
p_D(x;u,c)
:=
\frac{
  \#\{i\in c:D(x_i)<D(x)\}
  +\bigl(1+\#\{i\in c:D(x_i)=D(x)\}\bigr)u
}{43}.
$$
With $C$ uniformly distributed over the ${84\choose42}$ calibration index sets and $U\sim\mathrm{Unif}(0,1)$ independent of $C$, the mean proportion of held-out observations in the prediction region is exactly $90\%$, that is,
$\mathbb E_{U,C}\big[
  \frac{1}{42}\sum_{i\notin C}
  \mathbb{I}[x_i\in R_D(U,C)]\big]=0.90$.

\begin{figure}[t]
\centering
\includegraphics[width=\linewidth]{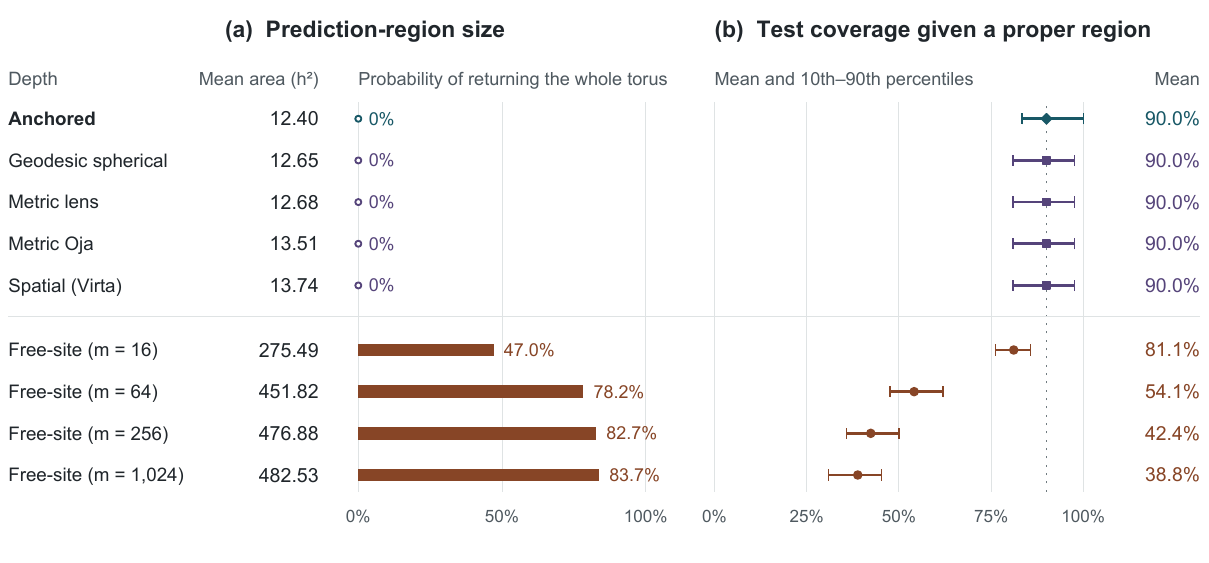}
\caption{Prediction regions for school-day sleep profiles at $90\%$ marginal coverage. Panel~(a) reports the mean region area $\mathbb E_{U,C}[\operatorname{Area}(R_D(U,C))]$ and the probability $\mathbb P_{U,C}[R_D(U,C)=\M]$ of returning the entire torus, whose area is $24\,\mathrm{h}\times24\,\mathrm{h}=576\,\mathrm{h}^2$. Under the same joint law of~$U$ and~$C$, Panel~(b) reports the mean and the 10th and 90th percentiles of the proportion of held-out observations covered, conditional on $R_D(U,C)$ being a proper subset of the torus. The dotted line marks $90\%$ coverage. The free-site rows are indexed by the grid side length~$m$, with site sets~$S_m$ of cardinality~$m^2+4\times94$.}
\label{fig:seattle-conformal}
\end{figure}

Figure~\ref{fig:seattle-conformal} compares prediction-region sizes and, conditional on the region being a proper subset of the torus, held-out coverage. It includes the two halfspace depths above, the geodesic spherical depth of \citet{FraimanEtAl2019}, the metric lens depth of \citet{CholaquidisEtAl2023}, the third-order metric Oja depth of \citet{ZamanifarizhandiVirta2026}, and the metric spatial depth of \citet{Virta2026} (all depths use the same torus metric). The results show that the anchored depth yields the smallest mean region area, $12.40\,\mathrm{h}^2$. Geodesic spherical and metric lens depths are close, at $12.65$ and $12.68\,\mathrm{h}^2$, followed by metric Oja and spatial depths, at $13.51$ and $13.74\,\mathrm{h}^2$. All five yield a proper region for every split and cutoff randomization. For $\widetilde D_{S_m}$, the probability of returning the whole torus rises from $47.0\%$ at $m=16$ to $83.7\%$ at $m=1024$. At $m=1024$, the mean area is $482.53\,\mathrm{h}^2$, and, conditional on returning a proper subset of the torus, the mean proportion of held-out observations covered is $38.8\%$. The $90\%$ marginal coverage thus combines frequent full coverage by the whole torus with low coverage when a proper region is returned.


\subsection{Robust assessment of measurement variability on~$\mathrm{SO}(3)$}
\label{sec:realdataNickel}

Electron backscatter diffraction (EBSD) is a technique used in materials science to measure crystal orientations on metal surfaces. Repeated measurements at a fixed location allow one to assess measurement variability, which may be particularly substantial near grain boundaries \citep{BinghamNordmanVardeman2009,BinghamLograssoLaabs2010}. We consider the \texttt{nickel} data from the \textsf{R} package \texttt{rotations} \citep{StanfillEtAl2014}, which consist of 14 scans of a nickel surface at 3,449 spatial locations. After discarding missing observations and matrices that are not proper rotations, we retain all 2,443 locations for which 14 valid rotation measurements are available.

Under the unit quaternion representation, $\mathrm{SO}(3)$ identifies with $\RP^3$, equipped with the rotation-angle distance
$d([q],[q'])=2\arccos|\langle q,q'\rangle|$, $q,q'\in\Sph^3$. At each location, the sample medoid is an observed rotation (among the 14 ones) that minimizes the sum of its distances to all 14 observed rotations, where each pairwise distance is the minimum rotation angle over the 24 signed permutations of the crystal axes with determinant $+1$. For each of the 14 measurements, we then select the symmetry-equivalent rotation closest to the recorded rotation of the medoid. This changes only three of the $2,443\times 14=34,202$ rotation matrices. All resulting samples of size~$14$ admit strictly acute quaternion lifts, with a minimum pairwise inner product of approximately $0.884$ across all locations. Proposition~\ref{prop:projective-acute} therefore applies to every sample, allowing us to compute anchored depth regions exactly through ordinary trivariate Tukey depth regions in gnomonic coordinates.

For each location $\ell$, let $P_\ell$ denote the empirical distribution of the 14 rotation measurements and consider, for $D\in\{\Danch,\Ddai\}$, the depth regions
$$
R^D_{\ell,k}
=
\big\{O\in\mathrm{SO}(3):D(O;P_\ell)\geq k/14\big\},
\qquad k=1,2,3.
$$
These levels admit a common robustness interpretation. Indeed, writing $P_{\ell,I}$ for the empirical distribution of the measurements indexed by $I\subseteq\{1,\ldots,14\}$, we have
$$
R^D_{\ell,k}
=
\bigcap_{\substack{I\subseteq\{1,\ldots,14\}\\ |I|=15-k}}
\big\{O\in\mathrm{SO}(3):D(O;P_{\ell,I})>0\big\}.
$$
For anchored depth, this means that $R^{\Danch}_{\ell,1}$ is the geodesic convex hull of the observations in their common localizing set, whereas $R^{\Danch}_{\ell,2}$ and $R^{\Danch}_{\ell,3}$ are the intersections of all convex hulls obtained by deleting one and two observations, respectively. Consequently, the angular diameters
$$
\Delta^D_{\ell,k}
=
\sup_{O,O'\in R^D_{\ell,k}} d(O,O'),
$$
defined whenever $R^D_{\ell,k}$ is nonempty, provide increasingly robust summaries of measurement variability. For anchored depth, these diameters are obtained by computing the largest angular distance between the vertices of the corresponding regions lifted back to $\mathrm{SO}(3)$.

\begin{figure}[t]
\centering
\includegraphics[width=\linewidth]{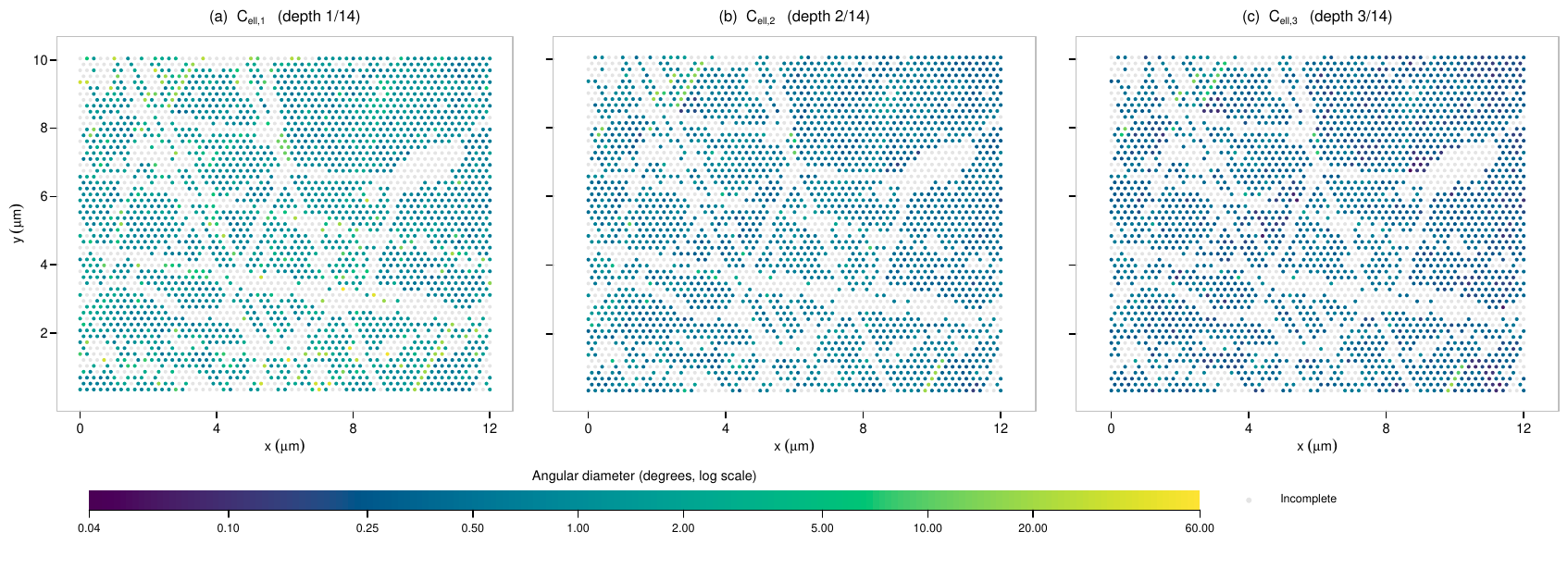}
\caption{Angular diameters of the anchored depth regions at levels $1/14$, $2/14$ and $3/14$ across the 2,443 locations with 14 valid rotation measurements. The common logarithmic color scale expresses diameters in degrees. Grey points indicate locations with incomplete or invalid measurements.}
\label{fig:nickel-depth-maps}
\end{figure}

Figure~\ref{fig:nickel-depth-maps} illustrates the spatial distribution of the three anchored depth-region diameters. The median diameter decreases from $1.008^\circ$ at level $1/14$ to $0.523^\circ$ at level $2/14$ and $0.335^\circ$ at level $3/14$. The reduction is particularly pronounced in the upper tails of the distributions: the respective 95th percentiles are $6.770^\circ$, $1.207^\circ$ and $0.757^\circ$, while the corresponding 99th percentiles are $21.649^\circ$, $8.289^\circ$ and $2.060^\circ$. Thus, much of the large variability apparent in the untrimmed diameters is not supported by the inner depth regions.

\begin{figure}[t]
\centering
\includegraphics[width=\linewidth]{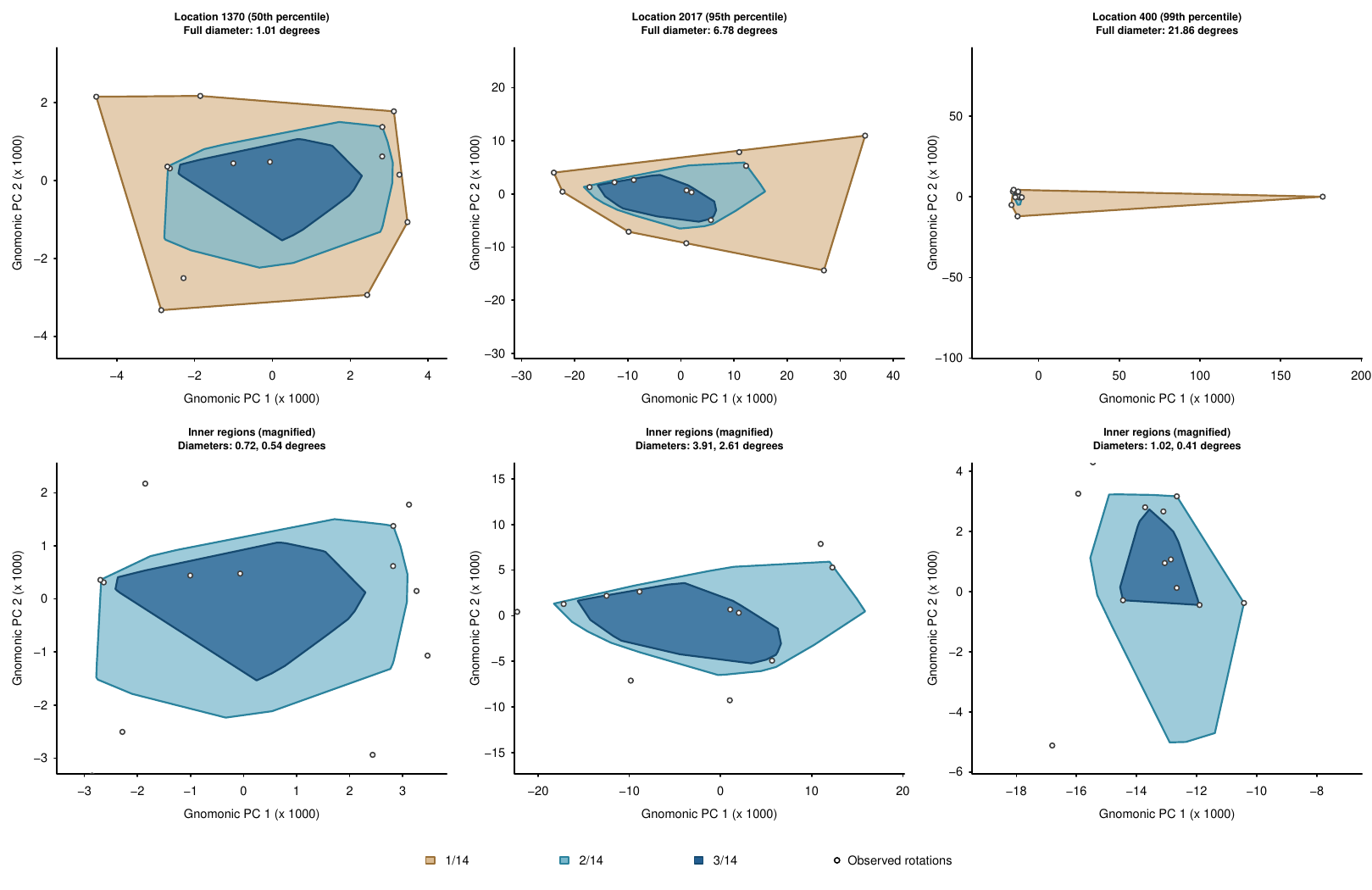}
\caption{Anchored depth regions at the locations corresponding to the empirical 50th, 95th and 99th percentile order statistics of the untrimmed angular diameters. The regions and observations are projected onto the first two principal axes of the corresponding samples in gnomonic coordinates. The bottom row magnifies the regions at depth levels $2/14$ and $3/14$.}
\label{fig:nickel-depth-examples}
\end{figure}

Figure~\ref{fig:nickel-depth-examples} provides a geometric illustration at three locations, selected according to the 50th, 95th and 99th percentile order statistics of the untrimmed diameters. At the second location, the untrimmed diameter of $6.78^\circ$ remains relatively large at depth levels $2/14$ and $3/14$, with diameters of $3.91^\circ$ and $2.61^\circ$, respectively. In contrast, at the third location, the much larger untrimmed diameter of $21.86^\circ$ decreases to only $1.02^\circ$ and $0.41^\circ$ at these two depth levels. This example shows how nested anchored depth regions distinguish measurement variability that is attributable to a few extreme observations from variability that persists in the central part of the distribution.

The corresponding analysis based on free-site depth is much less informative. At level $1/14$, the free-site regions have the same diameters as their anchored counterparts, since they contain all sample observations and are included in the anchored convex hulls. At the higher depth levels, however, we verified that the number of locations with empty free-site regions is at least 1,846 out of 2,443 ($75.56\%$) for $k=2$ and at least 2,437 out of 2,443 ($99.75\%$) for $k=3$. In contrast, the anchored regions have nonempty interiors at all 2,443 locations for each of the three depth levels considered. Hence, while the free-site depth largely fails to provide trimmed regions in this application, the anchored depth provides a systematic description of measurement variability at increasing levels of robustness.

\begin{figure}[t]
\centering
\includegraphics[width=\linewidth]{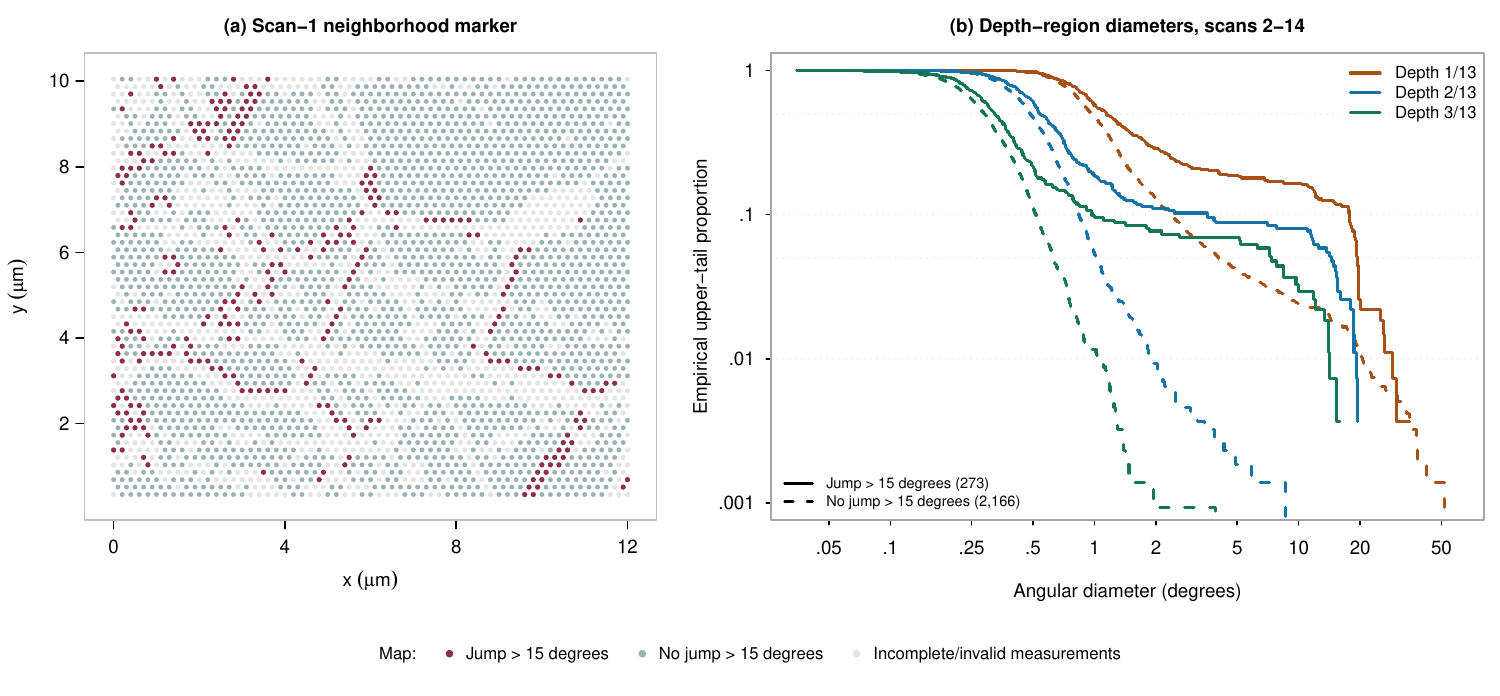}
\caption{(a) Of the locations with 14 valid scans, 2,439 have at least three valid nearest-neighbor measurements in scan~1. Red marks the 273 locations among them where the rotation angle to at least one of these neighbors exceeds $15^\circ$ after minimization over the 24 proper cubic symmetries. Gray locations count as neighbors whenever their scan~1 measurement is valid. (b) Empirical upper-tail probabilities of the angular diameters of the anchored depth regions computed from scans~2--14, for locations with and without a jump exceeding $15^\circ$.}
\label{fig:nickel-boundaries}
\end{figure}

To investigate whether the variability revealed by the anchored depth regions is associated with the spatial organization of the crystals, we use the first scan to identify locations at which the minimum rotation angle, taken over the cubic symmetries, between the measured orientation and that of at least one of its nearest neighbors exceeds $15^\circ$, a conventional threshold for high-angle grain boundaries. Restricting attention to locations with at least three valid nearest-neighbor measurements in the first scan leaves 2,439 locations, of which 273 satisfy this criterion. At each of these 2,439 locations, we then compute the anchored depth regions at levels $1/13$, $2/13$ and $3/13$ using exclusively scans~2--14.

As Figure~\ref{fig:nickel-boundaries} shows, the distributions of the region diameters exhibit substantially heavier upper tails at locations with high-angle neighboring disorientations. The 95th percentiles of the diameters at depth levels $1/13$, $2/13$ and $3/13$ are $19.273^\circ$, $14.312^\circ$ and $7.283^\circ$ at these locations, compared with $4.050^\circ$, $1.030^\circ$ and $0.629^\circ$, respectively, at the other locations. Thus, even after reducing the influence of extreme measurements through depth trimming, substantial measurement variability remains associated with potential grain boundaries. This illustrates the usefulness of anchored depth regions in identifying spatially structured measurement variability that cannot be attributed solely to a few atypical measurements.

\section*{Statement on AI use}

During the preparation of this work, the authors used ChatGPT 6.2 Sol (OpenAI) and Claude Opus 5.5 (Anthropic) to polish the exposition, write TikZ code, assist with the code for the numerical experiments, and explore and refine parts of several proofs, particularly the geometric arguments. The authors verified all AI-generated output and take full responsibility for the content and correctness of this article. All results in the paper are their own.


\putbib
\end{bibunit}

\fi

\ifsupp
\begin{bibunit}
\clearpage
\setcounter{page}{1}
\renewcommand{\thepage}{S.\arabic{page}}
\setcounter{section}{0}
\renewcommand{\thesection}{S.\arabic{section}}
\renewcommand{\theHsection}{supp.\arabic{section}}
\begin{center}
{\Large\bfseries Supplementary Material to\\[4pt] Halfspace Depth on Metric Spaces: Axioms and Geometry}\\[8pt] Ga\"etan Louvet and Davy Paindaveine
\end{center}
\medskip
This supplement contains the proofs of the results in the main paper.


\section{Proofs for Section~\ref{sec:P1-P4}}
\label{supp:ProofSec2}

\begin{proof}[Proof of Proposition~\ref{PropSegments}]
(i) Let $y\in [x,x']^m_d$. Assume \emph{ad absurdum} that~$y\notin [x,x']_d$. Thus, there exists $z\in\M$ such that
$d(x,z)\leq d(x,y)$ and $d(x',z)\leq d(x',y)$, with at least one of these inequalities being strict. The triangle inequality then yields
$$
d(x,x')
\leq d(x,z)+d(z,x')
<d(x,y)+d(y,x')
=d(x,x'),
$$
which is a contradiction. Hence, $y\in [x,x']_d$.

(ii) Assume that $(\M,d)$ is geodesic. In view of part~(i), we only need to show that~$[x,x']_d\subseteq [x,x']^m_d$. Let $y\in[x,x']_d$, and put~$a:=d(x,y)$ and~$b:=d(y,x')$. Assume \emph{ad absurdum} that $y\notin[x,x']^m_d$, that is, $L<a+b$. Let~$\gamma\colon[0,L]\to\M$ be a unit-speed minimizing geodesic from $x$ to $x'$, and let $z:=\gamma(t)$, with $t:=\min\{a,L\}$, so that~$d(x,z)=t$ and~$d(x',z)=L-t$. If $a\leq L$, then~$d(x,z)=a$ and~$d(x',z)=L-a<b$, whereas if $a>L$, then~$d(x,z)=L<a$ and~$d(x',z)=0\leq b$. In either case, $z$ contradicts the Pareto-minimality of~$y$. Hence, $y\in[x,x']^m_d$, which proves that~$[x,x']_d\subseteq [x,x']^m_d$.

Now, denote by~$\Gamma$ the collection of unit-speed minimizing geodesics~$c:[0,L]\to\M$ from~$x$ to~$x'$. For any~$c\in\Gamma$ and~$t\in[0,L]$, we have~$d(x,c(t))+d(c(t),x')=t+(L-t)=L$, so that~$c([0,L])\subseteq[x,x']^m_d$. Conversely, let~$y\in[x,x']^m_d$, and write again~$a=d(x,y)$ and~$b=d(y,x')$, so that~$a+b=L$. Let $\alpha:[0,a]\to\M$ and $\beta:[0,b]\to\M$ be unit-speed minimizing geodesics from~$x$ to~$y$ and from~$y$ to~$x'$, respectively, and define $c:[0,L]\to\M$ by $c(t)=\alpha(t)$ for $t\leq a$ and $c(t)=\beta(t-a)$ for $t\geq a$. For $s\leq a\leq t$, the triangle inequality gives both
$$
d(c(s),c(t))\leq d(\alpha(s),y)+d(y,\beta(t-a))=(a-s)+(t-a)=t-s
$$
and
$$
L=d(x,x')\leq d(x,c(s))+d(c(s),c(t))+d(c(t),x')=s+d(c(s),c(t))+(L-t),
$$
so that $d(c(s),c(t))=t-s$. Since this identity trivially holds when~$s,t$ both belong to~$[0,a]$ or both belong to~$[a,L]$, we have~$c\in\Gamma$. Since~$c(a)=y$, every~$y\in[x,x']^m_d$ thus satisfies~$y=c(d(x,y))$ for some~$c\in\Gamma$. This proves that
$$
[x,x']_d=[x,x']^m_d=\bigcup_{c\in\Gamma}c([0,L]).
$$
Finally, each~$c([0,L])$ is path-connected, as the image of an interval under a continuous (indeed, $1$-Lipschitz) map, and contains~$x$, so that their union is path-connected.

(iii) Assume that $(\M,d)$ is uniquely geodesic. Then~$\Gamma=\{\gamma\}$, so that part~(ii) yields both~$[x,x']_d=\gamma([0,L])$ and~$y=\gamma(d(x,y))$ for every~$y\in[x,x']_d$.
\end{proof}


The proof of Proposition~\ref{prop:angular-symmetry-example} requires the following lemma.

\begin{lemma}
\label{lem:sum-angles-cosines}
For every $a,b\in[0,\pi]$, we have $a+b\leq\pi$ if and only if $\cos(a)+\cos(b)\geq0$, and $a+b\geq\pi$ if and only if $\cos(a)+\cos(b)\leq0$.
\end{lemma}

\begin{proof}
Since the cosine function is strictly decreasing on $[0,\pi]$, we have $a+b\leq\pi$ if and only if $a\leq\pi-b$, which holds if and only if $\cos(a)\geq\cos(\pi-b)=-\cos(b)$. This proves the first equivalence. Similarly, $a+b\geq\pi$ if and only if $a\geq\pi-b$, which holds if and only if $\cos(a)\leq\cos(\pi-b)=-\cos(b)$. This proves the second equivalence.
\end{proof}

\begin{proof}[Proof of Proposition~\ref{prop:angular-symmetry-example}.]
(i)
Since $\M$ is a Hadamard manifold, $\Exp_\theta$ is a diffeomorphism from $T_\theta\M$ onto $\M$, and every pair of points is joined by a unique minimizing geodesic. Moreover, since $\M$ is geodesic, Pareto segments coincide with metric segments (Proposition~\ref{PropSegments}(ii)). Consequently, for every $x,x'\neq\theta$,
\begin{equation}
\label{ASequivalence}
\theta\in[x,x']_d
\quad\Leftrightarrow\quad
-
\frac{\Log_\theta(x)}{\|\Log_\theta(x)\|_\theta}
=
\frac{\Log_\theta(x')}{\|\Log_\theta(x')\|_\theta}.
\end{equation}
Indeed, writing $a=d(\theta,x)$ and $b=d(\theta,x')$, the equality on the right means that
$
x=\Exp_\theta(av)
$
and
$
x'=\Exp_\theta(-bv)$
 for some unit vector $v\in T_\theta\M$.
Thus, $x$ and $x'$ lie on opposite sides of $\theta$ along the same geodesic. Since geodesics in a Hadamard manifold are globally minimizing,
$
d(x,x')
=
a+b
=
d(x,\theta)+d(\theta,x')$,
so $\theta\in[x,x']_d$. Conversely, if $\theta\in[x,x']_d$, then the Pareto and metric segments coincide, and the unique minimizing geodesic from $x$ to $x'$ passes through $\theta$. Its two directions from $\theta$ are therefore opposite, which gives the equality on the right.

We can now prove part~(i) of the result.
Suppose first that $\theta\in\Ang(P)$. There exists a self-coupling $(X,X')$ of $P$ such that
$\theta\in[X,X']_d$ almost surely.
Since $P[\{\theta\}]=0$, the equivalence~(\ref{ASequivalence}) gives
$$
-
\frac{\Log_\theta(X)}{\|\Log_\theta(X)\|_\theta}
=
\frac{\Log_\theta(X')}{\|\Log_\theta(X')\|_\theta}
\qquad\textrm{almost surely}.
$$
Since $X$ and $X'$ have the same distribution, it follows that
$$
-
\frac{\Log_\theta(X)}{\|\Log_\theta(X)\|_\theta}
\overset{d}{=}
\frac{\Log_\theta(X)}{\|\Log_\theta(X)\|_\theta}.
$$

Conversely, assume that~$X\sim P$ satisfies
$$
V\overset{d}{=}-V,
\quad
\textrm{ with }
V
:=
\frac{\Log_\theta(X)}{\|\Log_\theta(X)\|_\theta}
.
$$
For every unit tangent vector $v$, let
$
F_v(r)
:=
\mathbb{P}[R\leq r| V=v]
$
be the conditional distribution function of $R:=\|\Log_\theta(X)\|_\theta$ given~$V=v$, and define its generalized inverse by
$
F_v^{-1}(u)
:=
\inf\{r\geq0:F_v(r)\geq u\}$,
$u\in(0,1)$.
With $U\sim\operatorname{Unif}(0,1)$ independent of $V$, we have
$$
X
\overset{d}{=}
\Exp_\theta(F_{V}^{-1}(U)V)
,
$$
since the conditional quantile construction entails that~$(F_V^{-1}(U),V)\overset d=(R,V)$. 
Since~$-V\overset{d}{=}V$ and $U$ is independent of $-V$, the same argument shows that 
$$
X'
:=
\Exp_\theta(-F_{-V}^{-1}(U)V)
\sim
P
.
$$
Hence, $(X,X')$ is a self-coupling of $P$. Moreover, by construction,
$$
-
\frac{\Log_\theta(X)}{\|\Log_\theta(X)\|_\theta}
=
\frac{\Log_\theta(X')}{\|\Log_\theta(X')\|_\theta}
\qquad\textrm{almost surely}.
$$
The equivalence~(\ref{ASequivalence}) therefore yields~$\theta\in[X,X']_d$ almost surely.
It follows that $\theta\in\Ang(P)$.

(ii)
The stochastic dominance assumption states that
$F(r)\leq G(r)$ for every $r\in\R$, where~$F$ and $G$ denote the distribution functions of $R$ and $-R$, respectively.
Let
$$
F^{-1}(u)
:=
\inf\{r\in\R:F(r)\geq u\}
\quad
\textrm{ and }
\quad
G^{-1}(u)
:=
\inf\{r\in\R:G(r)\geq u\}
$$
be the corresponding generalized inverse distribution functions. Stochastic dominance yields
$
F^{-1}(u)\geq G^{-1}(u)
$
for every $u\in(0,1)$.

Define
$
R_1:=F^{-1}(U)
$
and
$
R_2:=-G^{-1}(U),
$
where $U\sim\operatorname{Unif}(0,1)$ is independent of $S$. Since $R\overset{d}{=}
F^{-1}(U)$ and $-R\overset{d}{=}
G^{-1}(U)$, both $R_1$ and $R_2$ have the same distribution as $R$. Moreover,
$
R_1+R_2
=
F^{-1}(U)-G^{-1}(U)
\geq0$
almost surely.

Define then
$$
X_1
:=
R_1\theta+\sqrt{1-R_1^2}\,S
\quad
\textrm{ and }
\quad
X_2
:=
R_2\theta-\sqrt{1-R_2^2}\,S.
$$
Since $R_1\overset{d}{=}R$ and $R_1$ is independent of $S$, the distribution of $X_1$ is $P$. Likewise, since $R_2\overset{d}{=}R$, $R_2$ is independent of $-S$, and $-S\overset{d}{=}S$, the distribution of $X_2$ is also $P$. Thus, $(X_1,X_2)$ is a self-coupling of $P$.

Now, set
$
a_\ell:=\arccos(R_\ell)
$, $\ell=1,2$.
By Lemma~\ref{lem:sum-angles-cosines}, the inequality $R_1+R_2\geq0$ is equivalent to
$
a_1+a_2\leq\pi$.
Furthermore,
$
X_1
=
\cos(a_1)\theta+\sin(a_1)S
$
and
$
X_2
=
\cos(a_2)\theta-\sin(a_2)S$.
Hence, $X_1$ and $X_2$ lie on opposite parts of the same great circle through $\theta$. Since $a_1+a_2\leq\pi$, the arc joining $X_1$ to $X_2$ through $\theta$ is minimizing. Therefore,
$
d(X_1,X_2)
=
d(X_1,\theta)+d(\theta,X_2)$,
so that
$\theta\in[X_1,X_2]_d$ almost surely.
It follows that $\theta\in\Ang(P)$.

Finally, assume that $-R\not\overset{d}{=}R$. Since $F^{-1}(u)\geq G^{-1}(u)$ for every $u\in(0,1)$ and the distributions of $R$ and $-R$ are distinct, this inequality is strict on a subset of $(0,1)$ of positive Lebesgue measure. Consequently,
\begin{equation}
\label{esppos}
2\mathbb{E}[R]
=
\mathbb{E}[R]-\mathbb{E}[-R]
=
\int_0^1
\big(
F^{-1}(u)-G^{-1}(u)
\big)\,du
>0.
\end{equation}
Hence, $\mathbb{E}[R]>0$.
Now, \emph{ad absurdum}, assume that $-\theta\in\Ang(P)$. Then, there exists a self-coupling $(Z,Z')$ of $P$ such that
$-\theta\in[Z,Z']_d$
almost surely.
 Setting
$
A:=d(\theta,Z)
$
and
$
A':=d(\theta,Z')$,
we therefore have
$$
d(Z,Z')
=
d(Z,-\theta)+d(-\theta,Z')
=
2\pi-A-A'
$$
(since the sphere is geodesic, Pareto and metric segments coincide).
Since $d(Z,Z')\leq\pi$, this implies $A+A'\geq\pi$.
Consequently, Lemma~\ref{lem:sum-angles-cosines} entails that
$
\langle Z,\theta\rangle
+
\langle Z',\theta\rangle
=
\cos(A)+\cos(A')
\leq0
$
almost surely.
Taking expectations and using the fact that both $Z$ and $Z'$ have distribution $P$ gives
$2\mathbb{E}[R]\leq0$, which contradicts~(\ref{esppos}). Therefore,
$
-\theta\notin\Ang(P)$.
\end{proof}


\section{Proofs for Section~\ref{sec:Danch}}
\label{supp:ProofSec3}

\begin{proof}[Proof of Proposition~\ref{prop:basic}]
We start with the proof of~($P_1$). Let $f:(\M,d)\to(\mathcal N,e)$ be a bijective isometry. For every $x,y,z\in\M$ with~$x\neq z$, we have
$y\in H_{x,z}$ (equivalently,
$d(y,x)\leq d(y,z)$) if and only if 
$e(f(y),f(x))\leq e(f(y),f(z))$, that is, if and only if $f(y)\in H_{f(x),f(z)}$.
Therefore,
$$
f(H_{x,z})=H_{f(x),f(z)}
,
$$
so that
$f_\#P[H_{f(x),f(z)}]
=f_\#P[f(H_{x,z})]
=
P[H_{x,z}]$.
Since $f$ is bijective, it follows that
\begin{align*}
\Danch(f(x);f_\#P)&=
\inf_{w\in\mathcal N\setminus \{f(x)\}}(f_\#P)[H_{f(x),w}]
=
\inf_{z\in\M\setminus\{x\}}(f_\#P)[H_{f(x),f(z)}]
\\[1mm]
&=
\inf_{z\in\M\setminus\{x\}}P[H_{x,z}]=
\Danch(x;P).
\end{align*}
This proves invariance under bijective isometries. Invariance under positive rescaling of the metric directly follows from the fact that, for any~$c>0$, we have~$cd(y,x)\leq cd(y,z)$ if and only if~$d(y,x)\leq d(y,z)$. For~$\R^d$, $\Danch$ coincides with Tukey's halfspace depth (see Theorem~\ref{thm:mainDaiAnch}), hence is invariant under affine transformations. This establishes~$(P_1)$.

To prove~($P_4$), fix $x,\mu\in\M$ with~$x\neq \mu$. 
If $y\in H_{x,\mu}$, then
$d(y,x)\leq d(y,\mu)$, which yields
$
d(x,\mu)
\leq
d(x,y)+d(y,\mu)
\leq
2d(y,\mu)
$.
Hence,
$$
H_{x,\mu}
\subseteq
\{y\in\M:d(y,\mu)\geq d(x,\mu)/2\}.
$$
It follows that
\begin{equation}
\Danch(x;P)
\leq
P[H_{x,\mu}]
\leq
\mathbb P[d(X,\mu)\geq d(x,\mu)/2]
\quad\mbox{ for any }x\neq \mu.
\label{eq:tail}
\end{equation}

For every $R>0$ and every $x$ such that $d(x,\mu)\geq R$, the inequality~\eqref{eq:tail} gives
$
\Danch(x;P)
\leq
\mathbb P[d(X,\mu)\geq R/2]$.
Consequently,
$$
\sup_{d(x,\mu)\geq R}\Danch(x;P)
\leq
\mathbb P[d(X,\mu)\geq R/2]
\to
0
$$
as~$R\to\infty$.
Finally, fix $\varepsilon>0$ and assume that~$P_k$ converges weakly to~$\delta_\mu$. Applying~(\ref{eq:tail}) to~$P_k$ gives
$$
\sup_{d(x,\mu)\geq\varepsilon}\Danch(x;P_k)
\leq
P_k[F_\varepsilon],
$$
where we let
$F_\varepsilon := \{y\in\M:d(y,\mu)\geq\varepsilon/2\}$.
Since~$F_\varepsilon$ is closed, the Portmanteau theorem (see, \emph{e.g.},  \citealp[Theorem~1.3.4]{VanDerVaartWellner2023}) provides
$$
0
\leq
\limsup_{k\to\infty}
\sup_{d(x,\mu)\geq\varepsilon}
\Danch(x;P_k)
\leq
\limsup_{k\to\infty}P_k[F_\varepsilon]
\leq
\delta_\mu[F_\varepsilon]
=
0.
$$
Thus, $\Danch$ satisfies $(P_4)$.
\end{proof}


\begin{proof}[Proof of Proposition~\ref{prop:UpperSemicontinuity}]
(i)
Let~$(x_k)$ be a sequence in~$\M$ converging to~$x$. For every $y\in\M$,
$
|d(y,x_k)-d(y,x)|
\leq d(x_k,x)
\to0$, so that~$d(y,x_k)\to d(y,x)$. Now, fix $z\neq x$. If $d(y,x)>d(y,z)$, then
$d(y,x_k)>d(y,z)$ for all sufficiently large $k$, so that
$$
\limsup_{k\to\infty}
\mathbb{I}[d(y,x_k)\leq d(y,z)]
\leq
\mathbb{I}[d(y,x)\leq d(y,z)].
$$
If~$d(y,x)\leq d(y,z)$, this inequality is immediate. Hence, since these indicator functions are bounded by one, the reverse Fatou
lemma yields
$$
\limsup_{k\to\infty}P[H_{x_k,z}]
\leq
P[H_{x,z}], \qquad \forall z\neq x.
$$
Since~$x_k\neq z$ for all sufficiently large~$k$, we have~$\Danch(x_k;P) \leq P[H_{x_k,z}]
$, so that
$$
\limsup_{k\to\infty}
\Danch(x_k;P)
\leq
\limsup_{k\to\infty}
P[H_{x_k,z}]
\leq
P[H_{x,z}].
$$
Taking the infimum over~$z\neq x$ then yields
$$
\limsup_{k\to\infty}
\Danch(x_k;P)
\leq
\Danch(x;P)
,
$$
which shows upper semicontinuity.

(ii) 
Fix~$\alpha>0$. Upper semicontinuity makes~$R_\alpha(P)=\{x:\Danch(x;P)\geq\alpha\}$ closed. Fix~$\mu\in\M$. Since~$\Danch$ satisfies~$(P_4)$ (Proposition~\ref{prop:basic}), there exists $R>0$ such that~$\Danch(x;P)<\alpha$ whenever $d(x,\mu)\geq R$. Hence, $R_\alpha(P)$ is bounded. Since~$\M$ is proper, $R_\alpha(P)$ is then compact for~$\alpha>0$. 

It remains to show that~$x\mapsto \Danch(x;P)$ has a maximizer. If the supremum~$m$ of this function is zero, then every point~$x\in\M$ is a maximizer because depth is nonnegative. If~$m>0$, then let~$(x_k)$ be a sequence such that~$\Danch(x_k;P)\to m$. For~$k$ large enough, $x_k\in R_{m/2}(P)$. Since this depth region is compact, there exists a subsequence~$x_{k_\ell}$ that converges in~$\M$, to~$x$ say. From upper semicontinuity, we then have
$$
m
=
\limsup_{\ell\to\infty} 
\Danch(x_{k_\ell};P)
\leq
\Danch(x;P)
\leq
m.
$$
It follows that~$x$ is a maximizer.
\end{proof}


\begin{proof}[Proof of Theorem~\ref{thm:angular-maximality}]
We start by establishing the lower bound. Write $(Y,Y')\sim\pi$ and fix $z\in\M\setminus\{\theta\}$. If both observations~$Y,Y'$ were outside~$H_{\theta,z}$, then $d(Y,z)<d(Y,\theta)$ and $d(Y',z)<d(Y',\theta)$, so that $z$ would dominate $\theta$ relative to the endpoints~$Y,Y'$, that is, $\theta\notin[Y,Y']_d$. Therefore,
$$
\mathbb{P}[Y\notin H_{\theta,z},Y'\notin H_{\theta,z}]
\leq
\mathbb{P}[\theta\notin[Y,Y']_d]
=0.
$$
Now, we have the identity
$$
\mathbb{I}[Y\in H_{\theta,z}]
+
\mathbb{I}[Y'\in H_{\theta,z}]
=
1
+
\mathbb{I}[Y\in H_{\theta,z},Y'\in H_{\theta,z}]
-
\mathbb{I}[Y\notin H_{\theta,z},Y'\notin H_{\theta,z}],
$$
since both sides are equal to~$2$, $1$, or~$0$ according to whether two, one, or none of the observations~$Y,Y'$ belong to~$H_{\theta,z}$. Thus,
$$
\mathbb{I}[Y\in H_{\theta,z}]
+
\mathbb{I}[Y'\in H_{\theta,z}]
\geq
1
+
\mathbb{I}[Y=Y'=\theta]
-
\mathbb{I}[Y\notin H_{\theta,z},Y'\notin H_{\theta,z}].
$$
Taking expectations, and using the fact that both~$Y$ and~$Y'$ have marginal distribution~$P$, provides
$2P[H_{\theta,z}]\geq 1+m_\pi$.
Taking the infimum over~$z\in\M\setminus\{\theta\}$ gives the lower bound.

For the upper bound, note that the spaces in the statement are geodesic. Hence, by Proposition~\ref{PropSegments}, every pair~$(y,y')$ such that~$\theta\in[y,y']_d$ (these pairs form a set of $\pi$-probability one) satisfies
$$
d(y,y')=d(y,\theta)+d(\theta,y').
$$
Fix $x\neq\theta$ and such a pair~$(y,y')$, and assume that $y,y'\in H_{x,\theta}$, that is, $d(y,x)\leq d(y,\theta)$ and $d(y',x)\leq d(y',\theta)$. Then
$$
d(y,y')
\leq
d(x,y)+d(x,y')
\leq
d(\theta,y)+d(\theta,y')
=
d(y,y'),
$$
so that we must have
$$
d(y,x)=d(y,\theta)=:a,
\quad
d(x,y')=d(\theta,y')=:b,
\quad
\textrm{and}
\quad
a+b=d(y,y').
$$
Thus, $x$ and~$\theta$ both belong to~$[y,y']^m_d=[y,y']_d$ and lie at the same distance~$a$ from~$y$. In a uniquely geodesic space, Proposition~\ref{PropSegments}(iii) then yields~$x=\theta$, which contradicts~$x\neq\theta$.

Consequently, for every pair~$(y,y')$ such that~$\theta\in[y,y']_d$, at most one of the points~$y,y'$ belongs to~$H_{x,\theta}$. If, moreover, $y=y'=\theta$, then none of them does, since~$\theta\in H_{x,\theta}$ would mean that~$d(\theta,x)\leq d(\theta,\theta)=0$, that is, $x=\theta$. Therefore, almost surely,
$$
\mathbb{I}[Y\in H_{x,\theta}]
+
\mathbb{I}[Y'\in H_{x,\theta}]
\leq
1
-
\mathbb{I}[Y=Y'=\theta].
$$
Taking expectations yields~$2P[H_{x,\theta}]\leq 1-m_\pi$. Since~$\theta\neq x$, we conclude that
$$
\Danch(x;P)\leq P[H_{x,\theta}]\leq\frac{1-m_\pi}{2},
$$
which establishes the upper bound for uniquely geodesic spaces.

Now let $\M$ be a complete connected finite-dimensional
Riemannian manifold without boundary. Consider a pair~$(y,y')$ such that~$\theta\in[y,y']_d$ and~$\theta\notin\{y,y'\}$ (we will refer to such pairs as \emph{interior pairs}). Since complete connected Riemannian manifolds are geodesic (Hopf--Rinow), Proposition~\ref{PropSegments}(ii) yields $d(y,y')=d(y,\theta)+d(\theta,y')$. Concatenating minimizing paths from $y$ to $\theta$ and from $\theta$ to $y'$ thus provides a path of length $d(y,\theta)+d(\theta,y')=d(y,y')$, that is, a length-minimizing path from~$y$ to~$y'$. Since length-minimizing curves parametrized by arc length are smooth geodesics, this path is a minimizing geodesic containing~$\theta$ in its interior. A minimizing geodesic cannot remain minimizing beyond an interior cut point, so that $\theta$ lies outside the cut loci of $y$ and $y'$. Hence, the distance functions $d(y,\cdot)$ and $d(y',\cdot)$ are smooth in a neighborhood of~$\theta$. Denoting by~$u=u(y,y')\in T_\theta\M$ the unit tangent vector at~$\theta$ pointing toward~$y'$ along this minimizing geodesic, the gradients at~$\theta$ of $d(y,\cdot)$ and $d(y',\cdot)$ are $u$ and $-u$, respectively.

Since $\M$ is connected and not a singleton,
its dimension $k$ is at least one. Write~$S_\theta:=\{v\in T_\theta\M:\langle v,v\rangle_\theta=1\}$ for the unit sphere of~$T_\theta\M$, and let~$\sigma_\theta$ be the uniform probability measure on~$S_\theta$ (for~$k=1$, $S_\theta$ consists of two unit vectors, each with mass~$1/2$). Denote by~$\mathcal I$ the set of interior pairs, that is,
$$
\mathcal I:=\{(y,y')\in\M\times\M:d(y,y')=d(y,\theta)+d(\theta,y'),\ y\neq\theta,\ y'\neq\theta\},
$$
which is Borel, as the intersection of a closed set and an open set. We claim that there exists~$v\in S_\theta$ such that
\begin{equation}
\pi\big\{(y,y')\in\mathcal I:\langle v,u(y,y')\rangle_\theta=0\big\}=0.
\label{eq:goodv}
\end{equation}

First, the map~$(y,y')\mapsto u(y,y')$ is continuous on~$\mathcal I$. Indeed, for~$(y,y')\in\mathcal I$, we showed that~$\theta\notin\Cut(y)$, which, by symmetry of the cut locus, is equivalent to~$y\notin\Cut(\theta)$. On the open set~$\M\setminus(\Cut(\theta)\cup\{\theta\})$, the map~$\Log_\theta$ (the inverse of~$\Exp_\theta$ restricted to the interior of the tangent cut locus) is smooth. Since~$-u(y,y')$ is the initial velocity of the unique minimizing geodesic from~$\theta$ to~$y$, we have~$u(y,y')=-\Log_\theta(y)/d(\theta,y)$. Consequently, the map~$(y,y',v)\mapsto\langle v,u(y,y')\rangle_\theta$ is continuous on~$\mathcal I\times S_\theta$, so that
$$
N:=\big\{(y,y',v)\in\mathcal I\times S_\theta:\langle v,u(y,y')\rangle_\theta=0\big\}
$$
is a Borel subset of~$\M\times\M\times S_\theta$.

Second, for each fixed~$(y,y')\in\mathcal I$, the section~$N_{(y,y')}:=\{v\in S_\theta:\langle v,u(y,y')\rangle_\theta=0\}$ is the intersection of~$S_\theta$ with the hyperplane orthogonal to~$u(y,y')$, that is, a great subsphere of dimension~$k-2$ (empty if~$k=1$). Hence,~$\sigma_\theta(N_{(y,y')})=0$.

Since~$\mathbb{I}[\cdot \in N]$ is nonnegative and Borel, and since~$\pi$ and~$\sigma_\theta$ are finite measures, Tonelli's theorem yields
$$
\int_{S_\theta}\pi\big(N^{v}\big)\dd\sigma_\theta(v)
=
(\pi\otimes\sigma_\theta)(N)
=
\int_{\mathcal I}\sigma_\theta\big(N_{(y,y')}\big)\dd\pi(y,y')
=0,
$$
where~$N^{v}:=\{(y,y')\in\mathcal I:(y,y',v)\in N\}$. Therefore,~$\pi(N^v)=0$ for~$\sigma_\theta$-almost every~$v\in S_\theta$, and in particular there exists~$v$ satisfying~(\ref{eq:goodv}). Fix such a~$v$ and put~$z_\varepsilon:=\Exp_\theta(\varepsilon v)$ for~$\varepsilon>0$.

Consider first an interior pair $(y,y')$ for which at least one of
$$
d(x,y)>d(\theta,y)
\qquad\text{or}\qquad
d(x,y')>d(\theta,y')
$$
holds. If the first inequality holds, then, by continuity,
$d(y,z_\varepsilon)<d(y,x)$ for all sufficiently small $\varepsilon$,
so $y\notin H_{x,z_\varepsilon}$. Likewise, if the second inequality
holds, then $y'\notin H_{x,z_\varepsilon}$ for all sufficiently small
$\varepsilon$. Thus at least one member of the pair is excluded from
$H_{x,z_\varepsilon}$. In the remaining case, the triangle inequality implies that  both distances tie. First variation thus gives
  $$
 d(y,z_\varepsilon)
 =
 d(y,\theta)+\varepsilon\langle v,u\rangle_\theta+o(\varepsilon)
 =
 d(y,x)+\varepsilon\langle v,u\rangle_\theta+o(\varepsilon)
   $$
  and
  $$
 d(y',z_\varepsilon)
 =
 d(y',\theta)-\varepsilon\langle v,u\rangle_\theta+o(\varepsilon)
 =
 d(y',x)-\varepsilon\langle v,u\rangle_\theta+o(\varepsilon).
  $$
Since the linear coefficient is nonzero almost surely, exactly one of these two endpoints is excluded from
$H_{x,z_\varepsilon}$ for all sufficiently small $\varepsilon$. If an endpoint equals $\theta$, it is excluded because $d(\theta,z_\varepsilon)=\varepsilon<d(\theta,x)$; on $\{Y=Y'=\theta\}$ both endpoints are excluded. Therefore, almost surely,
$$
 \limsup_{\varepsilon\to0}
\big(
 \mathbb{I}[Y\in H_{x,z_\varepsilon}]
+
 \mathbb{I}[Y'\in H_{x,z_\varepsilon}]
\big)
 \leq
 1
 -
 \mathbb{I}[Y=Y'=\theta].
$$
Taking expectations and applying bounded reverse Fatou along a sequence $\varepsilon\to0$ realizing the limsup, we obtain
$$
2\limsup_{\varepsilon\to0}P[H_{x,z_\varepsilon}]
\leq
\mathbb{E}
\bigg[
\limsup_{\varepsilon\to0}
\big(
\mathbb{I}[Y\in H_{x,z_\varepsilon}]
+
\mathbb{I}[Y'\in H_{x,z_\varepsilon}]
\big)
\bigg]
\leq
\mathbb{E}[1-\mathbb{I}[Y=Y'=\theta]]
=
1-m_\pi
.
$$
Since $z_\varepsilon\neq x$ for $\varepsilon$ small enough,
$$
\Danch(x;P)
\leq
\limsup_{\varepsilon\to0}P[H_{x,z_\varepsilon}]
\leq
\frac{1-m_\pi}{2},
$$
which establishes the upper bound in \eqref{eq:angular-bounds}.

Finally, assume that $P[\{\theta\}]=0$ in the Riemannian setting. Then $\pi[\mathcal I]=1$ and $m_\pi=0$. With $v$ satisfying \eqref{eq:goodv} and $z_\varepsilon=\Exp_\theta(\varepsilon v)$ as above, first variation shows that, for $\pi$-almost every pair $(y,y')$ and all sufficiently small $\varepsilon>0$, exactly one of the inequalities $d(y,z_\varepsilon)<d(y,\theta)$ and $d(y',z_\varepsilon)<d(y',\theta)$ holds, while the reverse strict inequality holds for the other endpoint. Consequently,
$$
\mathbb{I}[Y\in H_{\theta,z_\varepsilon}]
+
\mathbb{I}[Y'\in H_{\theta,z_\varepsilon}]
\to 1
\quad\text{almost surely}.
$$
Taking expectations and applying dominated convergence yields $P[H_{\theta,z_\varepsilon}]\to1/2$. Since $z_\varepsilon\neq\theta$ for all sufficiently small $\varepsilon>0$, we obtain $\Danch(\theta;P)\leq1/2$. The reverse inequality follows from the lower bound in \eqref{eq:angular-bounds}.
\end{proof}


\section{Proofs for Section~\ref{secDaiAnch}}
\label{supp:ProofSec4}


\subsection{Agreement on the canonical model spaces}

The proof of Theorem~\ref{thm:mainDaiAnch} requires the following lemma.

\begin{lemma}
    \label{Lem:mainDaiAnch}
Fix $u,v\in\R^{d+1}$ such that~$u\in\Hyp^d$,
$\langle v,v\rangle_L=-1$,
and
$\langle u,v\rangle_L<0$. Then, 
$v\in\Hyp^d$.
\end{lemma}

\begin{proof}[Proof of Lemma~\ref{Lem:mainDaiAnch}]
Write $u=(u_0,\bar u)$ and $v=(v_0,\bar v)$ with $\bar u,\bar v\in\R^d$, so that
$$
\langle u,u\rangle_L=-u_0^2+\|\bar u\|^2,
\qquad
\langle v,v\rangle_L=-v_0^2+\|\bar v\|^2,
\quad
\textrm{ and }
\quad
\langle u,v\rangle_L=
-u_0v_0+\langle\bar u,\bar v\rangle
.
$$
Since $\langle u,u\rangle_L=-1$ and $u_0>0$ (because $u\in \Hyp^d$), we have $u_0^2=1+\|\bar u\|^2>\|\bar u\|^2$, that is, $\|\bar u\|<u_0$. Since $\langle v,v\rangle_L=-1$, we have $v_0^2=1+\|\bar v\|^2>\|\bar v\|^2$, that is, $\|\bar v\|<|v_0|$, and in particular, $v_0\neq0$. Hence, by the Cauchy--Schwarz inequality in $\R^d$,
$$
|\langle\bar u,\bar v\rangle|\leq\|\bar u\|\,\|\bar v\|\leq\|\bar u\|\,|v_0|<u_0|v_0|.
$$
If~$v_0<0$, then
$$
\langle u,v\rangle_L
=
-u_0v_0+\langle\bar u,\bar v\rangle
=
u_0|v_0|+\langle\bar u,\bar v\rangle\geq u_0|v_0|-|\langle\bar u,\bar v\rangle|>0,
$$
which contradicts $\langle u,v\rangle_L<0$. Thus, $v_0>0$. Since~$\langle v,v\rangle_L=-1$, this establishes the result.
\end{proof}

\begin{proof}[Proof of Theorem~\ref{thm:mainDaiAnch}]
(i) The proof will be based on the following general argument.
Let $x\in\M$, $x'\neq x''$ with $x\in H_{x',x''}$, and suppose that there exist $z_k\in\M\setminus\{x\}$, $k\in\mathbb{N}_0$, such that
\begin{equation}
    \limsup_{k\to\infty}
    H_{x,z_k}
    :=
    \bigcap_{n=1}^\infty  
    \bigcup_{k=n}^\infty  
    H_{x,z_k}
    \subseteq H_{x',x''}
    \label{eq:limsup}
\end{equation}
(note that, if the sets $H_{x,z_k}$ decrease in $k$, then $\limsup_kH_{x,z_k}=\bigcap_kH_{x,z_k}$, so that~\eqref{eq:limsup} holds as soon as $\bigcap_kH_{x,z_k}\subseteq H_{x',x''}$).
For every~$k$, we have~$z_k\neq x$, hence~$\Danch(x;P)\leq P[H_{x,z_k}]$. Thus, \eqref{eq:limsup} yields
\begin{equation}
    \Danch(x;P)
    \leq
    \limsup_{k\to\infty}P[H_{x,z_k}]
    \leq
    P\bigg[\limsup_{k\to\infty}H_{x,z_k}\bigg]
    \leq
    P[H_{x',x''}]
    .
    \label{eq:obsB}
\end{equation}
Taking the infimum over all such $x',x''$ in~(\ref{eq:obsB}) then gives $\Danch(x;P)\leq\Ddai(x;P)$, hence, in view of~(\ref{RelationDaiAnch}), $\Danch(x;P)=\Ddai(x;P)$. To prove the result, it is thus sufficient to build,
in each of the cases~(a) $\M=\R^d$, (b) $\M=\Sph^d$, and (c) $\M=\Hyp^d$, a sequence $z_k\in\M\setminus\{x\}$ such that~(\ref{eq:limsup}) holds.
\vspace{2mm}

(a) $\M=\R^d$.		
Let $x'\neq x''$ in $\R^d$. For $y\in\R^d$,
\begin{align*}
    \|y-x''\|^2-\|y-x'\|^2
    &=
    \big(\|y\|^2-2\langle y,x''\rangle+\|x''\|^2\big)-\big(\|y\|^2-2\langle y,x'\rangle+\|x'\|^2\big)\\
    &=
    2\langle y,x'-x''\rangle-\big(\|x'\|^2-\|x''\|^2\big).
\end{align*}
Hence,
\begin{eqnarray}
    H_{x',x''}
    \!&\!\!=\!\!&\!
    \{y\in \R^d : \|y-x'\|\leq \|y-x''\|\}
    \nonumber
    \\[2mm]
    \!&\!\!=\!\!&\!
    \big\{y\in\R^d:\ 2 \langle y,x'-x''\rangle\geq \|x'\|^2-\|x''\|^2\big\}.
    \label{eq:cell-euclid}
\end{eqnarray}

Fix then $x\in\R^d$ and $x'\neq x''$ with $x\in H_{x',x''}$, that is, $2\langle x,x'-x''\rangle\geq\|x'\|^2-\|x''\|^2$. For $k\in\mathbb{N}_0$, put
\[
z_k:=x-t_k\,(x'-x''),
\quad
\text{ with}
\quad
t_k:=\frac{2\langle x,x'-x''\rangle-\|x'\|^2+\|x''\|^2+(1/k)}{\|x'-x''\|^2}>0
.
\]
Then, $z_k\neq x$, $x-z_k=t_k(x'-x'')$, and
\[
\|z_k\|^2=\|x\|^2-2t_k\langle x,x'-x''\rangle+t_k^2\|x'-x''\|^2,
\]
so that
\[
\|x\|^2-\|z_k\|^2=t_k\big(2\langle x,x'-x''\rangle-t_k\|x'-x''\|^2\big).
\]
By~\eqref{eq:cell-euclid}, applied to the pair $(x,z_k)$, and since $t_k>0$,
\begin{align*}
    y\in H_{x,z_k}
    &\Leftrightarrow
    2\langle y,x-z_k\rangle\geq\|x\|^2-\|z_k\|^2\\
    &\Leftrightarrow
    2t_k\langle y,x'-x''\rangle\geq t_k\big(2\langle x,x'-x''\rangle-t_k\|x'-x''\|^2\big)\\
    &\Leftrightarrow
    2\langle y,x'-x''\rangle\geq2\langle x,x'-x''\rangle-t_k\|x'-x''\|^2=\|x'\|^2-\|x''\|^2-\frac1k.
\end{align*}
Thus,
\[
H_{x,z_k}=\Big\{y\in\R^d:\ 2\langle y,x'-x''\rangle\geq\|x'\|^2-\|x''\|^2-\frac1k\Big\}.
\]
These sets decrease in $k$, and their intersection is $\{y\in\R^d:\ 2\langle y,x'-x''\rangle\geq\|x'\|^2-\|x''\|^2\}=H_{x',x''}$, so that~\eqref{eq:limsup} holds. This establishes the result for $\M=\R^d$.
\vspace{2mm}

(b) $\M=\Sph^d$. 
Let $x'\neq x''$ in $\Sph^d$. Since $\arccos$ is strictly decreasing on $[-1,1]$, for $y\in\Sph^d$ we have $\arccos\langle y,x'\rangle\leq\arccos\langle y,x''\rangle$ if and only if $\langle y,x'\rangle\geq\langle y,x''\rangle$. Hence,
\begin{eqnarray}
    H_{x',x''}
    \!&\!\!=\!\!&\!
    \{y\in \Sph^d : \arccos\langle y,x'\rangle\leq\arccos\langle y,x''\rangle\}
    \nonumber
    \\[2mm]
    \!&\!\!=\!\!&\!
    \{y\in\Sph^d: \langle y,x'-x''\rangle\geq0\}.
    \label{eq:cell-sphere}
\end{eqnarray}

We use orthogonal reflections: for $p\in\R^{d+1}\setminus\{0\}$ and $y\in\R^{d+1}$, let 
$$
R_p(y)=y-2\langle y,p\rangle \frac{p}{\|p\|^2}.
$$ 
The map $R_p$ is linear and preserves the inner product, since, for $y,y'\in\R^{d+1}$,
\[
\langle R_p(y),R_p(y')\rangle
=
\langle y,y'\rangle-\frac{2\langle y',p\rangle\langle y,p\rangle}{\|p\|^2}-\frac{2\langle y,p\rangle\langle p,y'\rangle}{\|p\|^2}+\frac{4\langle y,p\rangle\langle y',p\rangle\|p\|^2}{\|p\|^4}
=
\langle y,y'\rangle.
\]
In particular, $\|R_p(y)\|=\|y\|$, so that $R_p$ maps $\Sph^d$ into itself.

Now, fix $x\in\Sph^d$ and $x'\neq x''$ with $x\in H_{x',x''}$. By~\eqref{eq:cell-sphere}, $H_{x',x''}=\{y\in \Sph^d:\langle y,x'-x''\rangle\geq0\}$ and $\langle x,x'-x''\rangle\geq0$. For $k\in\mathbb{N}_0$, put
\[
z_k:=R_{q_k}(x)=x-\frac{2\langle x,q_k\rangle}{\|q_k\|^2}\,q_k
,
\qquad
\text{with}
\quad
q_k:=x'-x''+\frac1k x
.
\]
Since 
$$\langle x,q_k\rangle=\langle x,x'-x''\rangle+\frac1k\|x\|^2=\langle x,x'-x''\rangle+\frac1k>0,
$$ 
we have $q_k\neq0$, so that $z_k$ is well defined, and $z_k\in\Sph^d$ because $R_{q_k}$ maps $\Sph^d$ into itself. Moreover $z_k\neq x$, because $x-z_k=\frac{2\langle x,q_k\rangle}{\|q_k\|^2}q_k$ is a nonzero vector. By~\eqref{eq:cell-sphere}, applied to the pair $(x,z_k)$, $H_{x,z_k}=\{y\in\Sph^d:\langle y,x-z_k\rangle\geq0\}$. Since $x-z_k$ is a positive multiple of $q_k$,
\[
H_{x,z_k}=\{y\in\Sph^d:\ \langle y,q_k\rangle\geq0\}=\Big\{y\in\Sph^d:\ \langle y,x'-x''\rangle\geq-\frac1k\langle y,x\rangle\Big\}.
\]
We check~\eqref{eq:limsup} by showing that, if $y\notin H_{x',x''}$, then $y\notin \limsup_kH_{x,z_k}$. Let $y\in\Sph^d\setminus H_{x',x''}$, which implies $\langle y,x'-x''\rangle<0$. By the Cauchy--Schwarz inequality, $|\langle y,x\rangle|\leq\|y\|\|x\|=1$, so that $-\frac1k\langle y,x\rangle\geq-\frac1k$. For every $k>1/|\langle y,x'-x''\rangle|$,
\[
\langle y,x'-x''\rangle<-\frac1k\leq-\frac1k\langle y,x\rangle,
\]
which implies $y\notin H_{x,z_k}$. Hence, $y$ may belong to $H_{x,z_k}$ for finitely many $k$ only, that is, $y\notin\limsup_kH_{x,z_k}$. This proves~\eqref{eq:limsup}, which establishes the result for $\M=\Sph^d$ (note that the sets $H_{x,z_k}$ here need not be monotone in $k$, which is why the general argument at the beginning of the proof was formulated in terms of a~$\limsup$ argument).
\vspace{2mm}

(c) $\M=\Hyp^d$. 
Let $x'\neq x''$ in $\Hyp^d$. Recall $d(y,y')=\arccosh(-\langle y,y'\rangle_L)$, $\langle y,y\rangle_L=-1$ and $-\langle y,y'\rangle_L\geq1$ for any $y,y'\in \M$. Since $\arccosh$ is strictly increasing on $[1,\infty)$, for $y\in\Hyp^d$ we have $d(y,x')\leq d(y,x'')$ if and only if $-\langle y,x'\rangle_L\leq-\langle y,x''\rangle_L$, that is, if and only if $\langle y,x'-x''\rangle_L\geq0$. Hence,
\begin{equation}
    H_{x',x''}=\{y\in \Hyp^d : d(y,x')\leq d(y,x'')\}=\{y\in\Hyp^d:\ \langle y,x'-x''\rangle_L\geq0\}.
    \label{eq:cell-hyp}
\end{equation}

Now, let $p\in\R^{d+1}$ with $\langle p,p\rangle_L>0$, and put
\[
\rho_p(y)=y-\frac{2\langle y,p\rangle_L}{\langle p,p\rangle_L}\,p,\qquad y\in\R^{d+1}.
\]
The map $\rho_p$ is linear. For $y,y'\in\R^{d+1}$, bilinearity and symmetry of $\langle\cdot,\cdot\rangle_L$ give
\begin{align*}
    \langle\rho_p(y),\rho_p(y')\rangle_L
    &=
    \langle y,y'\rangle_L
    -\frac{2\langle y',p\rangle_L}{\langle p,p\rangle_L}\,\langle y,p\rangle_L
    -\frac{2\langle y,p\rangle_L}{\langle p,p\rangle_L}\,\langle p,y'\rangle_L
    \\
    &\qquad
    +\frac{4\langle y,p\rangle_L\langle y',p\rangle_L}{\langle p,p\rangle_L^2}\,\langle p,p\rangle_L
    \\
    &=
    \langle y,y'\rangle_L
    -\frac{4\langle y,p\rangle_L\langle y',p\rangle_L}{\langle p,p\rangle_L}
    +\frac{4\langle y,p\rangle_L\langle y',p\rangle_L}{\langle p,p\rangle_L}
    =
    \langle y,y'\rangle_L.
\end{align*}
If $y\in\Hyp^d$, then $\langle\rho_p(y),\rho_p(y)\rangle_L=\langle y,y\rangle_L=-1$ and
\[
\langle y,\rho_p(y)\rangle_L
=
\langle y,y\rangle_L-\frac{2\langle y,p\rangle_L}{\langle p,p\rangle_L}\,\langle y,p\rangle_L
=
-1-\frac{2\langle y,p\rangle_L^2}{\langle p,p\rangle_L}<0,
\]
so that $\rho_p(y)\in\Hyp^d$ by Lemma~\ref{Lem:mainDaiAnch}. Thus, $\rho_p$ maps $\Hyp^d$ into itself and preserves $\langle\cdot,\cdot\rangle_L$, hence the distance $d(y,y')=\arccosh(-\langle y,y'\rangle_L)$.

Fix $x\in\Hyp^d$ and $x'\neq x''$ with $x\in H_{x',x''}$. By~\eqref{eq:cell-hyp}, $H_{x',x''}=\{y\in \Hyp^d:\langle y,x'-x''\rangle_L\geq0\}$ and $\langle x,x'-x''\rangle_L\geq0$. For $k\in\mathbb{N}_0$, let
\[
q_k:=x'-x''-\frac1k x.
\]
Since $\langle x,x\rangle_L=-1$,
\[
\langle x,q_k\rangle_L=\langle x,x'-x''\rangle_L+\frac1k>0
\quad\text{and}\quad
\langle q_k,q_k\rangle_L=\langle x'-x'',x'-x''\rangle_L-\frac2k\langle x,x'-x''\rangle_L-\frac1{k^2}.
\]
Note that
\begin{equation*}
    \begin{aligned}
        \langle x'-x'',x'-x''\rangle_L&=\langle x',x'\rangle_L-2\langle x',x''\rangle_L+\langle x'',x''\rangle_L\\
        &=-2-2\langle x',x''\rangle_L=2\big(\cosh d(x',x'')-1\big)>0,
    \end{aligned}
\end{equation*}
because $d(x',x'')>0$. Therefore, $\langle q_k,q_k\rangle_L$ tends to $\langle x'-x'',x'-x''\rangle_L>0$ as $k\to\infty$. Fix $k_0$ such that $\langle q_k,q_k\rangle_L>0$ for every $k\geq k_0$. For $k\geq k_0$, put
\[
z_k=\rho_{q_k}(x):=x-\frac{2\langle x,q_k\rangle_L}{\langle q_k,q_k\rangle_L}\,q_k.
\]
Since $\rho_{q_k}$ maps $\Hyp^d$ into itself, $z_k\in\Hyp^d$. Moreover $z_k\neq x$, because $x-z_k=\frac{2\langle x,q_k\rangle_L}{\langle q_k,q_k\rangle_L}q_k$ is a positive multiple of $q_k$, and $q_k\neq0$ since $\langle x,q_k\rangle_L\neq0$. By~\eqref{eq:cell-hyp}, applied to the pair $(x,z_k)$, and since $x-z_k$ is a positive multiple of $q_k$,
\begin{eqnarray*}
\lefteqn{    
    H_{x,z_k}
    =
    \{y\in\Hyp^d:\ \langle y,x-z_k\rangle_L\geq0\}
    =
    \{y\in\Hyp^d:\ \langle y,q_k\rangle_L\geq0\}
    }
    \\[2mm]
    & & 
    \hspace{-2mm}
    =
    \Big\{y\in\Hyp^d:\ \langle y,x'-x''\rangle_L\geq\frac1k\langle y,x\rangle_L\Big\}
    =
    \Big\{y\in\Hyp^d:\ \langle y,x'-x''\rangle_L\geq-\frac1k\cosh d(y,x)\Big\}.
\end{eqnarray*}
For fixed $y$, the threshold $-\frac1k\cosh d(y,x)$ increases with $k$, because $\cosh d(y,x)\geq1>0$. Hence, the sets $H_{x,z_k}$, $k\geq k_0$, decrease in $k$. Their intersection consists of the points $y$ with $\langle y,x'-x''\rangle_L\geq-\frac1k\cosh d(y,x)$ for every $k\geq k_0$. Letting $k\to\infty$, this holds if and only if $\langle y,x'-x''\rangle_L\geq0$. Hence, $\bigcap_{k\geq k_0}H_{x,z_k}=H_{x',x''}$, so that~\eqref{eq:limsup} holds, which establishes the result for $\M=\Hyp^d$.
\vspace{2mm}

(ii) By part~(i) of the result, it suffices to show that the sets $H_{x',x''}$, $x'\neq x''$, are exactly the closed affine halfspaces of $\R^d$, resp., the closed hemispheres of $\Sph^d$. By~\eqref{eq:cell-euclid}--\eqref{eq:cell-sphere}, 
\begin{equation}
\label{hxxpp}
    H_{x',x''}=
    \big\{y\in\R^d:\ 2 \langle y,x'-x''\rangle\geq \|x'\|^2-\|x''\|^2\big\}
\quad \textrm{ on } \R^d
\end{equation}
and
\begin{equation}
\label{hxxpps}
H_{x',x''}=\big\{y\in\Sph^d : \langle y,x'-x''\rangle\geq 0 \big\}
\quad \textrm{ on } \Sph^d
.
\end{equation}
On $\R^d$, let $q\in \R^d\setminus\{0\}$, $c\in\R$, put $x':=(c/\|q\|^2+\frac12)\,q$ and $x'':=(c/\|q\|^2-\frac12)\,q$. Then, $x'-x''=q$ and $\|x'\|^2-\|x''\|^2=2c$, so that $H_{x',x''}=\{y\in \R^d:\langle y,q\rangle\geq c\}$.  Thus, any closed affine halfspace of $\R^d$ corresponds to some $H_{x',x''}$.
On $\Sph^d$, take $q\in \R^{d+1}\setminus\{0\}$, put $x':=q/\|q\|$ and $x'':=-q/\|q\|$. Then, $x'-x''=2q/\|q\|$, and $H_{x',x''}=\{y\in \Sph^d :\langle y,q\rangle\geq0\}$. Thus, any closed hemisphere of $\Sph^d$ corresponds to some $H_{x',x''}$.
Conversely, for~$x'\neq x''$, all $H_{x',x''}$ in~(\ref{hxxpp}) are closed affine halfspaces of $\R^d$, and all $H_{x',x''}$ in~(\ref{hxxpps}) are closed hemispheres of $\Sph^d$. This establishes the result.
\end{proof}


\subsection{Geometric characterization}

\begin{proof}[Proof of Proposition~\ref{prop:two-points}]
(i)
Fix~$x\in[y,y']_d$. By definition of the Pareto segment, no~$z\neq x$ can satisfy both~$d(z,y)<d(x,y)$ and~$d(z,y')<d(x,y')$. Hence, every such anchored cell~$H_{x,z}$ contains at least one of~$y$ and~$y'$, which implies that~$\Danch(x;P)\geq1/2$. 
Now, if $x\ne y$, then~$\Danch(x;P)\leq P[H_{x,y}]\leq 1/2$ since~$y\notin H_{x,y}$, whereas if~$x=y$, then~$\Danch(x;P)\leq P[H_{x,y'}]\leq 1/2$ since~$y'\notin H_{x,y'}$. Thus, $\Danch(x;P)=1/2$.

Fix then $x\notin[y,y']_d$. Let $r_y:=d(y,x)$, $r_{y'}:=d(y',x)$, and~$L=d(y,y')$. These distances are all positive. Also, Proposition~\ref{PropSegments} implies that~$r_y+r_{y'}>L$. On any minimizing geodesic from $y$ to $y'$, choose $z$ at distance $r_yL/(r_y+r_{y'})$ from $y$. Then, $z\neq x$, 
$$
 d(y,z)=\frac{r_yL}{r_y+r_{y'}}<r_y
 = d(y,x),
 \quad\!
 \textrm{ and }
 \quad\!
 d(y',z)
 =
L- d(y,z)
=
\frac{r_{y'}L}{r_y+r_{y'}}<r_{y'}
=
 d(y',x)
.
$$
It follows that~$y,y'\notin H_{x,z}$, hence that~$0\leq \Danch(x;P)\leq P[H_{x,z}]=0$.

(ii)
When the minimizing geodesic from $y$ to $y'$ is unique, $[y,y']_d$ is its image and is the set of all deepest points. Every subsegment is uniquely minimizing (an alternative minimizing subsegment, concatenated with the outer pieces, would indeed give another minimizing path from~$y$ to~$y'$). Hence, for any deepest point $x^*$ and any $x\in[y,y']_d$, the entire Pareto segment $[x^*,x]_d$ stays in $[y,y']_d$ and has constant depth $1/2$. If~$x\notin[y,y']_d$, then~$\Danch(x;P)=0$, so that we trivially have~$\Danch(w;P)\geq \Danch(x;P)$ for every $w\in[x^*,x]_d$. This proves~$(P_3)$.
\end{proof}

The geodesic assumption in Proposition~\ref{prop:two-points}(i)
cannot \label{beomitted} be omitted. Indeed, consider $\M=\{x,y,y'\}$, with pairwise different elements, equipped with the discrete metric $d(u,v)=\mathbb{I}[u\neq v]$, and let
$P=(\delta_y+\delta_{y'})/2$. Then, $[y,y']_d=\{y,y'\}$:
the point $x$ is dominated by~$y$, since
$d(y,y)<d(y,x)$ and $d(y',y)=d(y',x)$.
Nevertheless, the only challengers to $x$ are $y$ and $y'$,
and the corresponding anchored cells are
$H_{x,y}=\{x,y'\}$ and $H_{x,y'}=\{x,y\}$.
Both have $P$-probability $1/2$, so
$\Danch(x;P)=1/2$ although $x\notin[y,y']_d$.
The obstruction is that Pareto domination permits equality
in one distance, whereas excluding both atoms from an anchored
cell requires a challenger strictly closer to both.


The following result is the key geometric result to establish Theorem~\ref{thm:characterizationDaiAnch}.

\begin{proposition}
\label{prop:GeomRHS}
Let $(\M,d)$ be a complete connected smooth  finite-dimensional Riemannian
manifold without boundary, of dimension $d\geq1$. Assume that $U_{a,b}:=\{y\in\M:d(y,a)<d(y,b)\}$ is strongly geodesically convex for every $a\neq b$, in the sense that every minimizing geodesic segment whose endpoints belong to~$U_{a,b}$ is contained in~$U_{a,b}$. Then, up to multiplication of the distance by a positive constant,
$(\M,d)$ is isometric to $\R^d$, $\Hyp^d$, or $\Sph^d$.
\end{proposition}

For~$d\geq 2$, the proof requires the following lemma.

\begin{lemma}
\label{lem:bisectorTwoSided}
Let $(\M,d)$ be a complete connected smooth  Riemannian
manifold, and fix distinct $a,b\in\M$. Then, every point of the bisector
$B_{a,b}:=\{y\in\M:d(y,a)=d(y,b)\}$ can be approached from both
$U_{a,b}$ and $U_{b,a}$. Moreover, $\bar{U}_{a,b}\cap\bar{U}_{b,a}=B_{a,b}$.
\end{lemma}

\begin{proof}[Proof of Lemma~\ref{lem:bisectorTwoSided}]
Fix $x\in B_{a,b}$ and set $r=d(x,a)=d(x,b)>0$. By \citet[Corollary~6.21]{Lee2018}, there exists a unit-speed minimizing geodesic $\gamma:[0,r]\to\M$ from $x$ to $a$. For $0<t<r$, put $x_t=\gamma(t)$. Since $\gamma$ is minimizing, $d(x,x_t)=t$ and $d(x_t,a)=r-t$. The triangle inequality gives $r=d(x,b)\leq d(x,x_t)+d(x_t,b)=t+d(x_t,b)$, and therefore
$$
d(x_t,b)\geq r-t=d(x_t,a).
$$
Actually, this inequality must be strict for every~$0<t<r$. Indeed, if equality held for such a value of~$t$, concatenate $\gamma|_{[0,t]}$ with a unit-speed minimizing geodesic from $x_t$ to $b$, whose existence again follows from \citet[Corollary~6.21]{Lee2018}. The resulting curve from~$x$ to~$b$ would have length $t+d(x_t,b)=r=d(x,b)$ and would therefore be minimizing. Every unit-speed minimizing curve is a geodesic \citep[Theorem~6.4]{Lee2018}. This geodesic and~$\gamma$ would have the same initial velocity at $x$ and the same domain $[0,r]$. Uniqueness of geodesics with prescribed initial data \citep[Theorem~4.27]{Lee2018} would then imply that they coincide, hence that $a=b$, which is a contradiction. Thus, $d(x_t,a)<d(x_t,b)$, so $x_t\in U_{a,b}$ for every $0<t<r$. Since $x_t\to x$ as $t\searrow0$, the point $x$ is approached from~$U_{a,b}$. Reversing the roles of $a$ and $b$ shows that~$x$ is also approached from~$U_{b,a}$. Hence, $B_{a,b}\subset\bar{U}_{a,b}\cap\bar{U}_{b,a}$.
Conversely, if $x\in\bar{U}_{a,b}\cap\bar{U}_{b,a}$, then continuity of the distance functions gives $d(x,a)\leq d(x,b)$ and $d(x,b)\leq d(x,a)$. Thus $x\in B_{a,b}$, which proves the reverse inclusion.
\end{proof}


\begin{proof}[Proof of Proposition~\ref{prop:GeomRHS}]
Consider first the case $d=1$. Fix a point $p\in\M$ and a unit vector $w\in T_p\M$. Geodesic completeness, which is equivalent to metric completeness by the Hopf--Rinow theorem \citep[Theorem~6.19]{Lee2018}, produces a unit-speed geodesic $\gamma:\R\to\M$ satisfying $\gamma(0)=p$ and $\dot\gamma(0)=w$. Every point of $\M$ belongs to its image: indeed, every other point can be joined to $p$ by a unit-speed minimizing geodesic \citep[Corollary~6.21]{Lee2018}, whose initial velocity is either $w$ or $-w$. Uniqueness of geodesics with prescribed initial data implies that this geodesic coincides with a restriction of $t\mapsto\gamma(t)$ or $t\mapsto\gamma(-t)$. Thus, $\M$ is either a line or the quotient of a line by a discrete group of translations. It is therefore isometric to $\R$ or to a circle, up to multiplication of the distance by a positive constant. These are precisely $\R^1$ and $\Sph^1$ up to rescaling (recall that~$\Hyp^1$ is isometric to $\R^1$, so this covers all three models in dimension one).

We may thus restrict to the case~$d\geq 2$. 
Let $W\subset\mathcal M$ be an open uniformly normal neighborhood\footnote{Recall that this means that there is some $\delta>0$ such that $W$ is contained in a geodesic ball of radius~$\delta$ centered at each of its points. Such neighborhoods exist around every point of $\mathcal M$ by \citet[Lemma~6.14]{Lee2018}.}, and let $a,b\in W$ be distinct. We first show that, for every $p\in B_{a,b}\cap W$, there exists an open neighborhood $V\subset W$ of $p$ such that $B_{a,b}\cap V$ is a totally geodesic hypersurface. Fix such a point $p$.
Since $W$ is contained in a geodesic ball centered at both~$a$
and~$b$, the functions $y\mapsto \{d(y,a)\}^2$ and
$y\mapsto \{d(y,b)\}^2$ are smooth on $W$; see
\citet[Proposition~5.19 and Corollary~6.12]{Lee2018}. Moreover, every
two points of $W$ are joined by a unique minimizing geodesic
\citep[Proposition~6.11]{Lee2018}. Therefore, the function
$$
y\mapsto F_{a,b}(y):=\{d(y,a)\}^2-\{d(y,b)\}^2
$$
is smooth on $W$, and
$
B_{a,b}\cap W=\{y\in W:F_{a,b}(y)=0\}$.

For $c\in\{a,b\}$, we have $p\neq c$. Let then
$
\gamma_c(t)
=
\Exp_c(t\Log_c(p))$,
$0\leq t\leq1$, be the unique minimizing geodesic from $c$ to $p$. In normal coordinates centered at $c$, we have
$$
\left.\mathrm d\bigl(d(\,\cdot\,,c)\bigr)\right|_p(w)
=
\left\langle
\frac{\dot\gamma_c(1)}{\|\dot\gamma_c(1)\|},w
\right\rangle
=
\left\langle
\frac{\dot\gamma_c(1)}{d(p,c)},w
\right\rangle
$$
for every $w\in T_p\M$; here, the Gauss lemma \cite[Theorem~6.9]{Lee2018} shows that the radial vector field has unit length and is orthogonal to the geodesic spheres, \citet[Corollary~6.10]{Lee2018} identifies it with the gradient of the radial distance, and \citet[Corollary~6.12]{Lee2018} identifies the radial distance with $d(\,\cdot\,,c)$. Therefore,
$
\left.\mathrm d\bigl(d(\,\cdot\,,c)^2\bigr)\right|_p(w)
=
2\left\langle\dot\gamma_c(1),w\right\rangle$.
Reversing $\gamma_c$ gives the unique minimizing geodesic from $p$ to $c$, so that
$
\Log_p(c)=-\dot\gamma_c(1)$.
Consequently,
$$
\left.\mathrm d\bigl(d(\,\cdot\,,c)^2\bigr)\right|_p(w)
=
-2\left\langle\Log_p(c),w\right\rangle.
$$
Applying this identity with $c=a$ and $c=b$ yields
$$
\left.\mathrm dF_{a,b}\right|_p(w)
=
2\left\langle
\Log_p(b)-\Log_p(a),w
\right\rangle.
$$
Since $\Log_p$ is injective on the normal neighborhood containing $a$ and $b$, we have $\Log_p(a)\neq\Log_p(b)$.
In particular, taking
$
w_0=\Log_p(b)-\Log_p(a)
$
gives
$
\left.\mathrm dF_{a,b}\right|_p(w_0)
=
2\|\Log_p(b)-\Log_p(a)\|^2
>0$, so that $\left.\mathrm dF_{a,b}\right|_p\neq0$. Since $F_{a,b}$ is smooth on $W$, its differential is continuous, so there exists an open neighborhood $V\subset W$ of $p$ on which $\mathrm dF_{a,b}$ does not vanish. Consequently,
$$
B_{a,b}\cap V
=
\{y\in V:F_{a,b}(y)=0\}
$$
is a regular level set of $F_{a,b}|_V$, hence a smooth embedded hypersurface of $\M$; see \citet[Proposition~2.37]{Lee2018}.


By \citet[Theorem~6.17]{Lee2018}, we may shrink $V$ to an open geodesic ball centered at~$p$ that is geodesically convex. For this new choice of $V$, let $S:=B_{a,b}\cap V$. Any two points $x,y\in S$ are then joined by a unique minimizing geodesic $\gamma:[0,1]\to\M$ \citep[Proposition~6.11]{Lee2018} whose image lies in~$V$. We parametrize $\gamma$ with constant speed and show that its image also lies in $B_{a,b}$, hence in~$S$.
By Lemma~\ref{lem:bisectorTwoSided}, choose sequences $x_n,y_n\in U_{a,b}$ converging respectively to $x$ and $y$. Since $V$ is open and contains $x$ and $y$, we may discard finitely many terms and assume that $x_n,y_n\in U_{a,b}\cap V$. Let $\gamma_n:[0,1]\to\M$ be the unique minimizing geodesic from $x_n$ to $y_n$, parametrized with constant speed. By the assumed strong geodesic convexity of $U_{a,b}$ and the geodesic convexity of $V$,
$$
\gamma_n([0,1])\subset U_{a,b}\cap V.
$$
The minimizing geodesic depends smoothly on its endpoints, by the smoothness of the exponential map and its inverse in normal neighborhoods \citep[Proposition~5.19]{Lee2018}. Consequently, $\gamma_n(t)$ converges to $\gamma(t)$ for every~$t\in[0,1]$, and
$$
\gamma([0,1])\subset\bar{U}_{a,b}.
$$
Repeating the argument with sequences in $U_{b,a}\cap V$ gives
$
\gamma([0,1])
\subset
\bar{U}_{b,a}
$, which, by Lemma~\ref{lem:bisectorTwoSided}, yields
$$
\gamma([0,1])
\subset
\bar{U}_{a,b}\cap\bar{U}_{b,a}
=
B_{a,b}
.
$$
Since $\gamma([0,1])\subset V$, we conclude that $\gamma([0,1])\subset S$. Thus, every two points of $S$ are joined by a unique minimizing geodesic in $\M$, and this geodesic is entirely contained in $S$.

It remains to translate this property into total geodesicity. Let $\sigma$ be a geodesic of $S$ for its induced Riemannian metric. By \citet[Proposition~6.11]{Lee2018}, every sufficiently short subsegment of $\sigma$ is the unique minimizing geodesic in $S$ between its endpoints. Fix such a subsegment and denote its endpoints by $x$ and~$y$. The minimizing geodesic $\gamma$ from $x$ to~$y$ in $\M$ lies in $S$ by the preceding argument. Consequently, $d_S(x,y)\leq L(\gamma)=d_{\M}(x,y)$, where $d_S$ denotes the intrinsic distance on $S$. Since $d_{\M}(x,y)\leq d_S(x,y)$, we conclude that~$\gamma$ is also minimizing in $S$. This implies that~$\gamma$ is a geodesic of $S$ by \citet[Theorem~6.4]{Lee2018}, and uniqueness implies that~$\gamma$ coincides with the chosen subsegment of $\sigma$. Thus, every sufficiently short subsegment of every geodesic of $S$ is a geodesic of $\M$, and hence every geodesic of $S$ is a geodesic of $\M$. By \citet[Proposition~8.12]{Lee2018}, $S$ is totally geodesic.

By \citet[Theorem~3]{Beem1975}, a connected Riemannian manifold has constant sectional curvature if each point has a sufficiently small convex normal neighborhood $U$ such that $B_{a,b}\cap U$ is totally geodesic for every pair of distinct points $a,b\in U$. The preceding argument establishes this local condition. Consequently, $\M$ has constant sectional curvature, which we denote by $\kappa$.

Since $\M$ is complete, connected, and has constant sectional
curvature $\kappa$, the classification of complete
constant-curvature manifolds
\citep[Corollary~12.5]{Lee2018} gives
\begin{equation}
\label{eq:spaceFormQuotient}
\M=X_\kappa^d/\Gamma,
\end{equation}
where $X_\kappa^d$ is the simply connected constant-curvature model
$$
X_\kappa^d
=
\left\{
\begin{array}{ll}
\Sph^d(1/\sqrt{\kappa}) & \textrm{if }
\kappa>0\\
\R^d & 
\textrm{if }
\kappa=0\\
\Hyp^d(1/\sqrt{-\kappa}) & \textrm{if }
\kappa<0,
\end{array}
\right.
$$
and $\Gamma$ is a discrete subgroup of $\operatorname{Iso}(X_\kappa^d)$ acting freely on $X_\kappa^d$; here, $\operatorname{Iso}(X_\kappa^d)$ denotes the group of all bijective isometries of $X_\kappa^d$, equipped with composition. In the sequel, we denote the corresponding quotient map by
$
\pi:X_\kappa^d\to\M
$.


It remains to show that $\Gamma$ is trivial. We first establish that, for arbitrary distinct $a,b\in\M$, the bisector $B_{a,b}$ is a closed totally geodesic hypersurface.

Fix distinct $a,b\in\M$ and $x\in B_{a,b}$. Since $\pi$ is a local isometry, we may choose a sufficiently small open geodesically convex neighborhood $V$ of $x$ and coordinates $\phi:V\to D\subset\R^d$ in which geodesic segments are mapped to straight line segments ($\phi$ is thus a diffeomorphism). Such coordinates are provided by Euclidean, gnomonic spherical, or Klein hyperbolic coordinates, for~$\kappa=0$, $\kappa>0$, and~$\kappa<0$, respectively; see \citet[Sections~1.4, 2.2, and~6.1]{Ratcliffe2019}. The sets
$$
A_+:=\phi(U_{a,b}\cap V)
\qquad\text{and}\qquad
A_-:=\phi(U_{b,a}\cap V)
$$
are non-empty (by Lemma~\ref{lem:bisectorTwoSided}), open, disjoint, and convex (their convexity follows from the assumed strong geodesic convexity of the strict cells and the geodesic convexity of $V$).

By the separation theorem \citep[Theorem~11.3]{Rockafellar1970}, there is an affine hyperplane $\Pi$ of~$\R^d$ with $A_+$ and $A_-$ in opposite open halfspaces. Lemma~\ref{lem:bisectorTwoSided} implies that every point of $\phi(B_{a,b}\cap V)$ lies in $\Pi\cap D$. Conversely, every point of $\Pi\cap D$ belongs to neither $A_+$ nor $A_-$ and therefore represents a point of the bisector. Hence,
$$
\phi(B_{a,b}\cap V)=\Pi\cap D.
$$
Since $a,b$ were arbitrary and the argument applies at every point of $B_{a,b}$, every bisector is thus a smooth embedded totally geodesic hypersurface of $\M$ (whereas the earlier argument applied only within a common uniformly normal neighborhood containing $a$ and $b$). By continuity of the distance functions, $B_{a,b}$ is also closed.

Now, let $C$ be a connected component of $\pi^{-1}(B_{a,b})$. Since $\pi$ is a local isometry, $C$ is a smooth totally geodesic hypersurface of $X_\kappa^d$. Moreover, $B_{a,b}$ is closed, so $\pi^{-1}(B_{a,b})$ and its connected component $C$ are closed in $X_\kappa^d$. Since the ambient manifold $X_\kappa^d$ is complete, the induced Riemannian metric on $C$ is thus complete, too \citep[Problem~6-11(b)]{Lee2018}.
Fix $q\in C$. By the Hopf--Rinow theorem, $C$ is geodesically complete, so $\Exp_q^C$ is defined on all of $T_qC$. Furthermore, every point of the connected complete manifold $C$ can be joined to $q$ by an intrinsic minimizing geodesic \citep[Theorem~6.19 and Corollary~6.21]{Lee2018}. Hence, $C=\Exp_q^C(T_qC)$. By total geodesicity, each geodesic of $C$ is also a geodesic of $X_\kappa^d$. Uniqueness of geodesics with prescribed initial data therefore gives
$\Exp_q^C(v)=\Exp_q^{X_\kappa^d}(v)$ for every $v\in T_qC$.
Consequently,
$
C=\Exp_q^{X_\kappa^d}(T_qC)
$.
In the model space $X_\kappa^d$, this exponential image is exactly the complete totally geodesic hyperplane through $q$ with tangent space $T_qC$. Thus, every connected component of $\pi^{-1}(B_{a,b})$ is an entire model hyperplane.


Take $\gamma\in\Gamma\setminus\{\mathrm{id}\}$. In the Euclidean and hyperbolic cases, choose any $p\in X_\kappa^d$. In the spherical case, assume temporarily that $\gamma$ is not the antipodal map, and choose $p\in X_\kappa^d$ such that $\gamma p\neq-p$. In all cases, $\gamma p\neq p$ because the action of $\Gamma$ is free.
Let $\Sigma$ denote the geodesic sphere centered at $\gamma p$ and passing through $p$. This is a smooth hypersurface; see \citet[Sections~1.3, 2.1, and~3.2]{Ratcliffe2019}. Choose a sufficiently small geodesically convex open neighborhood $O$ of $p$ on which $\pi$ preserves distances. Since $d\geq2$, we may choose $b\in(\Sigma\cap O)\setminus\{p\}$ (in the spherical case, $\Sigma$ would reduce to $\{p\}$ if $\gamma p=-p$, which explains the additional exclusion). Thus,
\begin{equation}
\label{eq:gammaEquidistant}
d_{X_\kappa^d}(\gamma p,p)
=
d_{X_\kappa^d}(\gamma p,b).
\end{equation}
Since $\pi$ is injective on $O$, the points $a:=\pi(p)$ and $c:=\pi(b)$ are distinct. Since $\pi$ preserves distances on $O$, we have
$$
\pi^{-1}(B_{a,c})\cap O=M_{p,b}\cap O,
$$
where
$
M_{p,b}
:=
\{y\in X_\kappa^d:
d_{X_\kappa^d}(y,p)=d_{X_\kappa^d}(y,b)\}$.
In particular, the two hypersurfaces agree near the midpoint of $p$ and $b$, which belongs to $M_{p,b}\cap O$.
By the preceding paragraph, the corresponding connected component of
$\pi^{-1}(B_{a,c})$ is the entire hyperplane $M_{p,b}$. Thus, \eqref{eq:gammaEquidistant}  implies
$\gamma p\in\pi^{-1}(B_{a,c})$.
Since $\pi(\gamma p)=\pi(p)=a$, this gives $a\in B_{a,c}$, which is
impossible because
$
d(a,a)=0<d(a,c)$.
Thus, $\Gamma$ is trivial in the Euclidean and hyperbolic cases. In the
spherical case, the only remaining non-trivial possibility is $\Gamma=\{\mathrm{id},-\mathrm{id}\}$, which gives the real projective space $\RP^d$, with the metric\footnote{Since multiplying the distance by a positive constant preserves the strong geodesic convexity assumption, we may rescale the metric so that $\kappa=1$.}
$$
d_{\RP^d}([x],[y])
=
\arccos
\left(
\frac{|\langle x,y\rangle|}
     {\|x\|\|y\|}
\right);
$$
see \citet[Section~2.2]{Ratcliffe2019}. We conclude the proof by showing that it is incompatible with
the strong geodesic convexity assumption. To do so, let $e_1,e_2,e_3$ be mutually orthogonal unit vectors, take
$0<r<1$, and define
$a=[e_1]$, $b=[e_2]$, and $u_\pm=[e_3\pm r e_1]$.
Then,
$$
d_{\RP^d}(u_\pm,a)
=
\arccos\left(\frac{r}{\sqrt{1+r^2}}\right)
<
\frac{\pi}{2}
=
d_{\RP^d}(u_\pm,b),
$$
so that $u_+,u_-\in U_{a,b}$. The unique short minimizing geodesic from~$u_+$ to $u_-$ has midpoint~$[e_3]$, but
$
d_{\RP^d}([e_3],a)
=
d_{\RP^d}([e_3],b)
=
\frac{\pi}{2}$.
Thus, this minimizing geodesic leaves~$U_{a,b}$, a contradiction. The projective quotient is therefore
excluded, and $\Gamma$ is trivial.
\end{proof}

We can now prove Theorem~\ref{thm:characterizationDaiAnch}.

\begin{proof}[Proof of Theorem~\ref{thm:characterizationDaiAnch}]
In view of Proposition~\ref{prop:GeomRHS}, it is sufficient to show that every set~$U_{a,b}$ is strongly geodesically convex. Let $u,v\in U_{a,b}$ be distinct, and let $x$ lie on a minimizing geodesic segment from $u$ to $v$. Such a segment exists by \citet[Corollary~6.21]{Lee2018}. Since $x\in[u,v]^m_d$, Proposition~\ref{PropSegments}(i) yields $x\in[u,v]_d$. Hence, letting~$P_{u,v}:=\tfrac12(\delta_u+\delta_v)$, Proposition~\ref{prop:two-points}(i) gives
$$
\Danch(x;P_{u,v})=\frac12.
$$
If $x\notin U_{a,b}$, then $x\in H_{b,a}$, so that
$$
\Ddai(x;P_{u,v})
\leq P_{u,v}[H_{b,a}]
=0
<
\Danch(x;P_{u,v}).
$$
Since this contradicts the assumption that $\Ddai(\,\cdot\,;P)=\Danch(\,\cdot\,;P)$ for every Borel probability measure $P$ on $\M$, we must have $x\in U_{a,b}$, which establishes the result.
\end{proof}


\subsection{Convexity and centerpoint bounds}

\begin{proof}[Proof of Corollary~\ref{cor:P3models}]
Fix arbitrarily $x_0,x_1\in\M$ and $w\in[x_0,x_1]_d$. By Proposition~\ref{PropSegments}(ii), $w$ lies on a minimizing geodesic from~$x_0$ to~$x_1$. Consequently, \citet[Proposition~1]{DaiLopezPintado2023} entails that every set~$H_{x',x''}$ containing $w$ contains at least one of~$x_0$ and~$x_1$ (note that the proof of this proposition holds for any~$x_0,x_1\in\M$). Hence, for any~$x',x''$ with~$x'\neq x''$ and~$w\in H_{x',x''}$, we have
$$
P[H_{x',x''}]
\geq
\min\{\Ddai(x_0;P),\Ddai(x_1;P)\}
.
$$
Taking the infimum over all such sets~$H_{x',x''}$ then gives
$$
\Ddai(w;P)\geq\min\{\Ddai(x_0;P),\Ddai(x_1;P)\}
.
$$ 
This shows that~$\Ddai(\cdot;P)$ is Pareto-quasi-concave, so that its upper level sets~$\{y\in\M:\Ddai(y;P)\geq \alpha\}$ are Pareto-convex for any~$\alpha\geq 0$. The corresponding result for~$\Danch(\cdot;P)$ then follows from Theorem~\ref{thm:mainDaiAnch}.
\end{proof}


\begin{proof}[Proof of Proposition~\ref{prop:centerpoint}]
Put $\alpha=1/h(\M)$ and let $\mathcal K=\{K\in\mathcal H:\ P[K]>1-\alpha\}$. For any $m\in\{1,\ldots,h(\M)\}$ and $K_1,\dots,K_m\in\mathcal K$,
$$
P\Bigg[\bigcap_{i=1}^m K_i\Bigg]
=
1-P\Bigg[\bigcup_{i=1}^m K_i^c\Bigg]
\ge 
1-\sum_{i=1}^m P[K_i^c]
=
1-\sum_{i=1}^m (1-P[K_i])
>1-m\alpha\ge 0
.   
$$
Hence, every subfamily of at most $h(\M)$ members of $\mathcal K$
has a nonempty intersection. By Definition~\ref{def:hellynum},
every finite subfamily of $\mathcal K$ has a nonempty intersection.

We show that, under any of the two assumptions on $\M$, $\bigcap\mathcal K\neq\varnothing$.

(1) Assume first that $\M$ is compact.
Each $K=H_{x,x'}\in\mathcal K$ is closed. If $\bigcap\mathcal K$ were empty, then $\{K^c:K\in\mathcal K\}$ would be an open cover of~$\M$. By compactness, there would exist a finite cover of~$\M$, $\{K_1^c,\ldots,K_m^c\}$ say. Consequently, $K_1\cap\ldots\cap K_m=\varnothing$, which contradicts the fact that every finite subfamily of $\mathcal K$ has a nonempty intersection. Hence, $\bigcap\mathcal K\neq\varnothing$.

(2) Assume then that $\M$ is geodesic and proper. If it is bounded, then it is compact, and we may refer to the previous case. We may thus assume that $\M$ is unbounded. Fix $\mu\in \M$. There exists $\rho>0$ with $P[\bar B(\mu,\rho)]>1-\alpha$. The set $S=\{x\in \M:\ d(\mu,x)=3\rho\}$ is closed and bounded, hence compact, and it is nonempty because $\M$ is unbounded and geodesic. Choose a finite subcover of $S$, that is $x_1,\dots,x_k\in S$ with $S\subseteq\bigcup_{j=1}^kB(x_j,3\rho)$. 

Note that if $y\in \bar B(\mu,\rho)$, then, for every~$j=1,\ldots,k$, we have $d(y,x_j)\ge d(\mu,x_j)-d(\mu,y)\ge 3\rho-\rho>d(y,\mu)$, hence $y\in H_{\mu,x_j}$. Thus, for every~$j$, we have~$\bar B(\mu,\rho)\subseteq H_{\mu,x_j}$, hence $P[H_{\mu,x_j}]\geq P[\bar B(\mu,\rho)]>1-\alpha$. We conclude that $H_{\mu,x_j}\in \mathcal K$ for every~$j$.

Now, we show that 
\begin{equation}
    \label{cappp}
F_0:=\bigcap_{j=1}^k H_{\mu,x_j}
\subseteq \bar B(\mu,3\rho)
.
\end{equation}
To do so, let $y\in\M$ be any point with $d(\mu,y)>3\rho$, and let $s$ be the point at distance $3\rho$ from $\mu$ on a minimizing geodesic from $\mu$ to $y$. Then $s\in S$, so that $d(x_j,s)<3\rho=d(\mu,s)$ for some $j$, since the balls $B(x_1,3\rho),\dots,B(x_k,3\rho)$ cover $S$. Thus,
$$
d(x_j,y)
\leq 
d(x_j,s)+d(s,y)<
d(\mu,s)+d(s,y)
=
d(\mu,y)
.
$$
Consequently, $y\notin H_{\mu,x_j}$. Therefore, $y\notin F_0$, which establishes~(\ref{cappp}).

It follows from~(\ref{cappp}) that~$F_0$ is closed and bounded, hence compact. We use the following characterization of compactness: if $\mathcal F$ is a family of closed subsets of a compact space such that every finite subfamily of $\mathcal F$ has a common point, then all members of $\mathcal F$ have a common point (otherwise the complements of the members of $\mathcal F$ form an open cover of the space, a finite subcover exists, and the corresponding finite subfamily of $\mathcal F$ has no common point). We apply this to the compact space $F_0$ and to the family
$$
\mathcal F=\{K\cap F_0: K\in\mathcal K\}.
$$
First, each $K\cap F_0$ is closed in $F_0$, since $K$ is closed in $\M$. Second, every finite subfamily of $\mathcal F$ has a common point. Indeed, for $K_1,\dots,K_m\in\mathcal K$,
$$
(K_1\cap F_0)\cap\dots\cap(K_m\cap F_0)
=
K_1\cap\dots\cap K_m\cap H_{\mu,x_1}\cap\dots\cap H_{\mu,x_k},
$$
and the right-hand side is the intersection of $m+k$ sets in $\mathcal K$, and so is non-empty. The characterization therefore provides a point $c$ that belongs to $K\cap F_0$ for every $K\in\mathcal K$. In particular, $c\in K$ for every $K\in\mathcal K$, that is, $c\in\bigcap\mathcal K$.

In both~(1)--(2), we have thus proved that~$\bigcap\mathcal K\neq \emptyset$. We conclude the proof by showing that every $c\in\bigcap\mathcal K$ satisfies $\Danch(c;P)\ge\alpha$. Let $z\neq c$. Since $d(c,z)>0=d(c,c)$, we have $c\notin H_{z,c}$. As $c\in\bigcap\mathcal K$, we have $H_{z,c}\notin\mathcal K$, \emph{i.e.}, $P[H_{z,c}]\le1-\alpha$. Since $H_{c,z}\cup H_{z,c}=\M$,
$$
P[H_{c,z}] 
=
1-P[H_{z,c}]+P[H_{c,z}\cap H_{z,c}]
\ge 
1-P[H_{z,c}]
\ge
\alpha 
.
$$
Taking the infimum over $z\neq c$ gives $\Danch(c;P)\ge\alpha$. Hence, $\emptyset\neq\bigcap\mathcal K\subseteq R_{1/h(\M)}(P)$.
\end{proof}
\vspace{1mm}



\begin{proof}[Proof of Proposition~\ref{PropHellyNumbers}]
Before proving (i)--(iii), we start with the following general point. For a metric space~$\M$ and a positive integer~$k$, say that~$(\mathrm{H}_k)$ holds if, for every finite family $H_1,\dots,H_N\in\mathcal H$, the fact that every subfamily of at most~$k$ sets has a nonempty intersection implies that $\bigcap_{i=1}^N H_i\neq\emptyset$. For $k'\geq k$, the hypothesis of~$(\mathrm{H}_{k'})$ is stronger than that of~$(\mathrm{H}_k)$, so that $(\mathrm{H}_k)$ implies~$(\mathrm{H}_{k'})$. Consequently, $h(\M)=k$ as soon as
(1)~$(\mathrm{H}_k)$ holds, and
(2)~there exist $H_1,\dots,H_k\in\mathcal H$ such that $\bigcap_{i\neq j}H_i\neq\emptyset$ for every~$j$ but $\bigcap_{i=1}^kH_i=\emptyset$.
Indeed, every subfamily of at most $k-1$ of the sets in~(2) is contained in some $\{H_i:i\neq j\}$, so that (2) shows that $(\mathrm{H}_{k-1})$, hence $(\mathrm{H}_{k''})$ for every $k''\leq k-1$, fails.

(i) 
We will use Helly's theorem (see, \emph{e.g.}, \citealp[p.~102]{DGK1963}) that implies the following statement: if $\mathcal K$ is a finite family of at least $d+1$ convex subsets of~$\R^d$ such that every $d+1$ members of~$\mathcal K$ have a common point, then all members of~$\mathcal K$ have a common point. %
Every set in~$\mathcal H$ is a halfspace by~\eqref{eq:cell-euclid}, hence is convex, so that Helly's theorem yields~$(\mathrm{H}_{d+1})$. We then prove~$h(\R^d)=d+1$ by showing that
$$
E_j:=\{u\in\R^d:\ u_j\geq0\},
\ \,
 j=1,\dots,d,
\quad
\textrm{and}
\quad
E_{d+1}:=\{u\in\R^d:\ u_1+\cdots+u_d\leq-\tfrac12\}
$$
satisfy~(2) with $k=d+1$. First, every~$E_j$ belongs to~$\mathcal H$ since the last part of the proof of Theorem~\ref{thm:mainDaiAnch} establishes that every closed halfspace belongs to~$\mathcal H$. Now, if $u\in E_1\cap\dots\cap E_d$, then $u_1+\cdots+u_d\geq0$, so that $u\notin E_{d+1}$, which shows that~$\bigcap_{j=1}^{d+1}E_j=\emptyset$. Moreover, $w_{d+1}:=0\in\bigcap_{i\neq d+1}E_i$ and, for $j=1,\dots,d$, $w_j:=-\frac12e_j\in\bigcap_{i\neq j}E_i$, where $e_j$ denotes the $j$th vector of the canonical basis of~$\R^d$. Thus, $E_1,\dots,E_{d+1}\in\mathcal H$ indeed satisfy~(2) with $k=d+1$, which proves part~(i) of the result.
\vspace{2mm}

(ii) For $y\in\R^{d+1}$, write $y=(y_0,\bar y)$, with $\bar y\in\R^d$, and let $\mathbb B^d:=\{u\in\R^d:\|u\|<1\}$. Consider the map
$$
\kappa:\Hyp^d\to\mathbb B^d
:
y\mapsto\bar y/y_0.
$$
In \citet{Ratcliffe2019}, the time-like coordinate is the last one rather than the first one; up to this reordering of coordinates, $\kappa$ is the inverse of the gnomonic projection $\mu$ from the projective disk model onto the hyperboloid model \citep[Section~6.1, Equations~(6.1.1)--(6.1.2)]{Ratcliffe2019}. In particular, $\kappa$ is a bijection, with inverse $u\mapsto(1,u)/(1-\|u\|^2)^{1/2}$. Moreover, for $y\in\Hyp^d$ and $q=(q_0,\bar q)\in\R^{d+1}$,
$$
\langle y,q\rangle_L
=
-y_0q_0+\langle\bar y,\bar q\rangle
=
y_0
(\langle\kappa(y),\bar q\rangle-q_0).
$$
Since $y_0>0$ and $\kappa$ maps $\Hyp^d$ onto $\mathbb B^d$, this yields
\begin{equation}
\label{eq:KleinHalfspace}
\kappa\big(\{y\in\Hyp^d: \langle y,q\rangle_L\geq0\}\big)
=
\mathbb B^d\cap\{u\in\R^d: \langle u,\bar q\rangle \geq q_0\}.
\end{equation}

We first show that~$(\mathrm{H}_{d+1})$ holds. Let $H_1,\dots,H_N\in\mathcal H$ be such that every subfamily of at most $d+1$ of these sets has a nonempty intersection. Write $H_i=H_{x_i',x_i''}$. By~\eqref{eq:cell-hyp}, $H_i=\{y\in\Hyp^d:\langle y,q_i\rangle_L\geq0\}$ with $q_i:=x_i'-x_i''$. By~\eqref{eq:KleinHalfspace}, $K_i:=\kappa(H_i)$ is then the intersection of two convex subsets of~$\R^d$, hence is convex. Since $\kappa$ is injective, $\bigcap_{i\in I}K_i=\kappa(\bigcap_{i\in I}H_i)$ for every $I\subseteq\{1,\dots,N\}$. Thus, every subfamily of at most $d+1$ of the~$K_i$'s has a nonempty intersection, and Helly's theorem yields $\bigcap_{i=1}^NK_i\neq\emptyset$, that is, $\bigcap_{i=1}^NH_i\neq\emptyset$.

We turn to minimality, where the argument will make use of the sets~$E_j$ and points~$w_j$ defined in part~(i) of the proof. We first show that, for any $q\in\R^{d+1}$ with $\langle q,q\rangle_L>0$,
\begin{equation}
\label{eq:allhalfspacesHyp}
G_q:=\{y\in\Hyp^d:\ \langle y,q\rangle_L\geq0\}\in\mathcal H.
\end{equation}
Fix such a $q=(q_0,\bar q)$. Then, $\|\bar q\|^2>q_0^2$, so that $\bar q\neq0$. For $t>0$, the point $x_t:=(\cosh t,(\sinh t) \bar q/\|\bar q\|)$ belongs to~$\Hyp^d$ and satisfies $\langle x_t,q\rangle_L=\|\bar q\|\sinh t-q_0\cosh t$. Hence, $e^{-t}\langle x_t,q\rangle_L\to(\|\bar q\|-q_0)/2>0$ as $t\to\infty$. Fix then~$t$ such that $\langle x_t,q\rangle_L>0$, and put $x:=x_t(\in\Hyp^d)$ and $$
z
:=
\rho_q(x)
=
x-\frac{2\langle x,q\rangle_L}{\langle q,q\rangle_L}\,q
.
$$
As shown in part~(c) of the proof of Theorem~\ref{thm:mainDaiAnch}, $\rho_q(\cdot)$ preserves $\langle\cdot,\cdot\rangle_L$, so that $\langle z,z\rangle_L=\langle x,x\rangle_L=-1$; moreover, $\langle x,z\rangle_L=-1-2\langle x,q\rangle_L^2/\langle q,q\rangle_L<0$. Lemma~\ref{Lem:mainDaiAnch} then yields $z\in\Hyp^d$.
Moreover, $x-z=(2\langle x,q\rangle_L/\langle q,q\rangle_L)\,q$ is a nonzero positive multiple of~$q$. Hence, $z\neq x$ and, by~\eqref{eq:cell-hyp}, $H_{x,z}=\{y\in\Hyp^d:\langle y,x-z\rangle_L\geq0\}=G_q$, which establishes~\eqref{eq:allhalfspacesHyp}.

Now, let $q_j:=(0,e_j)$, $j=1,\dots,d$, and $q_{d+1}:=(\frac12,-1_d)$, with $1_d:=(1,\dots,1)\in\R^d$. Then $\langle q_j,q_j\rangle_L=1$ for $j=1,\ldots,d$, and $\langle q_{d+1},q_{d+1}\rangle_L=d-\frac14>0$. Therefore, \eqref{eq:allhalfspacesHyp} gives $G_{q_1},\dots,G_{q_{d+1}}\in\mathcal H$, whereas \eqref{eq:KleinHalfspace} gives $\kappa(G_{q_j})=\mathbb B^d\cap E_j$ for every~$j$. Since $\bigcap_{j=1}^{d+1}E_j=\emptyset$ and $w_j\in\mathbb B^d\cap(\bigcap_{i\neq j}E_i)$ for every~$j$, the sets $\mathbb B^d\cap E_j$, $j=1,\dots,d+1$, have an empty intersection, whereas any~$d$ of them have a common point. Since $\kappa$ is injective, the same holds for $G_{q_1},\dots,G_{q_{d+1}}$, which establishes~(2) with $k=d+1$. Thus, $h(\Hyp^d)=d+1$.
\vspace{2mm}

(iii) By the last part of the proof of Theorem~\ref{thm:mainDaiAnch}, the class~$\mathcal H$ of~$\Sph^d$ is the class of all closed hemispheres $\{y\in\Sph^d:\langle y,u\rangle\geq0\}$, with $u\in\R^{d+1}\setminus\{0\}$. We first show that, for any $u_1,\dots,u_N\in\R^{d+1}$,
\begin{equation}
\label{eq:hemispheresSteinitz}
\bigcap_{i=1}^N\{y\in\Sph^d: \langle y,u_i\rangle\geq0\}=\emptyset
\quad\Leftrightarrow\quad
0\in\operatorname{int}(\operatorname{conv}\{u_1,\dots,u_N\})
,
\end{equation}
where $\operatorname{int}$ denotes the ordinary Euclidean interior in $\R^{d+1}$. Write $C:=\operatorname{conv}\{u_1,\dots,u_N\}$, which is a compact convex subset of~$\R^{d+1}$. Assume first that $0\in\operatorname{int}C$, and that some $y\in\Sph^d$ satisfies $\langle y,u_i\rangle\geq0$ for every~$i$. Then, $-\varepsilon y\in C$ for some $\varepsilon>0$, that is, $-\varepsilon y=\sum_i\lambda_iu_i$ for some $\lambda_i\geq0$ with $\sum_i\lambda_i=1$. This gives $-\varepsilon=\langle y,-\varepsilon y\rangle=\sum_i\lambda_i\langle y,u_i\rangle\geq0$, a contradiction. Conversely, if $0\notin\operatorname{int}C$, then the separating hyperplane theorem (if $0\notin C$) or the supporting hyperplane theorem (if $0\in C\setminus\operatorname{int}C$) provides $v\neq0$ such that $\langle v,c\rangle\geq0$ for every $c\in C$. The point $y:=v/\|v\|$ then satisfies~$\langle y,u_i\rangle\geq0$ for all~$i$. This proves~\eqref{eq:hemispheresSteinitz}.

We now show that~$(\mathrm{H}_{2d+2})$ holds. By Steinitz's theorem \citep[result~3.2, p.~116]{DGK1963}, if a point belongs to the interior of the convex hull of a set $X\subseteq\R^n$, then it belongs to the interior of the convex hull of at most $2n$ points of~$X$. Let $H_i=\{y\in\Sph^d:\langle y,u_i\rangle\geq0\}$, $i=1,\dots,N$, be closed hemispheres such that every subfamily of at most $2d+2$ of them has a nonempty intersection. Assume, \emph{ad absurdum}, that $\bigcap_{i=1}^NH_i=\emptyset$. By~\eqref{eq:hemispheresSteinitz}, $0\in\operatorname{int}(\operatorname{conv}\{u_1,\dots,u_N\})$. Steinitz's theorem, applied with $n=d+1$ and~$X=\{u_1,\dots,u_N\}$, then provides $I\subseteq\{1,\dots,N\}$ with $|I|\leq2d+2$ and $0\in\operatorname{int}(\operatorname{conv}\{u_i:i\in I\}$). By~\eqref{eq:hemispheresSteinitz} again, $\bigcap_{i\in I}H_i=\emptyset$, a contradiction.

It remains to show minimality. Denote by $e_1,\dots,e_{d+1}$ the canonical basis of~$\R^{d+1}$, and consider the $2d+2$ closed hemispheres $H_j^s:=\{y\in\Sph^d: s\langle y,e_j\rangle\geq0\}$, $j=1,\dots,d+1$, $s\in\{-1,1\}$. A point~$y$ in all of them satisfies $\langle y,e_j\rangle=0$ for every~$j$, that is, $y=0\notin\Sph^d$. Hence, their intersection is empty. However, if $H_j^s$ is removed, then $-se_j$ belongs to every remaining hemisphere: its inner product with $e_i$ is zero for $i\neq j$, while it belongs to $H_j^{-s}$ since
$(-s)\langle-se_j,e_j\rangle=1$. This establishes~(2) with $k=2d+2$, so that $h(\Sph^d)=2d+2$.
\end{proof}



\section{Proofs for Section~\ref{sec:monotonicity}}
\label{supp:ProofSec5}

\begin{proof}[Proof of Proposition~\ref{prop:localization}.] 
(i) 
If $C=\{c\}$, then $P=\delta_c$ and
$\Danch(x;P)=\mathbb{I}[x=c]$, whereas
$\Danch^C(c;P)=1$ by convention.
All three assertions follow immediately.
We may therefore assume that $C$ contains at least two points. Fix then $x\in C$. Take $z\notin C$ and, from~(\ref{eq:domination-convex}),
choose~$q\in C$ such that $d(y,q)<d(y,z)$ for all $y\in C$.
If $q=x$, then $C\subseteq H_{x,z}$, so that
$P[H_{x,z}]=1\geq\Danch^C(x;P)$.
If~$q\neq x$, then $d(y,x)\leq d(y,q)<d(y,z)$ for any~$y\in H_{x,q}\cap C$, which yields 
$H_{x,q}\cap C \subseteq H_{x,z}\cap C$. By definition of~$\Danch^C(x;P)$, we thus have
$$
P[H_{x,z}]
=
P[H_{x,z}\cap C]
\geq 
P[H_{x,q}\cap C]
\geq
\Danch^C(x;P)
.
$$
The  definition of~$\Danch^C(x;P)$ implies that the same lower bound holds for challengers~$z$ in $C$. 
Taking the infimum over $z\neq x$ then proves that $\Danch(x;P)\geq\Danch^C(x;P)$. Conversely, restricting the challengers to $C$ gives
$$
\Danch(x;P)
=
\inf_{z\in\M\setminus\{x\}}P[H_{x,z}]
\leq
\inf_{z\in C\setminus\{x\}}P[H_{x,z}]
=
\inf_{z\in C\setminus\{x\}}P[H_{x,z}\cap C]
=
\Danch^C(x;P).
$$
This proves the depth identity for $x\in C$.
Fix then $x\notin C$. From~(\ref{eq:domination-convex}), pick~$q\in C$ such that $d(y,q)<d(y,x)$ for all $y\in C$. Then,
$H_{x,q}\cap C$ is the empty set. Since~$P[C]=1$, it follows that~$\Danch(x;P)\leq P[H_{x,q}]=P[H_{x,q}\cap C]=0$, which entails that~$\Danch(x;P)=0$. 

(ii) 
Let $x,x'\in C$, and say that $u$
dominates $w$ if $d(x,u)\leq d(x,w)$
and $d(x',u)\leq d(x',w)$, with at
least one strict inequality.
%
%
Fix $w\in C$ and suppose that $w$ is dominated by some $z\in\M$. If $z\in C$, then $w$ is already dominated within $C$. If $z\notin C$, then the corresponding point $q\in C$ from~\eqref{eq:domination-convex} satisfies
$$
d(x,q)<d(x,z)\leq d(x,w)
\qquad\textrm{and}\qquad
d(x',q)<d(x',z)\leq d(x',w),
$$
so that $q$ dominates $w$. Consequently, a point $w\in C$ is dominated by a point of $\M$ if and only if it is dominated by a point of $C$. Together with $[x,x']_d\subseteq C$ (Proposition~\ref{prop:localizing-geometry}(i), whose proof  is independent), this shows that the Pareto segment $[x,x']_d$ is the same whether computed in $\M$ or in $(C,d)$.

(iii) 
Assume that intrinsic upper regions are Pareto-convex in~$C$. For $\alpha>0$, Part~(i) of the result entails that the ambient upper regions  coincide with the intrinsic ones, hence part~(ii) of the result implies that the ambient upper regions are Pareto-convex, too. Pareto-convexity of the ambient upper regions for $\alpha\leq0$ trivially holds since these regions are~$\M$. Finally, if $x_*$ is a deepest
point and $x\in\M$, then $x$ and $x_*$
belong to $R_\alpha(P)$ for
$\alpha=\Danch(x;P)$, so that
$[x_*,x]_d\subseteq R_\alpha(P)$. Therefore,
 $\Danch$ satisfies $(P_3)$ at~$P$.
\end{proof}


\begin{proposition}
\label{prop:localizing-geometry}
Let $(\M,d)$ be a metric space, and let $C\subseteq\M$ be localizing. Then, (i) $C$ is closed and Pareto-convex; (ii) if, moreover, $\M$ is geodesic, then $C$ is strongly geodesically convex.
\end{proposition}

\begin{proof}[Proof of Proposition~\ref{prop:localizing-geometry}.]
(i)
We first prove that $C$ is closed. Assume \emph{ad absurdum} that there exists $z\in\overline C\setminus C$. By localization, there is a point $q\in C$ such that
$d(y,q)<d(y,z)$
for every $y\in C$.
Let $(y_m)$ be a sequence in $C$ converging to $z$. Then $0\leq d(y_m,q)<d(y_m,z)\to0$, and continuity of the distance gives $d(z,q)=0$. Hence, $z=q\in C$, a contradiction. Therefore, $C$ is closed.

We next prove Pareto-convexity. Fix $x,x'\in C$ and let $z\notin C$. By localization, there exists $q\in C$ such that
$d(x,q)<d(x,z)$ and $d(x',q)<d(x',z)$.
Thus, $q$ dominates $z$ relative to the endpoints $x$ and $x'$, so $z\notin [x,x']_d$. It follows that $[x,x']_d\subseteq C$. Since $x,x'\in C$ were arbitrary, $C$ is Pareto-convex.

(ii) If $\M$ is geodesic, then Proposition~\ref{PropSegments} yields $[x,x']_d=[x,x']_d^m$ for every $x,x'\in\M$. Since part~(i) gives $[x,x']_d\subseteq C$ whenever $x,x'\in C$, every minimizing geodesic segment with endpoints in $C$ is contained in $C$. Hence, $C$ is strongly geodesically convex.
\end{proof}


Some of the coming proofs require the  projection characterization on convex cones we now describe. Let~$K$ be a closed convex cone in~$\R^{d+1}$,  $v\in\R^{d+1}$, and~$w=\Pi_K(v)$ be its orthogonal projection on~$K$. For any $y\in K$ and $t\in[0,1]$, convexity of $K$ gives $(1-t)w+ty\in K$. Since $w$ minimizes the distance to~$v$, the function
$
t\mapsto \varphi(t)
=
\|v-\{(1-t)w+ty\}\|^2
=
\|v-w-t(y-w)\|^2
$
attains its minimum over $[0,1]$ at $t=0$. Therefore,
$
0
\leq
\varphi'(0)
=
-2\langle v-w,y-w\rangle$,
so that
\begin{equation}
\label{eq:projection-variational}
\langle v-w,y-w\rangle
\leq
0
\ \textrm{ for every }
y\in K.
\end{equation}
Since $K$ is a cone, both $0$ and $2w$ belong to $K$. Thus, 
$\langle v-w,w\rangle\geq0$
and
$\langle v-w,w\rangle\leq0$,
so that
$
\langle v-w,w\rangle=0$.
Combining this with~\eqref{eq:projection-variational} yields
\begin{equation}
\label{eq:projection-variational2}
\langle y,v\rangle
\leq
\langle y,w\rangle
\ \textrm{ for every }
y\in K.
\end{equation}
Note also that the orthogonality identity~$\langle v-w,w\rangle=0$ rewrites
\begin{equation}
\label{eq:projection-variational3}
\langle v,w\rangle=\|w\|^2.
\end{equation}
Conversely, if $w\in K$ satisfies~(\ref{eq:projection-variational}), then, for every $y\in K$,
$
\|v-y\|^2
=
\|v-w\|^2+\|w-y\|^2+2\langle v-w,w-y\rangle
\geq
\|v-w\|^2$,
so $w=\Pi_K(v)$. Thus, the inequalities~(\ref{eq:projection-variational}) characterize the Euclidean projection onto $K$.


\begin{proof}[Proof of Proposition~\ref{prop:domination-models}.]
Since necessity follows from Proposition~\ref{prop:localizing-geometry}, we only prove sufficiency and the final assertion concerning the spherical case.

Consider first $\mathcal X=\R^k$ or $\mathcal X=\Hyp^k_\kappa$. These spaces are Hadamard spaces. Let $C$ be a nonempty, closed, and strongly geodesically convex subset of~$\mathcal X$, and fix $z\notin C$. Then, $z$ admits a unique metric projection $q=\Pi_C(z)\in C$, and the projection inequality in  Hadamard spaces gives
$
\{d(y,z)\}^2
\geq
\{d(y,q)\}^2+\{d(q,z)\}^2$
for any $y\in C$;
see, \emph{e.g.}, Theorem~2.1.12 of \cite{Bacak2014}.
Since $z\notin C$, one has $d(q,z)>0$, and hence
$
d(y,q)<d(y,z)$ for any $y\in C$. 
Thus, $C$ is localizing.

Consider now $\mathcal X=\Sph^k_\kappa$. Since multiplying the distance by a positive constant does not affect localization or strong geodesic convexity, we may assume that $\mathcal{X}=\Sph^k$ is the unit sphere. 
If $C=\Sph^k$, then the localization condition is vacuous. 
Let then $C$ be a proper, 
nonempty, closed, and strongly geodesically convex subset of $\Sph^k$. The set $C$ cannot contain a pair of antipodal points, since strong geodesic convexity would then force it to contain every minimizing semicircle joining them, and hence the whole sphere.

Consider the cone
$$
K:=\{tc:t\geq0,\ c\in C\}
\subsetneq
\R^{k+1}
.
$$
Strong geodesic convexity and the absence of antipodal pairs imply that, for any~$c_1,\ldots,c_m\in C$ and any~$\lambda_1,\ldots,\lambda_m\geq 0$, if~$u=\sum_{\ell=1}^m \lambda_\ell c_\ell$ is nonzero, then the normalization~$u/\|u\|$ belongs to $C$ (this is checked by proceeding by induction on~$m$). Consequently, $K$ is a convex cone and $K\cap\Sph^k=C$. 
Since $C$ is closed, $K$ is also closed. 
Indeed, let $u_n=t_n c_n\in K$, where $t_n\geq0$ and $c_n \in C$, and suppose that $u_n\to u$. Since $\|c_n\|=1$, one has $t_n=\|u_n\|\to\|u\|$. If $u=0$, then $u\in K$. If $u\neq0$, then $t_n>0$ for all sufficiently large $n$, and
$$
c_n=\frac{u_n}{\|u_n\|}
\to 
\frac{u}{\|u\|}.
$$
Since $C$ is closed, $u/\|u\|\in C$, and therefore $u=\|u\|(u/\|u\|)\in K$. Hence, $K$ is closed.
Finally, $K$ is pointed (that is, it contains no complete line through the origin): if $u,-u\in K$ for some $u\neq0$, then $u/\|u\|$ and $-u/\|u\|$ would indeed be antipodal points of $C$.

It follows that $0\notin\operatorname{conv}(C)$. Indeed, otherwise there would exist $c_1,\ldots,c_m\in C$ and positive coefficients $\lambda_1,\ldots,\lambda_m$ such that $\sum_{\ell=1}^m \lambda_\ell c_\ell=0$, which would imply that
$$
-c_m = \sum_{\ell=1}^{m-1} \frac{\lambda_\ell}{\lambda_m} c_\ell
\in 
K
,
$$
hence would contradict pointedness of~$K$ (since~$c_m\in K$). Since $\operatorname{conv}(C)$ is convex and compact, strict separation provides a unit vector $v\in\R^{k +1}$ and a constant $\delta>0$ such that
$
\langle v,y\rangle\geq\delta$
for every $y\in C$.
Thus, $C$ is contained in the open hemisphere centered at $v$, which proves the final assertion of the proposition.

It remains to prove that $C$ is localizing in~$\Sph^k$. Let $w=\Pi_K(v)$ be the Euclidean projection of $v$ onto $K$. By~(\ref{eq:projection-variational2}), 
$$
\langle y,w\rangle
\geq
\langle y,v\rangle
\geq
\delta
\ \textrm{ for every }
y\in  C.
$$
In particular, $w\neq 0$. 
Fix then $z\in\Sph^k\setminus C$, and let $a=\Pi_K(z)$. Since $K\cap\Sph^k=C$ and~$z\in\Sph^k\setminus C$, one has $z\notin K$, hence~$z\neq a$. From~(\ref{eq:projection-variational2}), we have
$$
\langle y,a-z\rangle\geq0
\ \textrm{ for every }
y\in K
.
$$
Also, the identity~(\ref{eq:projection-variational3}) yields
$
1=\|z\|^2=\|a\|^2+\|z-a\|^2$,
so that $\|a\|<1$. Since $w\neq0$, there exists $t>0$ such that $\|a+tw\|=1$. Put $q:=a+tw$. Then, $q\in K\cap\Sph^k=C$, and
$$
\langle y,q-z\rangle
=
\langle y,a-z\rangle+t\langle y,w\rangle
\geq
t\delta
>
0
\ \textrm{ for every }
y\in C
.
$$
Since spherical distance is a strictly decreasing function of the Euclidean inner product, this implies that
$d(y,q)<d(y,z)$ for every~$y\in C$.
Hence, $C$ is localizing in $\Sph^k$, which completes the proof.
\end{proof}


\begin{proof}[Proof of Corollary~\ref{cor:positive}.]
(i) Since $C$ is localizing in $\M$ and $P[C]=1$, Proposition~\ref{prop:localization} gives
$$
\Danch(x;P)
=
\Bigg\{
\begin{array}{ll}
\Danch^C(x;P) & \textrm{if }x\in C \\
0 & \textrm{otherwise}.
\end{array}
$$
If $C$ is a singleton, then so is $C'$, and both intrinsic
depths equal one by convention. Otherwise, their equality
follows from $(P_1)$ in Proposition~\ref{prop:basic}, applied
to the bijective isometry $\Psi:C\to C'$. That is, in both cases, we have
$$
\Danch^C(x;P)
=
\Danch^{C'}(\Psi(x);\Psi_\#P)
\qquad\textrm{for every }x\in C,
$$
where $\Danch^{C'}$ denotes the anchored depth computed in $C'$.
By Proposition~\ref{prop:domination-models}, the set $C'$ is localizing in the model space~$\mathcal{X}$. Since $\Psi_\#P[C']=P[C]=1$, a second application of Proposition~\ref{prop:localization}, now in $\mathcal{X}$, yields
$$
\Danch^{C'}(u;\Psi_\#P)
=
\Danch^{\mathcal{X}}(u;\Psi_\#P)
\ \textrm{ for every }
u\in C'.
$$
Combining the preceding identities proves~\eqref{eq:model-support-depth}.

(ii)
Fix $\alpha>0$ and let $x,x'\in\M$ satisfy $\Danch(x;P)\geq\alpha$ and $\Danch(x';P)\geq\alpha$. By~\eqref{eq:model-support-depth}, one has $x,x'\in C$. 
If $w\in[x,x']_d$, then $w\in C$ (Proposition~\ref{prop:localizing-geometry}(i)). Proposition~\ref{prop:localization}(ii) then yields that $w$ belongs to the Pareto segment between $x$ and $x'$ computed intrinsically in $C$. Since $\Psi$ is an isometry, $\Psi(w)$ belongs to the intrinsic Pareto segment between $\Psi(x)$ and $\Psi(x')$ in $C'$. Since~$C'$ is localizing in $\mathcal{X}$ (Proposition~\ref{prop:domination-models}), another application of Proposition~\ref{prop:localization}(ii) gives
$
\Psi(w)
\in
[\Psi(x),\Psi(x')]_d$,
where the segment is computed in $\mathcal{X}$.
Pareto-convexity of the model-space upper region (Corollary~\ref{cor:P3models}) gives
$$
\Danch^{\mathcal{X}}(\Psi(w);\Psi_\#P)
\geq
\min
\!
\left\{
\Danch^{\mathcal{X}}(\Psi(x);\Psi_\#P),
\Danch^{\mathcal{X}}(\Psi(x');\Psi_\#P)
\right\}
,
$$
so that~\eqref{eq:model-support-depth} yields 
$$
\Danch(w;P)
\geq
\min
\!
\left\{
\Danch(x;P),
\Danch(x';P)
\right\}
\geq
\alpha.
$$
Thus, every positive upper depth region is Pareto-convex. For $\alpha\leq0$, the upper region is all of $\M$, so it is Pareto-convex as well. Consequently, all upper depth regions are Pareto-convex, and $\Danch$ satisfies $(P_3)$ at $P$.
\end{proof}


\begin{proof}[Proof of Proposition~\ref{prop:projective-acute}.]
Since $K$ is nonzero, $C'$ is nonempty. Moreover, $C'$ is closed as the intersection of the closed sets $K$ and $\Sph^d$. Fix $u,v\in C'$. By strict acuteness, $\langle u,v\rangle>0$, so $u$ and $v$ are not antipodal and are joined by a unique minimizing spherical geodesic. Every point on this geodesic is the normalization of a positive linear combination of~$u$ and~$v$. Since $K$ is a convex cone, all such combinations belong to $K$, and their normalizations therefore belong to $C'$. Hence, $C'$ is strongly geodesically convex in $\Sph^d$.

If $u,v\in C'$, then
$$
d_{\RP^d}([u],[v])
=
\arccos|\langle u,v\rangle|
=
\arccos\langle u,v\rangle
=
d_{\Sph^d}(u,v),
$$
where the second equality follows from strict acuteness. Thus, $p|_{C'}$ preserves distances and, in particular, is injective. Since its image is $C$, it is a bijective isometry from $C'$ to~$C$.

It remains to prove that $C$ is localizing in $\RP^d$. Fix $[z]\notin C$, with $z\in\Sph^d$. Let further $a:=\Pi_K(z)$ and $b:=\Pi_K(-z)$ be the Euclidean projections of $z$ and~$-z$ onto~$K$, respectively. From~(\ref{eq:projection-variational2})--(\ref{eq:projection-variational3}), we have
$$
\langle y,z\rangle
\leq
\langle y,a\rangle
\quad
\textrm{and}
\quad
-\langle y,z\rangle
\leq
\langle y,b\rangle
\quad \textrm{ for every }
y\in K
,
$$
and
$$
\langle z,a\rangle=\|a\|^2
\qquad\textrm{and}\qquad
\langle z,b\rangle=-\|b\|^2.
$$
Consequently, $0\leq\|z-(a-b)\|^2=1-\|a+b\|^2$, so that $\|a+b\|\leq1$.

We consider two cases.

(i) Suppose first that $a+b=0$. Strict acuteness implies that $a=b=0$, since otherwise $a$ and $b=-a$ would be two nonzero points of $K$ with negative inner product. The projection inequalities then give $\langle y,z\rangle=0$ for every $y\in C'$. Choose any $q\in C'$. Strict acuteness yields $\langle y,q\rangle>0=|\langle y,z\rangle|$ for every~$y\in C'$.

(ii) Suppose now that $a+b\neq0$, and put
$$
q=\frac{a+b}{\|a+b\|}.
$$
Since $K$ is a convex cone, $q\in K\cap\Sph^d=C'$. For every $y\in C'$,
$$
|\langle y,z\rangle|
\leq
\max\{\langle y,a\rangle,\langle y,b\rangle\}
\leq
\langle y,a+b\rangle
\leq
\langle y,q\rangle.
$$
At least one of the last two inequalities is strict. Indeed, if both $a$ and $b$ are nonzero, then strict acuteness gives $\langle y,a\rangle>0$ and $\langle y,b\rangle>0$, so that
$$
\max\{\langle y,a\rangle,\langle y,b\rangle\}
<
\langle y,a+b\rangle.
$$
If exactly one of $a$ and $b$ is nonzero, then $\|a+b\|<1$. Indeed, if~$a\neq 0$, then the Cauchy--Schwarz inequality yields~$\|a\|^2=\langle z,a\rangle<\|a\|$ ($a$ and~$z$ cannot be proportional since~$a\in K$ and~$z\notin K$), so that~$\|a+b\|=\|a\|<1$. Similarly, if~$b\neq 0$, then $\|b\|^2=-\langle z,b\rangle<\|b\|$, which yields~$\|a+b\|=\|b\|<1$. Therefore,
$$
\langle y,a+b\rangle
<
\left\langle y,\frac{a+b}{\|a+b\|}\right\rangle
=
\langle y,q\rangle.
$$
In either case, $\langle y,q\rangle>|\langle y,z\rangle|$ for every~$y\in C'$. Since $\arccos$ is strictly decreasing on $[0,1]$, it follows that $d_{\RP^d}([y],[q])<d_{\RP^d}([y],[z])$ for every~$y\in C'$. Thus, for the exterior point $[z]$, the point $[q]\in C$ satisfies $d([y],[q])<d([y],[z])$ for every $[y]\in C$. Hence, $C$ is localizing in $\RP^d$.
\end{proof}


\begin{theorem}
\label{thm:projective-characterization}
Let $C$ be a nonempty subset of $\RP^d$. The following assertions are equivalent:
(a) $C$ is localizing in $\RP^d$ and is isometric to a subset of $\Sph^k$ for some $k\geq1$;
(b) $C=p(K\cap\Sph^d)$ for some nonzero closed convex cone $K\subseteq\R^{d+1}$ that is strictly acute.
\end{theorem}

\begin{proof}[Proof of Theorem~\ref{thm:projective-characterization}.]
Assume first that~(b) holds, and put $C':=K\cap\Sph^d$. Proposition~\ref{prop:projective-acute} shows that $C$ is localizing in $\RP^d$ and that $p|_{C'}:C'\to C$ is a bijective isometry. Hence, $C$ is isometric to a subset of $\Sph^d$, and~(a) follows.

Conversely, assume that~(a) holds. By Proposition~\ref{prop:localizing-geometry}, the set $C$ is closed and strongly geodesically convex in $\RP^d$. In particular, $C$ is compact and path connected.
We first show that
\begin{equation}
\label{eq:projective-no-orthogonal}
d(x,y)<\frac{\pi}{2}
\ 
\textrm{ for every } x,y\in C.
\end{equation}
Assume \emph{ad absurdum} that $x=[u]$ and $y=[v]$ belong to $C$, where $u,v\in\Sph^d$ satisfy $\langle u,v\rangle=0$. Then, the projective midpoints
$$
m_+
:=
\left[\frac{u+v}{\sqrt2}\right]
\qquad\textrm{and}\qquad
m_-
:=
\left[\frac{u-v}{\sqrt2}\right]
$$
are distinct, and each lies on a minimizing geodesic between $x$ and $y$. Strong geodesic convexity therefore gives $m_+,m_-\in C$. Let $f:C\to \Sph^k$ be an isometry. In particular, $f$ is injective. Put $\bar{u}:=f(x)$, $\bar{v}:=f(y)$, and $\bar{w}_\pm:=f(m_\pm)$. Since $d_{\Sph^k}(\bar{u},\bar{v})=d(x,y)=\pi/2$, one has $\langle \bar{u},\bar{v}\rangle=0$. Moreover,
$d_{\Sph^k}(\bar{w}_\pm,\bar{u})=d(m_\pm,x)=\arccos(1/\sqrt2)$, so 
$\langle \bar{w}_\pm,\bar{u}\rangle=1/\sqrt2$. Since we obtain similarly $\langle \bar{w}_\pm,\bar{v}\rangle=1/\sqrt2$, we have
$$
\left\langle \bar{w}_\pm,\frac{\bar{u}+\bar{v}}{\sqrt2}\right\rangle
=
1.
$$
Since~$\bar{w}_\pm$ belong to~$\Sph^k$, this implies that $\bar{w}_+=(\bar{u}+\bar{v})/\sqrt2=\bar{w}_-$, which contradicts the injectivity of~$f$. This proves~\eqref{eq:projective-no-orthogonal}.

Fix now $c=[w]\in C$, with $w\in\Sph^d$, and let $H_w:=\{u\in\Sph^d:\langle w,u\rangle>0\}$. The quotient map $p$ restricts to a homeomorphism from $H_w$ onto $\{x\in\RP^d:d(x,c)<\pi/2\}$, since every projective point not orthogonal to $c$ has a unique unit lift whose inner product with $w$ is positive. By~\eqref{eq:projective-no-orthogonal}, $C$ is contained in this set. Hence, every $x\in C$ has a unique lift $\Psi(x)\in H_w$, and $\Psi$ is the restriction to $C$ of the inverse of $p|_{H_w}$. Putting $C':=\Psi(C)$, the map $\Psi:C\to C'$ is therefore a homeomorphism, with inverse $p|_{C'}:C'\to C$. In particular, $C'$ is compact, hence closed, and path connected.

We next show that
\begin{equation}
\label{eq:lift-strict-acute}
\langle u,v\rangle>0
\ \textrm{ for every }
u,v\in C'.
\end{equation}
For any~$u,v\in C'$, one has $\arccos|\langle u,v\rangle|=d(p(u),p(v))<\pi/2$ by~\eqref{eq:projective-no-orthogonal}, so the continuous function $(u,v)\mapsto\langle u,v\rangle$ does not vanish on $C'\times C'$. Since $C'$ is path connected, $C'\times C'$ is path connected, too. The inner product is positive on the diagonal of $C'\times C'$, so it must be positive everywhere, which proves~\eqref{eq:lift-strict-acute}.

The set $C'$ is strongly geodesically convex in $\Sph^d$. Indeed, fix $u,v\in C'$. By~\eqref{eq:lift-strict-acute}, $u$ and $v$ are joined by a unique minimizing spherical geodesic. Since $p$ is a local isometry, the projection of this minimizing spherical geodesic has length~$d_{\Sph^d}(u,v)$. Noting that~$d_{\Sph^d}(u,v)=
\arccos\langle u,v\rangle
=
\arccos|\langle u,v\rangle|
=d_{\RP^d}(p(u),p(v))$ by~\eqref{eq:lift-strict-acute}, the projection of the minimizing spherical geodesic is a minimizing projective geodesic joining~$p(u)$ and $p(v)$ in~$\RP^d$. Since $p(u),p(v)\in C$ and $C$ is strongly geodesically convex, this projected geodesic therefore lies in $C$.
This shows that, for any~$q$ on the minimizing spherical geodesic joining~$u$ and~$v$, we have~$p(q)\in C$. Since any such~$q$ is the normalization of a nonnegative linear combination of $u$ and $v$, one has $\langle w,q\rangle>0$, so $q=\Psi(p(q))$ is the distinguished lift of~$p(q)$, hence belongs to~$C'$. Since~$q$ is arbitrary, $C'$ is indeed strongly geodesically convex in $\Sph^d$. 

Consider then the cone
$$
K
:=
\{tu:t\geq0,\, u\in C'\}.
$$
Since~$C'$ is nonempty, $K$ is nonzero. Also, $K\cap\Sph^d=C'$, so $C=p(C')=p(K\cap\Sph^d)$. 
To prove that~(b) holds, it remains to show that $K$ is~(i) convex, (ii) closed, and (iii) strictly acute. 
(i) Let~$r,s\geq0$, $u,v\in C'$ and~$\lambda\in[0,1]$ such that~$q_\lambda:=(1-\lambda) ru + \lambda sv\neq 0$ (if~$q_\lambda$ is equal to zero, then it belongs to~$K$). Then, 
$$
q_\lambda
=
\|q_\lambda\|
\Big(
\frac{q_\lambda}{\|q_\lambda\|}
\Big)
\in K
,
$$
because~$q_\lambda/\|q_\lambda\|$ lies on the minimizing spherical geodesic between $u$ and $v$, hence belongs to~$C'$. Thus, $K$ is convex.
(ii) Let $t_nu_n\to z$, where $t_n\geq0$ and $u_n\in C'$. Then $t_n=\|t_nu_n\|\to\|z\|$. If $z=0$, then $z\in K$; otherwise, $t_n$ is positive for~$n$ large enough, and $u_n=t_nu_n/\|t_nu_n\|\to z/\|z\|\in C'$ because~$C'$ is closed. Thus, $z=\|z\|(z/\|z\|)\in K$. 
(iii) If $ru,sv\in K\setminus\{0\}$, then $r,s>0$ and~\eqref{eq:lift-strict-acute} gives
$
\langle ru,sv\rangle
=
rs\langle u,v\rangle
>
0$. Thus, $K$ is strictly acute. This concludes the proof that~(b) holds.
\end{proof}


\begin{proof}[Proof of Proposition~\ref{prop:torus-box}.]
For every $a\in\R^d$, the translation $u\mapsto u+a$ induces an isometry $T_a:\M\to\M$ through $T_a(p(u))=p(u+a)$. Since the localization property is invariant under isometries, applying $T_{-v}$ allows us to assume without loss of generality that $v=0$. Accordingly, we restrict throughout the proof to the case  
$$
C'
=
\prod_{i=1}^d
\,
[-r_i,r_i].
$$
The set $C'$ is a closed convex subset of $\R^d$, hence it is strongly geodesically convex in~$\R^d$.

We first prove that $p|_{C'}$ is an isometry. For $u,u'\in C'$, one has
$
|u_i-u_i'|
\leq
2r_i
<
L_i/2$ for~$i=1,\ldots,d$.
Consequently,
$$
\{d(p(u),p(u'))\}^2
=
\sum_{i=1}^d
\,
\min_{m\in\Z}|u_i-u_i'-mL_i|^2
=
\sum_{i=1}^d|u_i-u_i'|^2
=
\|u-u'\|^2
.
$$
Thus, $p|_{C'}$ preserves distances and, in particular, is injective. Since its image is $C$, it is a bijective isometry from $C'$ onto $C$, and its inverse $\Psi:C\to C'$ is also a bijective isometry.

It remains to prove that $C$ is localizing. We first consider the case~$d=1$, where we write~$L=L_1$ and~$r=r_1$, so that~$C'=[-r,r]$.
Consider a point outside $C=p(C')$, represented by $t\in[-L/2,L/2]$ with $|t|>r$. It is enough to consider $r<t\leq L/2$ (the case $-L/2\leq t<-r$ follows by reflection). 
Since
$2r-t<r$,
$-r<L-t-2r$,
and
$2r-t<L-t-2r$,
one may choose $q\in[-r,r]$ such that
\begin{equation}
\label{eq:circle-q-range}
2r-t<q<L-t-2r
.
\end{equation}
Let $y\in[-r,r]$ be arbitrary. Since~$t-y\in(0,L)$, 
$$
d_{\R/L\Z}(p(y),p(t))
=
\min_{m\in\Z}|t-y-mL|
=
\min\{t-y,L-t+y\}
.
$$
Recalling that $p|_{C'}$ is an isometry,
$$
d_{\R/L\Z}(p(y),p(q))
=
|y-q|.
$$
For every $y\in[-r,r]$, the lower bound in~\eqref{eq:circle-q-range} gives
$q>2r-t\geq2y-t$,
hence $y-q<t-y$. Since $q\leq r<t$, one also has $q-y<t-y$, and therefore 
$$
|y-q|<t-y
.
$$
Similarly, the upper bound in~\eqref{eq:circle-q-range} gives
$
q<L-t-2r\leq L-t+2y$,
hence $q-y<L-t+y$. Moreover, $q\geq-r>t-L$, where the strict inequality follows from $r<L/4$ and $t\leq L/2$, so $y-q<L-t+y$. Consequently, 
$$
|y-q|<L-t+y
.
$$
We conclude that
\begin{equation}
\label{eq:circle-domination}
d_{\R/L\Z}(p(y),p(q))
<
d_{\R/L\Z}(p(y),p(t))
\
\textrm{ for every }y\in[-r,r].
\end{equation}
Thus, the single point $p(q)\in C$ strictly dominates $p(t)$ on all of $C$, which proves that $C$ is localizing for $d=1$.

Consider then the case~$d\geq 2$. Fix $z\in\M\setminus C$, and choose a representative $t=(t_1,\ldots,t_d)$ with $t_i\in[-L_i/2,L_i/2]$. For each $i$, let $p_i:\R\to\R/L_i\Z$ denote the coordinate quotient map. If $p_i(t_i)\in p_i([-r_i,r_i])$, choose $q_i\in[-r_i,r_i]$ representing the same point. Otherwise, choose $q_i\in[-r_i,r_i]$ according to the one-dimensional construction above. Put $q=(q_1,\ldots,q_d)\in C'$. Since $z\notin C$, at least one coordinate of $z$ lies outside the corresponding arc, so that~\eqref{eq:circle-domination} is strict in at least one coordinate. Hence, for every $y=(y_1,\ldots,y_d)\in C'$,
$$
\begin{aligned}
\{d(p(y),p(q))\}^2
&=
\sum_{i=1}^d
\,
\{d_{\R/L_i\Z}
(p_i(y_i),p_i(q_i))\}^2\\
&<
\sum_{i=1}^d
\,
\{d_{\R/L_i\Z}(p_i(y_i),p_i(t_i))\}^2\\
&=
\{d(p(y),z)\}^2
.
\end{aligned}
$$
Thus, the point $p(q)\in C$ is strictly closer than $z$ to every point of $C$. Therefore, $C$ is localizing in $\M$.
\end{proof}


We turn to the proofs of Propositions~\ref{prop:spd-flats}--\ref{prop:spd-det}. Since $\Sympp(p)$ is a Hadamard manifold, its nonempty localizing subsets are precisely its closed geodesically convex subsets (Section~\ref{subseclocalizing}). The proofs of Propositions~\ref{prop:spd-flats}--\ref{prop:spd-det} will then make use of the following two points.
First, if a linear subspace $E\subseteq\mathrm{Sym}(p)$ satisfies $[X,[X,Y]]\in E$ for all $X,Y\in E$ (here, $[A,B]:=AB-BA$ is the \emph{commutator} of~$A,B$), then $\exp(E)$ is a totally geodesic and geodesically convex submanifold of $\Sympp(p)$; see \citet[Theorem~1.1(1)]{TumpachLarotonda2024}. Since $E$ is closed in $\mathrm{Sym}(p)$ and the matrix exponential is a diffeomorphism from $\mathrm{Sym}(p)$ onto $\Sympp(p)$, the set $\exp(E)$ is also closed in $\Sympp(p)$.
Second, for every nonsingular matrix $g$, the
congruence transformation
$A\mapsto gAg^\top$ is a bijective
isometry of $\Sympp(p)$,
with inverse $A\mapsto g^{-1}Ag^{-\top}$; see \citet[Lemma~9]{LimSepulchreYe2019}.
This map therefore maps geodesics onto geodesics and closed sets onto closed sets, hence closed geodesically convex sets onto closed geodesically convex sets.

\begin{proof}[Proof of Proposition \ref{prop:spd-flats}]
Let $E\subseteq\mathrm{Sym}(p)$ be the linear subspace of diagonal matrices. For $X,Y\in E$, we have $[X,Y]=0$, hence $[X,[X,Y]]=0\in E$. The definition of the matrix exponential readily shows that
$
\exp\bigl(\diag(s_1,\ldots,s_p)\bigr)
=\diag(e^{s_1},\ldots,e^{s_p})$
for every $s\in\R^p$, so that $\exp(E)=\{\diag(e^{s_1},\ldots,e^{s_p}): s\in\R^p\}$. By the criterion of \citet{TumpachLarotonda2024}, $\exp(E)$ is a closed geodesically convex set. Its image $C_g=g\exp(E)g^\top$ under the congruence by $g$ is therefore a closed geodesically convex, hence localizing, set.

The map $\Psi$ is well-defined, since
$g\diag(e^{s_1},\ldots,e^{s_p})g^\top=g\diag(e^{t_1},\ldots,e^{t_p})g^\top$
implies that~$s=t$ (recall that~$g$ is assumed to be invertible). It is onto $\R^p$ by definition of $C_g$. Since the congruence by $g$ is an isometry, 
\begin{eqnarray*}
\lefteqn{
\hspace{-9mm}
d(g\diag(e^{s_1},\ldots,e^{s_p})g^\top,g\diag(e^{t_1},\ldots,e^{t_p})g^\top)
=
d(\diag(e^{s_1},\ldots,e^{s_p}),\diag(e^{t_1},\ldots,e^{t_p}))  }
\\[2mm]
& & 
\hspace{-6mm}
=
\|\log(\diag(e^{t_1-s_1},\ldots,e^{t_p-s_p}))\|_F
=
\|\diag(t_1-s_1,\ldots,t_p-s_p)\|_F
=
\|t-s\|
\end{eqnarray*}
for every~$s,t\in\R^p$.
This shows that $\Psi$ is an isometry. In particular, it is injective. Therefore, it is a bijective isometry onto $\R^p$.
\end{proof}


\begin{proof}[Proof of Proposition \ref{prop:spd-det}]
Let $E\subseteq\mathrm{Sym}(2)$ be the linear subspace of traceless symmetric $2\times2$ matrices, and let $X,Y\in E$. Then, $[X,Y]^\top=YX-XY=-[X,Y]$, so that
\[
[X,[X,Y]]^\top
=
(X[X,Y])^\top-([X,Y]X)^\top
=-[X,Y]X+X[X,Y]
=[X,[X,Y]]
\]
is symmetric. Moreover, every commutator has trace zero, since $\tr(UV)=\tr(VU)$. Hence, $[X,[X,Y]]\in E$, and the criterion of \citet{TumpachLarotonda2024} shows that $\exp(E)$ is a closed geodesically convex set. Now,
\[
\exp(E)=\{A\in\Sympp(2):\ \det A=1\}=:N.
\]
Indeed, if $X\in E$, then~$\exp(X)\in\Sympp(2)$ and Jacobi's formula yields~$\det(\exp(X))=e^{\tr(X)}=1$, whereas if~$A\in N$, then $A=\exp(X)$ where the symmetric logarithm $X:=\log A$ satisfies $\tr(X)=\tr(\log A)=\log(\det A)=0$. 

For $A\in N$, the matrix $(s^{1/4}I)A(s^{1/4}I)^\top=s^{1/2}A$ has determinant $s$, and conversely every $B\in C_s$ is of this form with $A=s^{-1/2}B\in \exp(E)$. It follows that $C_s$ is the image of $\exp(E)$ under the congruence by $g:=s^{1/4}I$. Therefore, it is a closed geodesically convex, hence localizing, set, and $(C_s,d)$ is isometric to $(\exp(E),d)$. Finally, $\exp(E)$ is isometric to the hyperbolic plane up to a constant factor on distances; see \citet[Sections~2.3 and~3.3]{Moakher2005}.
\end{proof}


\begin{proof}[Proof of Proposition~\ref{prop:quadratic-profile}.]
(i) Fix $x=[u]$, choosing $u\in\Sph^2$ such that
$\langle\theta,u\rangle\geq0$. Pick then a challenger $z=[v]\neq x$, where the representative~$v\in\Sph^2$ is so that $\langle u,v\rangle\geq0$. Put $a=(u+v)/\|u+v\|$ and $b=(u-v)/\|u-v\|$. Both denominators are positive because $[u]\neq[v]$. Moreover, $\langle u+v,u-v\rangle=\|u\|^2-\|v\|^2=0$, so $a$ and $b$ are orthonormal. Since $d([y],[u])=\arccos|\langle u,y\rangle|$ and $\arccos$ is strictly decreasing, $[y]\in H_{[u],[v]}$ if and only if $|\langle u,y\rangle|\geq|\langle v,y\rangle|$. Squaring and factoring gives
$$
\langle u,y\rangle^2-\langle v,y\rangle^2
=
\langle u+v,y\rangle\langle u-v,y\rangle
=
\|u+v\|\,\|u-v\|\,\langle a,y\rangle\langle b,y\rangle.
$$
Thus, $[y]\in H_{[u],[v]}$ if and only if $\langle a,y\rangle\langle b,y\rangle\geq0$.

Let $Y$ be uniform on $\Sph^2$, and write $Y_a=\langle a,Y\rangle$ and $Y_b=\langle b,Y\rangle$. Using $\mathbb E[\langle\theta,Y\rangle^2]=1/3$ and the fact that the event $Y_aY_b=0$ has probability zero because it is contained in the union of two great circles, we obtain (denoting by~$U$ the uniform probability measure on~$\RP^2$)
$$
P[H_{[u],[v]}]
=
\int_{H_{[u],[v]}} 3\langle\theta,y\rangle^2\,\mathrm dU([y])
=
3\mathbb E[\langle\theta,Y\rangle^2\mathbb{I}[Y_aY_b\geq0]]
=
\frac12+\frac32\mathbb E[\langle\theta,Y\rangle^2
\operatorname{sgn}(Y_aY_b)]
.
$$
To evaluate the last expectation, expand $\langle\theta,Y\rangle^2$ in an orthonormal basis containing $a$ and $b$. Every term except $2\langle\theta,a\rangle\langle\theta,b\rangle Y_aY_b$ is even in at least one of $Y_a$ and $Y_b$. Reflecting that coordinate leaves the law of $Y$ unchanged and reverses $\operatorname{sgn}(Y_aY_b)$, so the contribution of that term is zero. Thus,
$$
P[H_{[u],[v]}]
=
\frac12
+
3
\langle\theta,a\rangle
\langle\theta,b\rangle
\mathbb E[|Y_aY_b|]
.
$$
By rotational symmetry, $(Y_a,Y_b)$ has the same distribution as~$Z=(Y_1,Y_2)$, where~$Y_\ell$ is the $\ell$th marginal of~$Y$. Writing
$Z=R(\cos T,\sin T)$, where~$T$ takes its values in~$[0,2\pi)$, the random variables~$R=\|Z\|=\sqrt{Y_1^2+Y_2^2}$ and $T$ are mutually independent, and~$T$ is uniformly distributed over~$[0,2\pi)$. This gives
$$
\mathbb E[|Y_1Y_2|]
=
\frac{\mathbb E[Y_1^2+Y_2^2]}{2\pi}\int_0^{2\pi}|\cos t\sin t|
\,
dt
=
\frac{2}{3\pi}
,
$$
hence
$$
P[H_{[u],[v]}]
=
\frac12+\frac{2}{\pi}\langle\theta,a\rangle\langle\theta,b\rangle.
$$

It remains to minimize $\langle\theta,a\rangle\langle\theta,b\rangle$ over the challengers $[v]\neq[u]$. Since~$\langle u,v\rangle\geq 0$, we have $v=\cos(2t)u+\sin(2t)h$ for some $t\in(0,\pi/4]$ and some unit vector~$h$ orthogonal to~$u$. Then, $a=\cos(t)u+\sin(t)h$ and $b=\sin(t)u-\cos(t)h$. Letting~$k:=\langle\theta,h\rangle$ and $c:=\cos r$, with~$r=d([\theta],[u])=\arccos(\langle\theta,u\rangle)$, we thus have
\begin{eqnarray}
\langle\theta,a\rangle\langle\theta,b\rangle
\nonumber
\!&\!\!=\!\!&\!
(c\cos t+k\sin t)(c\sin t-k\cos t)\\[2mm]
\!&\!\!=\!\!&\!
(c^2-k^2) \sin t \cos t
+
ck ((\sin t)^2-(\cos t)^2)
\nonumber
\\[2mm]
\!&\!\!=\!\!&\!
\frac12(c^2-k^2)\sin(2t)-ck\cos(2t)
.
\label{blockss}
\end{eqnarray}
Also, $k=\langle\theta-cu,h\rangle$, so that
$
|k|
\leq
\|\theta-cu\|
=
\sqrt{1+c^2-2c\langle\theta,u\rangle}
=
\sqrt{1-c^2}
=
s
$, with~$s:=\sin r$.

If $r\in[0,\frac{\pi}{4}]$, then $c\geq s\geq|k|$, so the first term in~(\ref{blockss}) is nonnegative. Also, $|ck\cos(2t)|\leq c|k|\leq cs$, so that~$\langle\theta,a\rangle\langle\theta,b\rangle\geq -cs$. Now, choose $h:=(\theta-cu)/s$ if $s>0$, whereas if~$s=0$, choose~$h$ as an arbitrary unit vector orthogonal to~$u$. In both cases, we have $k=s$. Letting $t\searrow0$ then provides $\langle\theta,a\rangle\langle\theta,b\rangle\to -cs$. This shows that
$$
 \Danch(x;P)
 =
\inf_{[v]\neq [u]}
P[H_{[u],[v]}]
=
\frac12-\frac{2cs}{\pi}
=
\frac12-\frac{\sin(2r)}{\pi}
.
$$

If $r\in(\frac{\pi}{4},\frac{\pi}{2}]$, rewriting the inequality~$\langle\theta,a+b\rangle^2\geq 0$ then applying Cauchy--Schwarz yields
$$
\langle\theta,a\rangle\langle\theta,b\rangle
\geq
-\frac12
(\langle\theta,a\rangle^2+\langle\theta,b\rangle^2)
\geq
-\frac12
.
$$
Choose $h=(\theta-cu)/s$ and $t=r-\frac{\pi}{4}\in(0,\frac{\pi}{4}]$, so that the corresponding~$v$ provides a valid challenger. Since $\theta=\cos(r)u+\sin(r)h$, this choice gives
$$
\langle\theta,a\rangle=\cos(r-t)=\frac1{\sqrt2}
\qquad\textrm{and}\qquad
\langle\theta,b\rangle=\sin(t-r)=-\frac1{\sqrt2}.
$$
Thus, the lower bound $-1/2$ is attained, so that
$$
\Danch(x;P)
=
\inf_{[v]\neq [u]}
P[H_{[u],[v]}]
=
\frac12-\frac{1}{\pi}
.
$$
This proves part~(i) of the result.

(ii) Put $m:=1/2-1/\pi$. The profile in~\eqref{eq:quadratic-profile} decreases strictly from $1/2$ to $m$ on $[0,\pi/4]$ and equals $m$ thereafter. Thus, $R_\alpha(P)=\RP^2$ if $\alpha\leq m$, and $R_\alpha(P)=\emptyset$ if $\alpha>1/2$. For $m<\alpha\leq1/2$, it is the closed projective ball centered at $[\theta]$ with radius $\rho=\frac12\arcsin(\frac{\pi}{2}-\alpha \pi)<\pi/4$. To see that this ball is Pareto-convex, consider the closed convex cone
$$
K_\rho=\{u\in\R^3:\langle\theta,u\rangle\geq\|u\|\cos\rho\}.
$$
The unit vectors in this cone are within spherical distance $\rho$ of $\theta$. Any two such unit vectors therefore have spherical distance at most $2\rho<\pi/2$, so $K_\rho$ is strictly acute. Its unit section projects onto the closed projective ball of radius $\rho$, so that this ball is localizing by Proposition~\ref{prop:projective-acute}, hence Pareto-convex by Proposition~\ref{prop:localizing-geometry}(i).
This shows that every upper depth region is Pareto-convex. In particular, if $x_*$ is deepest and $x$ is arbitrary, then $x_*$ and $x$ both belong to $R_{\Danch(x;P)}(P)$. This region contains their Pareto segment, which proves that~$(P_3)$ holds at~$P$.
\end{proof}


It remains to show that, on flat tori, on the projective space, and on the set of positive definite matrices, $\Danch$ does not satisfy~$(P_3)$ at every~$P$. We will do so by applying in each of these spaces the following lemma.


\begin{lemma}
\label{lem:P3-failures}
Let $x_*,y,y',x,w,z$ be pairwise different points of~$\M$ satisfying
\begin{enumerate}
\item[{\rm (a)}] $x\in[y,y']^m_d$,
\item[{\rm (b)}] $w\in[x_*,x]^m_d$,
\item[{\rm (c)}] $d(z,p)<d(w,p)$ for $p\in\{x_*,y,y'\}$.
\end{enumerate}
Let $P=\frac14\delta_y+\frac12\delta_{x_*}+\frac14\delta_{y'}$. Then, 
(i) $x_*$ is an angular symmetry center of~$P$;
(ii) 
$x_*$ maximizes $\mu\mapsto \Danch(\mu;P)$; 
(iii)
if~$\theta\neq x_*$ is an angular symmetry center of~$P$, then it is a deepest point, too;
(iv)
$w\in[x_*,x]_d$;
(v)
$\Danch(w;P)=0<\frac14\leq\Danch(x;P)$. 
Hence, at~$P$, $\Danch$ satisfies~$(P_2)$ but it violates $(P_3)$.
\end{lemma}
\vspace{1mm}


\begin{proof}
(i) Consider the coupling
$
\pi
=
\frac14(
\delta_{(x_*,y)}+\delta_{(y,x_*)}
+\delta_{(x_*,y')}+\delta_{(y',x_*)}
)$.
Its two marginals equal~$P$, and $x_*$ is an endpoint of every pair in the support of~$\pi$. Hence, $x_*$ is an angular symmetry center of~$P$.

(ii) For every~$z'\neq x_*$, $H_{x_*,z'}$ contains $x_*$, so $\Danch(x_*;P)\geq\frac12$. If $q\neq x_*$, then $x_*\notin H_{q,x_*}$, so $\Danch(q;P)\leq P[H_{q,x_*}]\leq\frac12$. Hence, $x_*$ is a deepest point.

(iii) Let $\theta\neq x_*$ be an angular symmetry center of~$P$, and let~$\tilde\pi$ be a corresponding self-coupling. Under~$\tilde\pi$, the events that the first coordinate equals~$x_*$ and that the second coordinate equals~$x_*$ then each have probability $1/2$. Their intersection is $\{(x_*,x_*)\}$, which has probability zero (since~$\theta\notin \{x_*\}=[x_*,x_*]_d$). Therefore, 
their union, the event that at least one coordinate is~$x_*$, has $\tilde\pi$-probability one. Since the $\tilde\pi$-probability that both coordinates are~$x_*$ is equal to zero, the event that exactly one coordinate is~$x_*$ has $\tilde\pi$-probability one. 

It follows that~$\tilde\pi[\{(x_*,y)\}]=P[\{y\}]>0$ and~$\tilde\pi[\{(x_*,y')\}]=P[\{y'\}]>0$, hence that
$$
\theta\in[x_*,y]_d\cap[x_*,y']_d.
$$
If $d(y,\theta)\geq d(y,x_*)$, then $x_*$ would dominate~$\theta$ relative to~$x_*$ and~$y$, contradicting $\theta\in[x_*,y]_d$. Thus, $d(y,\theta)<d(y,x_*)$, and, by the same argument, $d(y',\theta)<d(y',x_*)$. It follows that, among the three atoms, $H_{x_*,\theta}$ contains only
$x_*$, so that
$\Danch(x_*;P)\leq P[H_{x_*,\theta}]=1/2$.
 Together with part~(ii), this gives $\Danch(x_*;P)=1/2$, which shows that the maximal depth is~$1/2$. Recalling that the lower bound in Theorem~\ref{thm:angular-maximality} holds on every metric space, this lower bound entails that~$\Danch(\theta;P)\geq 1/2$. Therefore, $\Danch(\theta;P)=1/2$, so~$\theta$ is a deepest point.

(iv) Assume \emph{ad absurdum} there exists $q$ such that $d(x_*,q)\leq d(x_*,w)$ and $d(x,q)\leq d(x,w)$, with at least one strict inequality. Then, (b) would give $d(x_*,x)\leq d(x_*,q)+d(q,x)<d(x_*,w)+d(w,x)=d(x_*,x)$, a contradiction. Hence, $w\in[x_*,x]_d$.

(v) By (c), $z\neq w$ and none of the three atoms lies in $H_{w,z}$, so $\Danch(w;P)\leq P[H_{w,z}]=0$. Moreover, for any $q\neq x$, $H_{x,q}$ contains one of the two atoms $y,y'$. Otherwise, we would have $d(y,q)<d(y,x)$ and $d(y',q)<d(y',x)$, and (a) would give
$$
d(y,y')\leq d(y,q)+d(q,y')<d(y,x)+d(x,y')=d(y,y'),
$$
a contradiction. Thus, $P[H_{x,q}]\geq\frac14$ for every $q\neq x$, which yields $\Danch(x;P)\geq\frac14$.
\end{proof}


This lemma allows us to establish the following counterexamples to~($P_3$).

\begin{proposition}
\label{prop:P3-failures}
On each of the spaces
\begin{enumerate}
\item[{\rm (i)}] the flat torus $\R^2/14\Z^2$,
\item[{\rm (ii)}] the projective plane $\RP^2$, and 
\item[{\rm (iii)}] $\Sympp(2)$ equipped with the affine-invariant distance~\eqref{eq:spd-metric},
\end{enumerate}
there exist pairwise different points $x_*,y,y',x,w$ and~$z$ meeting Assumptions~(a)--(c) from Lemma~\ref{lem:P3-failures}. 
Consequently, $\Danch$ satisfies~$(P_2)$ but violates $(P_3)$ at~$
P
=
\frac14\delta_y
+
\frac12\delta_{x_*}
+
\frac14\delta_{y'}$.
\end{proposition}

\begin{proof}[Proof of Proposition~\ref{prop:P3-failures}]
(i) 
On $\M=\R^2/14\Z^2$, with $p(Y)=Y+14\Z^2$, put
\[
x_*=p(-1,-6),\quad y=p(4,0),\quad y'=p(-4,0),
\]
\[
x=p(7,0),\quad w=p(-4,-3),\quad z=p(-2,-2).
\]
Recall that
\[
d(p(A),p(B))
=\min_{k\in\Z^2}\|A-B-14k\|.
\]
In particular, if every coordinate of $A-B$
belongs to $[-7,7]$, then
$d(p(A),p(B))=\|A-B\|$.
First,
$$
d(y,y')=\min_{k\in\mathbb Z^2}\|(8,0)-14k\|=\min_{k_1\in\mathbb Z}|8-14k_1|
=6,
$$
and $d(y,x)=d(x,y')=3$.
Thus, $x\in[y,y']^m_d$. Therefore, Assumption~(a) is met.
Second, $d(x_*,x)=\sqrt{6^2+6^2}=6\sqrt2$ and $d(x_*,w)=d(w,x)=\sqrt{3^2+3^2}=3\sqrt2.$
Hence, $w\in[x_*,x]^m_d$. Thus, Assumption~(b) is satisfied.
Third,
\begin{align*}
&d(z,x_*)=\sqrt{1^2+4^2}<\sqrt{3^2+3^2}=d(w,x_*),\\
&d(z,y)=\sqrt{6^2+2^2}<\sqrt{6^2+3^2}=d(w,y),\\
&d(z,y')=\sqrt{2^2+2^2}<\sqrt{0^2+3^2}=d(w,y').
\end{align*}
Therefore, Assumption~(c) is met, too.
\vspace{3mm}

(ii) 
In $\RP^2$ with $d([u],[v])=\arccos(|\langle u,v\rangle|)$, $u,v\in\Sph^2$, put
\[
X_*=(0,-2,1)/\sqrt{5},\quad Y=(2,0,1)/\sqrt{5},\quad Y'=(-2,0,1)/\sqrt{5},
\]
\[
X=(1,0,0),\quad W=(1,-6,3)/\sqrt{46},\quad Z=(1,-7,4)/\sqrt{66},
\]
and $x_*=[X_*]$, $y=[Y]$, $y'=[Y']$, $x=[X]$, $w=[W]$, $z=[Z]$. 
First, $d(y,x)=d(x,y')=\arccos(2/\sqrt5)=:\alpha$ and $d(y,y')=\arccos(3/5)$. Since $\cos(2\alpha)=2(\cos\alpha)^2-1=3/5$ and $2\alpha\in[0,\pi]$, we get $d(y,x)+d(x,y')=2\alpha=d(y,y')$, so that Assumption~(a) is satisfied.
Second, put 
$$
\theta_1
:=
d(x_*,w)
=
\arccos\bigg( \frac{15}{\sqrt{46}\,\sqrt5} \bigg)
=
\arccos\bigg( \frac{3\sqrt{5}}{\sqrt{46}} \bigg)
\in
\Big[0,\frac{\pi}{2}\Big]
$$
and
$$
\theta_2
:=
d(w,x)
=
\arccos\bigg( \frac{1}{\sqrt{46}} \bigg)
\in
\Big[0,\frac{\pi}{2}\Big]
.
$$
Since $\sin\theta_1\geq0$, it follows that
\[
\cos\Big(\frac{\pi}{2}-\theta_1\Big)=\sin\theta_1=\sqrt{1-\frac{45}{46}}=\frac{1}{\sqrt{46}}=\cos\theta_2
.
\]
Since both $\frac{\pi}{2}-\theta_1$ and $\theta_2$ lie in $[0,\frac{\pi}{2}]$, this provides~$\theta_2=\frac{\pi}{2}-\theta_1$, hence $d(x_*,w)+d(w,x)=\pi/2=d(x_*,x)$. Thus, Assumption~(b) is met.
Third, $[Z]$ is strictly closer to $[V]$ than $[W]$ if and only if $|\langle V,Z\rangle|>|\langle V,W\rangle|$. Direct evaluation then shows that~$z$ is closer than~$w$ to~$x_*$, $y$, and $y'$. Therefore, Assumption~(c) is satisfied, too.
\vspace{3mm}

(iii) 
In~$\Sympp(2)$ with $d(A,B)=\|\log(A^{-1/2}BA^{-1/2})\|_F$, put
\[
x_*
=
\bigg(
\begin{array}{cc}
\frac4{\sqrt{13}} & 0\\0& \sqrt{13} 
\end{array}
\bigg)
,
\qquad
y
=
\frac18
\bigg(
\begin{array}{cc}
13&6\\6&4 
\end{array}
\bigg)
,
\qquad
y'
=
\frac18
\bigg(
\begin{array}{cc}
13&-6\\-6&4 
\end{array}
\bigg)
,
\]
and
\[
x=x_*^{-1},
\qquad
w=I,
\qquad
z_t
=
\bigg(
\begin{array}{cc}
e^t & 0\\0& 1
\end{array}
\bigg)
,
\]
where $t$ will be fixed later. 
First, direct multiplication gives~$x=y'x_*y$, hence~$xy^{-1}x=y'$ and
$
x^{1/2}y^{-1}x^{1/2}
=
x^{-1/2}y'x^{-1/2}
$.
Therefore, the congruence transformation
$A\mapsto x^{-1/2}Ax^{-1/2}$ 
sends $y$ to $x^{-1/2}yx^{-1/2}=:Y$,
$y'$ to $x^{1/2}y^{-1}x^{1/2}=Y^{-1}$,
and
$x$ to $I$.
Now,
\[
d(Y,I)=d(I,Y^{-1})
=
\|\log Y\|_F
\quad
\textrm{ and }
\quad
d(Y,Y^{-1})
=\|\log(Y^2)\|_F
=2\|\log Y\|_F
,
\]
hence
$d(Y,I)
=
d(I,Y^{-1})
=
\frac12d(Y,Y^{-1})
$.
Since $\Sympp(2)$ is uniquely geodesic,
$I$ is the geodesic midpoint of
$Y$ and $Y^{-1}$. Since this congruence   is an isometry of $\Sympp(2)$, $x$ is therefore the
geodesic midpoint of $y$ and $y'$,
which shows that Assumption~(a) is met.

We proceed similarly for Assumption~(b). Since
\[
d(I,x^{-1})=d(x^{-1},x^{-2})
=
\|\log x\|_F
\quad
\textrm{ and }
\quad
d(I,x^{-2})
=\|\log(x^2)\|_F
=2\|\log x\|_F
,
\]
hence
$d(I,x^{-1})
=
d(x^{-1},x^{-2})
=
\frac12d(I,x^{-2})$,
$x^{-1}$ is the geodesic midpoint of~$I$ and~$x^{-2}$. Since the congruence above sends
$w=I$ to~$x^{-1}$,
$x$ to~$I$, 
and
$x_*=x^{-1}$ to $x^{-2}$, 
we conclude that
$w$ is the geodesic midpoint of~$x$ and~$x_*$. 

It remains to show that Assumption~(c) holds. For every positive-definite matrix $A$, we have
\begin{equation}
\left.\frac{\mathrm d}{\mathrm dt}
\{d(z_t,A)\}^2\right|_{t=0}
=-2\tr(H\log A)
,
\qquad
\textrm{ with}
\quad
H
:=
\bigg(
\begin{array}{cc}
1 & 0\\0& 0
\end{array}
\bigg)
.
\label{eq:spd-first-variation}
\end{equation}
Using $\log(A^{-1})=-\log A$, this follows indeed from the differential of $X\mapsto \{d(X,A)\}^2$, which is $\xi\mapsto2\tr\bigl(X^{-1}\log(XA^{-1})\,\xi\bigr)$, $\xi\in\mathrm{Sym}(2)$ \citep[Eq.~(4.2)]{JeurisVandebrilVandereycken2012}, evaluated at $X=z_0=I$ in the direction $\xi=H$.
The eigenvalues of $y$ are $2$ and $1/8$,
with respective unit eigenvectors
$(2,1)^\top/\sqrt5$ and
$(1,-2)^\top/\sqrt5$. Hence, putting
\[
Q
=
\frac1{\sqrt5}
\bigg(
\begin{array}{cc}
2 & 1\\1& -2
\end{array}
\bigg)
,
\]
the spectral decomposition of~$y$ gives
$$
\log y
=
Q
\bigg(
\begin{array}{cc}
\log 2 & 0\\0& \log \tfrac18
\end{array}
\bigg)
Q^\top
=
\frac{\log2}{5}
\bigg(
\begin{array}{cc}
1 & 8\\8& -11
\end{array}
\bigg)
.
$$
Since $y'=SyS$ with $S=\diag(1,-1)$, we have
\[
\log y'
=S(\log y)S
=\frac{\log2}{5}
\bigg(
\begin{array}{cc}
1 & -8\\-8& -11
\end{array}
\bigg).
\]
Therefore,
\[
\tr(H\log y)=\tr(H\log y')=\frac{\log2}{5}>0
\quad
\textrm{ and }
\quad
\tr(H\log x_*)=\log\frac4{\sqrt{13}}>0.
\]
By~\eqref{eq:spd-first-variation}, all three squared-distance
derivatives are strictly negative. Hence, for sufficiently small
$t>0$, the point $z=z_t$ satisfies
$d(z,p)<d(I,p)$ for every $p\in\{x_*,y,y'\}$,
so that Assumption~(c) is met, too. The result follows.
\end{proof}


\section{Proofs for Section~\ref{sec:robustness}}
\label{supp:ProofSec6}

The proofs for this section combine the tail bound~(\ref{eq:anchored-tail-bound}) with the following result, which shows that adding mass cannot move the anchored medians out of an upper region of the clean law.

\begin{lemma}
\label{lem:localization}
Let $P,Q$ be Borel probability measures on $\M$, let $\varepsilon\geq0$ and $\theta\in\M$. Every $x\in\M$ with $\Danch(x;P+\varepsilon Q)\geq\Danch(\theta;P+\varepsilon Q)$
satisfies
\begin{equation}
\Danch(x;P)\geq\Danch(\theta;P)-\varepsilon.
\label{eq:localization}
\end{equation}
Consequently, 
every anchored median of $P+\varepsilon Q$ belongs, whatever $Q$, to the upper region $R_{\Danch(\theta;P)-\varepsilon}(P)$.
\end{lemma}

\begin{proof}[Proof of lemma~\ref{lem:localization}]
For every $y,z\in \M$ with~$y\neq z$, $$
P[H_{y,z}]
\leq
(P+\varepsilon Q)[H_{y,z}]
\leq
P[H_{y,z}]+\varepsilon
.
$$ 
Taking the infimum over $z$ shows that $\Danch(y;P)\leq\Danch(y;P+\varepsilon Q)\leq\Danch(y;P)+\varepsilon$. Hence, for 
$x$ as in the statement,
\[
\Danch(\theta;P)
\leq
\Danch(\theta;P+\varepsilon Q)
\leq
\Danch(x;P+\varepsilon Q)
\leq
\Danch(x;P)+\varepsilon
,
\]
which establishes~\eqref{eq:localization}. 
The second claim trivially follows.
\end{proof}

This lemma compares the clean depth of every point that is at least as deep as $\theta$ under the contaminated measure with the clean depth of $\theta$. Applied to the anchored medians of $P+\varepsilon Q$, and combined with the tail bound~(\ref{eq:anchored-tail-bound}), it yields Theorem~\ref{thm:maxbias}.

\begin{proof}[Proof of Theorem~\ref{thm:maxbias}]
Applying Lemma~\ref{lem:localization} with any
$\theta\in S(P)$ shows that every anchored median of
$P+\varepsilon Q$ belongs to $R_{m_P-\varepsilon}(P)$,
whatever $Q$, hence $B(\varepsilon;P)\leq r_\varepsilon$.
 
For $\theta\in S(P)$, let $\rho_\varepsilon(\theta)$ denote the inner infimum in the definition of $\rho_\varepsilon$, so that $\rho_\varepsilon=\inf_{\theta}\rho_\varepsilon(\theta)$. 
Since $\mathbb{P}[d(X,\theta)\geq\rho]\to0$ as $\rho\to\infty$ and $m_P-\varepsilon>0$, each $\rho_\varepsilon(\theta)$ is finite, and so is $\rho_\varepsilon$. Moreover, as $\rho\mapsto \mathbb{P}[d(X,\theta)\geq\rho]$ is nonincreasing, $\mathbb{P}[d(X,\theta)\geq\rho]<m_P-\varepsilon$ for every $\rho>\rho_\varepsilon(\theta)$. Let $x\in R_{m_P-\varepsilon}(P)$, $\theta\in S(P)$ and $\rho>\rho_\varepsilon(\theta)$. 
We show that $d(x,\theta)<2\rho$. Assume \emph{ad absurdum} that $d(x,\theta)\geq2\rho$. Then, $x\neq\theta$, so that~(\ref{eq:anchored-tail-bound}) gives
\[
\Danch(x;P)
\leq
\mathbb{P}[d(X,\theta)\geq\tfrac12d(x,\theta)]
\leq
\mathbb{P}[d(X,\theta)\geq\rho]
<
m_P-\varepsilon,
\]
which contradicts $x\in R_{m_P-\varepsilon}(P)$. Thus, $d(x,\theta)<2\rho$ for every
$\rho>\rho_\varepsilon(\theta)$.
Hence, $d(x,S(P))\leq d(x,\theta)\leq2\rho_\varepsilon(\theta)$ for every $\theta\in S(P)$. Taking the infimum over $\theta$ and then the supremum over $x$ gives $r_\varepsilon\leq2\rho_\varepsilon$.
\end{proof}

The monotonicity of the bias rests on the fact that adding mass at an anchored median keeps it an anchored median, and its largest value on the fact that a point carrying a mass at least equal to that of the clean law is always an anchored median.

\begin{lemma}
\label{lem:bias-max}
Let $P$ be a Borel probability measure on $\M$ with $S(P)\neq\varnothing$. Then, (i) 
$\varepsilon\mapsto B(\varepsilon;P)$ is nondecreasing;
(ii)
for every $\varepsilon\geq0$,
\[
B(\varepsilon;P)\leq B(1;P)=\sup_{z\in\M}d(z,S(P))
,
\]
with equality for every $\varepsilon\geq1$.
\end{lemma}

\begin{proof}[Proof of Lemma~\ref{lem:bias-max}]
(i)
Let $\mu$ be a finite Borel measure, $x\in S(\mu)$ and $c\geq0$. Every anchored cell $H_{x,z}$ contains $x$, so that $\Danch(x;\mu+c\delta_x)=\Danch(x;\mu)+c$, whereas $\Danch(y;\mu+c\delta_x)\leq\Danch(y;\mu)+c$ for every $y\in\M$. Hence, $x\in S(\mu+c\delta_x)$. Let now $0\leq\varepsilon'<\varepsilon$ with $\varepsilon>0$, and let $x\in S(P+\varepsilon'Q)$. With $Q''=\{\varepsilon'Q+(\varepsilon-\varepsilon')\delta_x\}/\varepsilon$, the measure $P+\varepsilon Q''=(P+\varepsilon'Q)+(\varepsilon-\varepsilon')\delta_x$ has $x$ as an anchored median. Every distance $d(x,S(P))$ entering $B(\varepsilon';P)$ thus also enters $B(\varepsilon;P)$, and $B(\varepsilon';P)\leq B(\varepsilon;P)$. 

(ii) The inequality $B(\varepsilon;P)\leq\sup_zd(z,S(P))$ is clear. Conversely, let $\varepsilon\geq1$ and $z\in\M$. For every~$w\neq z$, the anchored cell $H_{z,w}$ contains $z$, so that $\Danch(z;P+\varepsilon\delta_z)\geq\varepsilon\geq1$. For $y\neq z$, the cell $H_{y,z}$ does not contain $z$, so that $\Danch(y;P+\varepsilon\delta_z)\leq P[H_{y,z}]\leq1$. Hence, $z\in S(P+\varepsilon\delta_z)$, and 
$$
B(\varepsilon;P)\geq \sup_{z\in\M}\sup_{x\in S(P+\varepsilon\delta_z)}d(x,S(P))\geq \sup_{z\in \M}d(z,S(P)).
$$
This establishes the result.
\end{proof}

We can now prove Theorem~\ref{thm:breakdown}.

\begin{proof}[Proof of Theorem~\ref{thm:breakdown}]
Let $0\leq\varepsilon\leq1$ with $B(\varepsilon;P)=B(1;P)$, and let $0<\delta<B(1;P)=B(\varepsilon;P)$. Fix~$\theta\in S(P)$ arbitrarily. By definition of $B$, there exist a measure $Q$ and an anchored median $x$ of $P+\varepsilon Q$ with $d(x,S(P))>\delta$. By Lemma~\ref{lem:localization},
\[
m_P-\varepsilon
=
\Danch(\theta;P)-\varepsilon
\leq
\Danch(x;P)
\leq
\sup\big\{\Danch(y;P): d(y,S(P))\geq\delta\big\}
.
\]
Letting $\delta\nearrow B(1;P)$ gives $\varepsilon\geq m_P-D_\infty$, and, since $t\mapsto t/(1+t)$ is increasing, 
$$
\frac{\varepsilon}{1+\varepsilon}
\geq
\frac{m_P-D_\infty}{1+m_P-D_\infty}
.
$$
Taking the infimum over $\varepsilon$ gives the inequality on~$\mathrm{BP}_{\mathrm{add}}(P)$. We turn to the inequality on~$D_\infty$. If $d(x,S(P))\geq\delta>0$, then $d(x,\theta)\geq\delta$, and the tail bound~(\ref{eq:anchored-tail-bound}) with $\mu=\theta$ gives $\Danch(x;P)\leq P[d(X,\theta)\geq\delta/2]$.
Therefore,
$$
\sup\big\{\Danch(x;P): d(x,S(P)) \geq \delta\big\}
\leq 
\mathbb{P}[d(X,\theta)\geq \delta/2]
.
$$
By continuity of probability measures from above, taking
the limit as $\delta\nearrow B(1;P)$ yields
$
D_\infty
\leq 
\mathbb{P}[d(X,\theta)\geq B(1;P)/2]
$. Taking the infimum over $\theta\in S(P)$ provides the result.

Finally, let now $\M$ be unbounded. Since $B(1;P)=\sup_{z\in\M} d(z,S(P))>0$, not every point is an anchored median of $P$, so that $m_P=\Danch(\theta;P)>0$. Every $\theta'\in S(P)\setminus\{\theta\}$ then satisfies $\Danch(\theta;P)=\Danch(\theta';P)\leq \mathbb{P}[d(X,\theta)\geq\frac12d(\theta,\theta')]$ by~(\ref{eq:anchored-tail-bound}), which forces $d(\theta,\theta')$ to remain bounded when~$\theta'$ runs over~$S(P)$. Hence, $S(P)$ is bounded, which implies that $B(1;P)=\sup_zd(z,S(P))=\infty$. The inequality on~$D_\infty$ then gives $D_\infty=0$. 
\end{proof}


\section{Proofs for Section~\ref{sec:sample}}
\label{app:sample}

\begin{proof}[Proof of Theorem~\ref{thm:sample-geometries}]
In each of the ambient spaces listed in the theorem, $\M$ is Polish. The parameter space $T:=\{(a,b)\in\M^2:a\ne b\}$ is therefore standard Borel, since it is the complement of the closed diagonal in the Polish space~$\M^2$. Let $\mathcal F:=\{f_{a,b}:(a,b)\in T\}$ be the class of halfspace indicators, where 
$$
 f_{a,b}(y)
 :=
 \mathbb{I}[y\in H_{a,b}]
,\quad y\in\M.
$$
The map $(a,b,y)\mapsto f_{a,b}(y)$ is jointly Borel because
$$
 \{(a,b,y)\in T\times\M:f_{a,b}(y)=1\}
 =
 \{(a,b,y)\in T\times\M:d(y,a)-d(y,b)\leq0\},
$$
and the distance difference is continuous.
Fix then a positive integer $m$ and coefficients $c_1,\ldots,c_m\in\R$. To verify $P$-measurability of~$\mathcal{F}$ (see Definition~2.3.3 in \citealp{VanDerVaartWellner2023}), consider the map
$$
 (y_1,\ldots,y_m)
 \mapsto
 \sup_{(a,b)\in T}\left|\sum_{i=1}^m c_i f_{a,b}(y_i)\right|.
$$
For any $t\in\R$, its strict upper level set is the projection onto $\M^m$ of the set
$$
 \left\{((y_1,\ldots,y_m),(a,b))\in\M^m\times T:
 \left|\sum_{i=1}^m c_i f_{a,b}(y_i)\right|>t\right\}.
$$
This set is Borel by joint measurability of the indicators. Its projection is analytic and hence measurable with respect to the completion of $P^{\otimes m}$. This holds for every $m$ and every $c_1,\ldots,c_m$, so the indicator class associated with $\HH$ is $P$-measurable for every Borel probability measure $P$.
Finally, joint Borel measurability of $(a,b,y)\mapsto f_{a,b}(y)$ also implies that $(a,b)\mapsto P[H_{a,b}]=\int_\M f_{a,b}(y)\,P(dy)$ is Borel, by integration in $y$. Viewing $\sup_{H\in\HH}|P_n[H]-P[H]|$ as a function of the sample vector $(y_1,\ldots,y_n)$, its strict upper level set at $t$ is the projection onto $\M^n$ of the Borel set
$$
 \left\{((y_1,\ldots,y_n),(a,b))\in\M^n\times T:
 \left|\frac1n\sum_{i=1}^n f_{a,b}(y_i)-P[H_{a,b}]\right|>t\right\}.
$$
Thus, $\sup_{H\in\HH}|P_n[H]-P[H]|$ is measurable with respect to the completion of $P^{\otimes n}$.

If $\HH$ has finite VC dimension, the polynomial covering bound of \citet[Theorem~2.6.4]{VanDerVaartWellner2023}, combined with their maximal inequality \citep[Theorem~2.14.1 with $p=1$]{VanDerVaartWellner2023}, then gives
$$
 \sup_P\mathbb E_P\!\left[\sup_{H\in\HH}|P_n[H]-P[H]|\right]
 \leq \frac{C}{\sqrt n},
$$
where $C$ depends only on the VC dimension. The same covering bound verifies the entropy condition of \citet[Theorem~2.4.3]{VanDerVaartWellner2023}, yielding
$$
 \sup_{H\in\HH}|P_n[H]-P[H]|\to0
 \quad\text{almost surely for each }P.
$$

Let us show that the depth error 
$$
e_n(P):=\sup_{x\in\M}|D_n(x)-D(x)|
$$
 is also measurable on the completed sample space. Set $H_{x,x}=\M$, so that the infima defining $D(x)$ and $D_n(x)$ can both be taken over the fixed index set $\M$ (including $z=x$ adds a cell of probability one and leaves each infimum unchanged). 
For a sample vector $(y_1,\ldots,y_n)$, write $D_n(x;y_1,\ldots,y_n)$ for the corresponding empirical depth. For each fixed~$z$, the map
$$
 (y_1,\ldots,y_n,x)\mapsto
 \frac1n\sum_{i=1}^n \mathbb I[d(y_i,x)\leq d(y_i,z)]
$$
is upper semicontinuous because each term is the indicator of a closed set. For the same reason, if $x_k\to x$, then $\limsup_k\mathbb I[y\in H_{x_k,z}]\leq\mathbb I[y\in H_{x,z}]$ for every $y\in\M$. The reverse Fatou lemma therefore gives $\limsup_k P[H_{x_k,z}]\leq P[H_{x,z}]$. Taking infima over $z$ preserves upper semicontinuity, so $D_n(x;y_1,\ldots,y_n)$ is jointly Borel in $(y_1,\ldots,y_n,x)$ and $D(x)$ is Borel in $x$. For every $t\in\R$, the strict upper level set of $e_n(P)$ is consequently the projection onto $\M^n$ of the Borel set
$$
 \{(y_1,\ldots,y_n,x)\in\M^n\times\M:
       |D_n(x;y_1,\ldots,y_n)-D(x)|>t\}.
$$
This projection is analytic and hence measurable with respect to the completion of $P^{\otimes n}$. Thus, $e_n(P)$  is measurable. By \eqref{eq:sample-uniform-bound}, it therefore suffices to verify that $\HH$ has finite VC dimension on each of the stated ambient spaces.

In Euclidean space, $\HH$ is the class of affine halfspaces, which has finite VC dimension \citep[Problem~14 in Section~2.6]{VanDerVaartWellner2023}.
Taking traces or, more generally, pulling back a class through a fixed map cannot increase its VC dimension \citep[Lemma~2.6.19(v)]{VanDerVaartWellner2023}. On $\Sph^d$, the spherical distance gives $y\in H_{a,b}$ if and only if $\langle y,a-b\rangle\geq0$. Thus, the spherical halfspaces are traces of homogeneous halfspaces in $\R^{d+1}$ and have finite VC dimension.
On $\Hyp^d$, \eqref{eq:KleinHalfspace} identifies the metric halfspaces in Klein coordinates with traces of affine halfspaces on the open unit ball, so they too have finite VC dimension.
In projective space, using unit representatives, $[y]\in H_{[a],[b]}$ if and only if $\langle y,a\rangle^2\geq\langle y,b\rangle^2$. Under the map $[y]\mapsto yy^\top$, this is the linear inequality
$$
 \langle yy^\top,aa^\top-bb^\top\rangle_F
 =\tr[yy^\top(aa^\top-bb^\top)]
 =(y^\top a)^2-(y^\top b)^2\geq 0,
$$
where $\langle\cdot,\cdot\rangle_F$ denotes the Frobenius inner product. Choosing a basis identifies the space of symmetric $(d+1)\times(d+1)$ matrices with $\R^m$, where $m=(d+1)(d+2)/2$. The projective halfspaces are therefore pullbacks of homogeneous halfspaces in $\R^m$ and have finite VC dimension.

On the rectangular flat torus $\prod_{j=1}^d(\mathbb R/L_j\mathbb Z)$, we identify each point with its representative in $\prod_{j=1}^d[0,L_j)$. For $x$ and $y$ in this box, we have $|y_j-x_j|<L_j$ for every $j$, so that the shifts minimizing the quotient distance lie in $\{-1,0,1\}^d$, that is,
$$
\{d(x,y)\}^2=\min_{k\in\{-1,0,1\}^d}
\sum_{j=1}^d
\,
(y_j-x_j+k_jL_j)^2.
$$
Comparing two such minima gives
\begin{equation}
\label{interseccc}
H_{x,z}
=
\bigcup_{k\in\{-1,0,1\}^d}
\ 
\bigcap_{\ell\in\{-1,0,1\}^d}
\bigg\{
y:
\sum_{j=1}^d
(y_j-x_j+k_jL_j)^2
\leq
\sum_{j=1}^d
(y_j-z_j+\ell_jL_j)^2
\bigg\}.
\end{equation}
In each inequality, the terms $\sum_jy_j^2$ cancel, and the inequality reduces to
$$
2\sum_{j=1}^d
\big(z_j-x_j+(k_j-\ell_j)L_j\big)\,y_j
\leq
\sum_{j=1}^d
\big\{(z_j-\ell_jL_j)^2-(x_j-k_jL_j)^2\big\}.
$$
Each set in the intersection in~(\ref{interseccc}) is therefore the intersection of the box with a closed halfspace of $\mathbb R^d$. Closed halfspaces of $\mathbb R^d$ form a VC class, and a class whose members are obtained from members of a VC class by a fixed number of unions and intersections is again a VC class \citep[Lemma~2.6.19]{VanDerVaartWellner2023}. Since the number of sets involved is $9^d$ whatever $x$ and $z$, the class $\HH$ has finite VC dimension.

For $Y,A\in\Sympp(p)$, let $\lambda_1(Y,A)\leq\ldots\leq\lambda_p(Y,A)$ be  the generalized eigenvalues of $(A,Y)$ (that is the eigenvalues of $Y^{-1/2}AY^{-1/2}$), counted with multiplicity. They are positive and, since $\det(Y)\neq0$
and
$$
 \det(tY-A)=\det(Y)\prod_{j=1}^p\bigl(t-\lambda_j(Y,A)\bigr)
 ,
$$
they are the roots of $\det(tY-A)=0$, still counted with multiplicity.
The squared affine-invariant distance from $Y$ to $A$ is $\sum_{j=1}^p(\log\lambda_j(Y,A))^2$. Thus, $Y\in H_{A,B}$ if and only if
\begin{equation}
\label{eq:spd-membership}
 \sum_{j=1}^p\bigl(\log\lambda_j(Y,A)\bigr)^2
 \leq
 \sum_{j=1}^p\bigl(\log\lambda_j(Y,B)\bigr)^2.
\end{equation}
The finiteness of the VC dimension rests on notions from model theory, which we now recall. An \emph{exponential term} is an expression obtained from real variables and real constants by finitely many additions, multiplications and applications of the exponential function. A \emph{formula} is obtained from equations $s=t$ and inequalities $s<t$ or $s\leq t$ between exponential terms by finitely many applications of the logical connectives \textit{not}, \textit{and}, \textit{or} and of the quantifiers \textit{there exists} and \textit{for all}, the quantified variables ranging over~$\R$. A family $\mathcal C$ of subsets of $\R^m$ is \emph{uniformly definable in the real exponential field} if there is a formula $\varphi(x;y)$, with free variables $x=(x_1,\ldots,x_m)$ and $y=(y_1,\ldots,y_n)$, such that the members of $\mathcal C$ are the sets $\{x\in\R^m:\varphi(x;y)\text{ holds}\}$ as $y$ ranges over some subset of~$\R^n$.
Fix $p$. We show that the family of halfspaces $H_{A,B}$ is uniformly definable in the real exponential field, with $x$ the entries of~$Y$ and $y$ the entries of $A$ and~$B$. Let $\varphi(Y;A,B)$ be the formula asserting that $Y$ is symmetric with positive leading principal minors and that there exist reals $\lambda_1,\ldots,\lambda_p$, $\mu_1,\ldots,\mu_p$, $u_1,\ldots,u_p$ and $v_1,\ldots,v_p$ such that
$$
\begin{gathered}
\det(tY-A)=\det(Y)\prod_{j=1}^p(t-\lambda_j),
\qquad
\det(tY-B)=\det(Y)\prod_{j=1}^p(t-\mu_j),
\\
\lambda_1\leq\cdots\leq\lambda_p,
\qquad
\mu_1\leq\cdots\leq\mu_p,
\qquad
e^{u_j}=\lambda_j
\quad\text{and}\quad
e^{v_j}=\mu_j
\quad(j=1,\ldots,p),
\\
\sum_{j=1}^pu_j^2\leq\sum_{j=1}^pv_j^2,
\end{gathered}
$$
the first two identities holding coefficient by coefficient as polynomials in~$t$.
This is a formula in the above sense. Indeed, symmetry and the positivity of the leading principal minors are polynomial equations and inequalities in the entries of~$Y$, and they characterize $\Sympp(p)$. Moreover, the coefficients of $\det(tY-A)$ and of $\det(Y)\prod_j(t-\lambda_j)$ are polynomials in the entries of $Y$ and $A$ and in $\lambda_1,\ldots,\lambda_p$, so that the first identity amounts to $p+1$ polynomial equations, and similarly for the second. It remains to check that $\varphi(Y;A,B)$ holds if and only if $Y\in H_{A,B}$. Let $Y\in\Sympp(p)$. The reals $\lambda_j=\lambda_j(Y,A)$, $\mu_j=\lambda_j(Y,B)$, $u_j=\log\lambda_j(Y,A)$ and $v_j=\log\lambda_j(Y,B)$ satisfy the first two lines of the display, and they are the only ones. Indeed, the first identity states that $\lambda_1,\ldots,\lambda_p$ are the roots of $\det(tY-A)$ counted with multiplicity, so that the ordering forces $\lambda_j=\lambda_j(Y,A)$, and $e^{u_j}=\lambda_j$ then forces $u_j=\log\lambda_j(Y,A)$. The same argument applies to the $\mu_j$ and the~$v_j$. The last line of the display is therefore exactly~\eqref{eq:spd-membership}.
The real exponential field is \emph{o-minimal}, meaning that every set $\{x\in\R:\varphi(x;y)\text{ holds}\}$, for a formula $\varphi(x;y)$ with a single free variable $x$ besides $y=(y_1,\ldots,y_n)$ and for $y\in\R^n$, is a finite union of points and intervals \citep[Fact~1.11]{OnshuusQuiroz2015}. By Theorem~1.17 of the same reference, it follows that every family uniformly definable in the real exponential field has finite VC dimension. Hence, the metric halfspaces on $\Sympp(p)$ have finite VC dimension.

This establishes the expectation bound and the almost-sure convergence on the stated ambient spaces.
Finally, suppose that $P[C]=1$ in the setting of Corollary~\ref{cor:positive}. Almost surely, all observations belong to $C$. Applying the corollary to $P$ and $P_n$, the depth error vanishes off $C$, and on $C$ it agrees, via $\Psi$, with the depth error on $\Psi(C)$ for the transformed sample with law $\Psi_\#P$. The expectation bound and the almost-sure convergence follow from the corresponding results on the model space.
\end{proof}


\begin{proof}[Proof of Corollary~\ref{cor:sample-medians}]
Work on the almost sure event $e_n(P)\to0$. By definition of $e_n(P)$, we have $D(x)-e_n(P)\leq D_n(x)\leq D(x)+e_n(P)$ for every $x\in\M$. Taking suprema over~$x$ gives
$$
 m_P-e_n(P)\leq \max_{x\in\M}D_n(x)\leq m_P+e_n(P)
 ,
$$
hence 
$$
\bigg|
\max_{x\in\M}D_n(x)-m_P
\bigg|
\leq e_n(P)
\to 0
.
$$
In particular, 
\begin{equation}
\label{forMaxdn}
D(x_n)\geq D_n(x_n)-e_n(P)\geq m_P-2e_n(P)
\quad
\textrm{ for every }
x_n\in S(P_n)
.
\end{equation}

If $m_P=0$, then $S(P)=\M$ and the assertion about medians follows immediately. 
If $m_P>0$, then~(\ref{forMaxdn}) entails that all sample medians eventually belong to the set $R_{m_P/2}(P)$, which is compact by Proposition~\ref{prop:UpperSemicontinuity}. If 
$$
 \sup_{x\in S(P_n)}d(x,S(P))\nrightarrow 0
,
 $$
there would exist $\varepsilon>0$, a subsequence $(n_k)$ and points $x_k\in S(P_{n_k})$ satisfying $d(x_k,S(P))\geq\varepsilon$. Along a further subsequence, $x_k$ would converge to some $x$. Upper semicontinuity (Proposition~\ref{prop:UpperSemicontinuity}) would give $D(x)\geq\limsup_k D(x_k)=m_P$, so $x\in S(P)$. This contradicts $d(x_k,S(P))\geq\varepsilon$. 

Fix $\alpha>0$ such that
$ \varnothing\ne R_\alpha(P)=\overline{\{x\in\M:D(x)>\alpha\}}$. Thus, there exists $x_0\in\M$ with $D(x_0)>\alpha$. Since $D_n(x_0)\to D(x_0)$, we have $x_0\in R_\alpha(P_n)$ for all sufficiently large $n$. Therefore, $R_\alpha(P_n)$ is eventually nonempty. Moreover, whenever $e_n(P)<\alpha$, the uniform depth bound gives
\begin{equation}
\label{jsopp}
 R_{\alpha+e_n(P)}(P)\subseteq R_\alpha(P_n)\subseteq R_{\alpha-e_n(P)}(P).
\end{equation}
We claim that
\begin{equation}
\label{HaussD1}
 \sup_{x\in R_\alpha(P_n)}d(x,R_\alpha(P))\to0.
\end{equation}
If this convergence failed, there would exist $\varepsilon>0$, a subsequence $(n_k)$, and points $x_k\in R_\alpha(P_{n_k})$ with $d(x_k,R_\alpha(P))>\varepsilon$ for every $k$. For all sufficiently large $k$, we have $e_{n_k}(P)\leq\alpha/2$. By the right-hand inclusion in \eqref{jsopp}, it follows that $x_k\in R_{\alpha-e_{n_k}(P)}(P)\subseteq R_{\alpha/2}(P)$. Since $R_{\alpha/2}(P)$ is compact, we may pass to a further subsequence along which $x_k\to x$ for some $x\in R_{\alpha/2}(P)$. We also have $D(x_k)\geq\alpha-e_{n_k}(P)$, so upper semicontinuity yields
$$
 D(x)\geq\limsup_{k\to\infty}D(x_k)\geq\alpha.
$$
Thus, $x\in R_\alpha(P)$ and $d(x_k,R_\alpha(P))\leq d(x_k,x)\to0$, a contradiction.

Fix $\varepsilon>0$. By the closure assumption, the open balls of radius~$\varepsilon$ centered at points of $\{x\in\M:D(x)>\alpha\}$ cover $R_\alpha(P)$. Since $R_\alpha(P)$ is compact, finitely many such balls, with centers $z_1,\ldots,z_\ell$, suffice. Each center satisfies $D(z_j)>\alpha$, so $D_n(z_j)\to D(z_j)$ implies that all the centers belong to $R_\alpha(P_n)$ for all sufficiently large~$n$. Consequently,
$$
 \sup_{x\in R_\alpha(P)}d(x,R_\alpha(P_n))
 \leq \sup_{x\in R_\alpha(P)}\min_{j=1,\ldots,\ell}d(x,z_j)
 \leq\varepsilon.
$$
Since $\varepsilon>0$ was arbitrary,
$$
\sup_{x\in R_\alpha(P)}d(x,R_\alpha(P_n))
\to 0
.
$$
Jointly with~(\ref{HaussD1}), this proves the claimed convergence in Hausdorff distance.
\end{proof}


\begin{proof}[Proof of Proposition~\ref{prop:sample-growing-search}]
First, we show that $w\mapsto P[H_{x,w}]$ is upper semicontinuous on $\M\setminus\{x\}$. Let $w_k\to w$ in $\M\setminus\{x\}$. If $y\notin H_{x,w}$, then $d(y,x)>d(y,w)$, so continuity of the distance gives $d(y,x)>d(y,w_k)$ for all sufficiently large $k$. Thus, for every $y\in\M$,
$$
\limsup_{k\to\infty}
\mathbb I[y\in H_{x,w_k}]
\leq 
\mathbb I[y\in H_{x,w}].
$$
By the reverse Fatou lemma, $\limsup_{k\to\infty}P[H_{x,w_k}]\leq P[H_{x,w}]$, as required.

Fix $z\in\M\setminus\{x\}$. By density, there exists a sequence $(w_k)$ in $\mathcal Z_x$ such that $w_k\to z$. Upper semicontinuity gives
$$
 \inf_{w\in\mathcal Z_x}P[H_{x,w}]
 \leq \limsup_{k\to\infty}P[H_{x,w_k}]
 \leq P[H_{x,z}]
 ,
$$
so that taking the infimum over $z\in\M\setminus\{x\}$ yields
$$
 \inf_{w\in\mathcal Z_x}P[H_{x,w}]
 \leq D(x)
 .
$$
Since $\mathcal Z_x\subseteq\M\setminus\{x\}$, we obtain
$$
D(x)
=
 \inf_{w\in \M\setminus\{x\}}P[H_{x,w}]
\leq
 \inf_{w\in\mathcal Z_x}P[H_{x,w}]
 \leq D(x)
,
$$
hence $\inf_{w\in\mathcal Z_x}P[H_{x,w}]=D(x)$. Since $(z_j)_{j\geq1}$ enumerates $\mathcal Z_x$, it follows that \begin{equation}
\label{minPopu}
 \min_{j=1,\ldots,m}P[H_{x,z_j}]
 \to
 D(x)
 \quad\text{as }m\to\infty.
\end{equation}

For deterministic challengers, Hoeffding's inequality and a union bound give
$$
 \mathbb P\!\left[
   \max_{j=1,\ldots,m_n}|P_n[H_{x,z_j}]-P[H_{x,z_j}]|>t
 \right]
 \leq 
 2m_n\exp(-2nt^2)
$$
 for every $t>0$. Since $\log m_n=o(n)$, the right-hand side is summable in $n$ for every fixed $t>0$. For any positive integer~$k$, applying Borel--Cantelli at~$t=1/k$ ensures that, with probability one, there exists~$n_k$ such that
$$
\max_{j=1,\ldots,m_n}|P_n[H_{x,z_j}]-P[H_{x,z_j}]|
\leq
\frac1k
$$
for every~$n\geq n_k$. Since there are only countably many positive integers~$k$, these eventual bounds hold simultaneously for all~$k$ on an event of probability one. On this event, for every $\varepsilon>0$, choosing $k$ with $1/k<\varepsilon$ shows that the maximum is eventually less than~$\varepsilon$. Thus,
$$
\max_{j=1,\ldots,m_n}|P_n[H_{x,z_j}]-P[H_{x,z_j}]|\to 0
\quad\text{almost surely}.
$$
Since the absolute difference between two minima over the same index set is bounded by the largest termwise difference, we have
$$
\left|D_{n,m_n}(x)-\min_{j=1,\ldots,m_n}P[H_{x,z_j}]\right|
\leq \max_{j=1,\ldots,m_n}|P_n[H_{x,z_j}]-P[H_{x,z_j}]|
\to 0
\quad\text{almost surely}.
$$
Together with~(\ref{minPopu}) and $m_n\to\infty$, this gives $D_{n,m_n}(x)\to D(x)$ almost surely.

For random challengers, condition on the challenger sequence. By independence, the observations remain i.i.d.\ with law $P$. The deterministic argument thus gives convergence with conditional probability one for almost every realization of the challenger sequence, since the sequence is almost surely dense. Taking expectations of these conditional probabilities gives almost-sure convergence.
\end{proof}


\begin{proof}[Proof of Proposition~\ref{prop:sample-observed-challengers}]
For $n\geq2$, write $P_{n,-i}=(n-1)^{-1}\sum_{j\ne i}\delta_{X_j}$. Conditionally on~$X_i$, the cell $H_{x,X_i}$ is fixed and the other $n-1$ observations are independent with law~$P$. Hence, Hoeffding's inequality yields
$$
 \mathbb P\!\left[
   \big|P_{n,-i}[H_{x,X_i}]-P[H_{x,X_i}]\big|>t
   |X_i
 \right]\leq 2\exp\{-2(n-1)t^2\}
$$
for every $t>0$. Since $|P_n[H]-P_{n,-i}[H]|\leq1/n$ for every Borel set $H$, a union bound gives
$$
 \mathbb P\!\left[
   \max_{1\leq i\leq n}
   \big|P_n[H_{x,X_i}]-P[H_{x,X_i}]\big|>t+1/n
 \right]\leq 2n\exp\{-2(n-1)t^2\}
$$
for every $t>0$. The right-hand side is summable in $n$ for every $t>0$. The same Borel--Cantelli argument as in the proof of Proposition~\ref{prop:sample-growing-search} then shows that 
$$
\max_{1\leq i\leq n}
       \big|P_n[H_{x,X_i}]-P[H_{x,X_i}]\big|
 \to0
 \quad\text{almost surely}
.
$$
Since the absolute difference between two minima over the same index set is bounded by the largest termwise difference, it follows that
$$
 \left|\widetilde D_n(x)-\min_{1\leq i\leq n}P[H_{x,X_i}]\right|
 \leq\max_{1\leq i\leq n}
       \big|P_n[H_{x,X_i}]-P[H_{x,X_i}]\big|
 \to0
\quad\text{almost surely}.
$$
The variables $P[H_{x,X_i}]$ are independent and identically distributed, so their running minimum converges almost surely to their essential infimum, which proves \eqref{eq:sample-observed-limit}. 

Since $P[H_{x,z}]\geq D(x)$ for every $z\in\M$, including $z=x$ when defining~$H_{x,x}=\M$, this essential infimum equals $D(x)$ precisely under \eqref{eq:sample-near-optimal}.
Finally, assume that $C:=\supp(P)$ is localizing. Then,
\begin{equation}
    \label{tousefinnn}
D(x)=\inf_{z\in C}P[H_{x,z}]
,
\end{equation}
where we still use the convention $H_{x,x}=\M$; for~$x\in C$, this directly follows from  Proposition~\ref{prop:localization}, whereas for~$x\notin C$, this results from
$\Danch(x;P)\leq \inf_{z\in C}P[H_{x,z}]\leq P[H_{x,q}]=P[H_{x,q}\cap C]=0$, where~$q$ is as in~(\ref{eq:domination-convex}). Fix then $t>0$ and let $U_t:=\{z\in\M:P[H_{x,z}]<D(x)+t\}$. By~\eqref{tousefinnn}, $U_t$ intersects~$C$. The map $z\mapsto P[H_{x,z}]$ is upper semicontinuous on~$\M\setminus\{x\}$ (see the proof of Proposition~\ref{prop:sample-growing-search}), and it is also upper semicontinuous at~$x$ since $P[H_{x,x}]=1$. Thus, $U_t$ is open. Since $C=\supp(P)$, we have $P[U_t]>0$, which yields~\eqref{eq:sample-near-optimal}.
\end{proof}





\putbib
\end{bibunit}

\fi

\begin{thebibliography}{26}
\providecommand{\natexlab}[1]{#1}
\providecommand{\url}[1]{\texttt{#1}}
\expandafter\ifx\csname urlstyle\endcsname\relax
  \providecommand{\doi}[1]{doi: #1}\else
  \providecommand{\doi}{doi: \begingroup \urlstyle{rm}\Url}\fi

\bibitem[Bingham et~al.(2009)Bingham, Nordman, and
  Vardeman]{BinghamNordmanVardeman2009}
M.~A. Bingham, D.~J. Nordman, and S.~B. Vardeman.
\newblock Modeling and inference for measured crystal orientations and a
  tractable class of symmetric distributions for rotations in three dimensions.
\newblock \emph{Journal of the American Statistical Association}, 104\penalty0
  (488):\penalty0 1385--1397, 2009.

\bibitem[Bingham et~al.(2010)Bingham, Lograsso, and
  Laabs]{BinghamLograssoLaabs2010}
M.~A. Bingham, B.~K. Lograsso, and F.~C. Laabs.
\newblock A statistical analysis of the variation in measured crystal
  orientations obtained through electron backscatter diffraction.
\newblock \emph{Ultramicroscopy}, 110\penalty0 (10):\penalty0 1312--1319, 2010.

\bibitem[Carrizosa(1996)]{Carrizosa1996}
E.~Carrizosa.
\newblock A characterization of halfspace depth.
\newblock \emph{Journal of Multivariate Analysis}, 58\penalty0 (1):\penalty0
  21--26, 1996.

\bibitem[Chen and Tyler(2002)]{ChenTyler2002}
Z.~Chen and D.~E. Tyler.
\newblock The influence function and maximum bias of {Tukey}'s median.
\newblock \emph{The Annals of Statistics}, 30\penalty0 (6):\penalty0
  1737--1759, 2002.

\bibitem[Cholaquidis et~al.(2023)Cholaquidis, Fraiman, and
  Moreno]{CholaquidisEtAl2023}
A.~Cholaquidis, R.~Fraiman, and L.~Moreno.
\newblock Level sets of depth measures in abstract spaces.
\newblock \emph{TEST}, 32\penalty0 (3):\penalty0 942--957, 2023.

\bibitem[Dai and Lopez-Pintado(2023)]{DaiLopezPintado2023}
X.~Dai and S.~Lopez-Pintado.
\newblock {Tukey}'s depth for object data.
\newblock \emph{Journal of the American Statistical Association}, 118\penalty0
  (543):\penalty0 1760--1772, 2023.

\bibitem[Donoho and Gasko(1992)]{DonohoGasko1992}
D.~L. Donoho and M.~Gasko.
\newblock Breakdown properties of location estimates based on halfspace depth
  and projected outlyingness.
\newblock \emph{The Annals of Statistics}, 20\penalty0 (4):\penalty0
  1803--1827, 1992.

\bibitem[Dunster et~al.(2018)Dunster, de~la Iglesia, Ben-Hamo, Nave, Fleischer,
  Panda, and de~la Iglesia]{DunsterEtAl2018}
G.~P. Dunster, L.~de~la Iglesia, M.~Ben-Hamo, C.~Nave, J.~G. Fleischer,
  S.~Panda, and H.~O. de~la Iglesia.
\newblock {Sleepmore} in {Seattle}: Later school start times are associated
  with more sleep and better performance in high school students.
\newblock \emph{Science Advances}, 4\penalty0 (12):\penalty0 eaau6200, 2018.

\bibitem[Dyckerhoff and Mozharovskyi(2016)]{DyckerhoffMozharovskyi2016}
R.~Dyckerhoff and P.~Mozharovskyi.
\newblock Exact computation of the halfspace depth.
\newblock \emph{Computational Statistics \& Data Analysis}, 98:\penalty0
  19--30, 2016.

\bibitem[Dyckerhoff and Nagy(2025)]{DyckerhoffNagy2025}
R.~Dyckerhoff and S.~Nagy.
\newblock Exact computation of angular halfspace depth.
\newblock \emph{Statistics and Computing}, 35:\penalty0 173, 2025.

\bibitem[Fraiman et~al.(2019)Fraiman, Gamboa, and Moreno]{FraimanEtAl2019}
R.~Fraiman, F.~Gamboa, and L.~Moreno.
\newblock Connecting pairwise geodesic spheres by depth: {DCOPS}.
\newblock \emph{Journal of Multivariate Analysis}, 169:\penalty0 81--94, 2019.

\bibitem[Geenens et~al.(2023)Geenens, Nieto-Reyes, and
  Francisci]{GeenensEtAl2023}
G.~Geenens, A.~Nieto-Reyes, and G.~Francisci.
\newblock Statistical depth in abstract metric spaces.
\newblock \emph{Statistics and Computing}, 33:\penalty0 46, 2023.

\bibitem[He and Simpson(1992)]{HeSimpson1992}
X.~He and D.~G. Simpson.
\newblock Robust direction estimation.
\newblock \emph{The Annals of Statistics}, 20\penalty0 (1):\penalty0 351--369,
  1992.

\bibitem[Liu(1990)]{Liu1990}
R.~Y. Liu.
\newblock On a notion of data depth based on random simplices.
\newblock \emph{The Annals of Statistics}, 18\penalty0 (1):\penalty0 405--414,
  1990.

\bibitem[Liu and Singh(1992)]{LiuSingh1992}
R.~Y. Liu and K.~Singh.
\newblock Ordering directional data: Concepts of data depth on circles and
  spheres.
\newblock \emph{The Annals of Statistics}, 20\penalty0 (3):\penalty0
  1468--1484, 1992.

\bibitem[Marron and Alonso(2014)]{MarronAlonso2014}
J.~S. Marron and A.~M. Alonso.
\newblock Overview of object oriented data analysis.
\newblock \emph{Biometrical Journal}, 56\penalty0 (5):\penalty0 732--753, 2014.

\bibitem[Nagy and Laketa(2025)]{NagyLaketa2025}
S.~Nagy and P.~Laketa.
\newblock Theoretical properties of angular halfspace depth.
\newblock \emph{Bernoulli}, 31\penalty0 (2):\penalty0 1007--1031, 2025.

\bibitem[Ratcliffe(2019)]{Ratcliffe2019}
J.~G. Ratcliffe.
\newblock \emph{Foundations of Hyperbolic Manifolds}, volume 149 of
  \emph{Graduate Texts in Mathematics}.
\newblock Springer, Cham, 3rd edition, 2019.

\bibitem[Rousseeuw and Ruts(1999)]{RousseeuwRuts1999}
P.~J. Rousseeuw and I.~Ruts.
\newblock The depth function of a population distribution.
\newblock \emph{Metrika}, 49\penalty0 (3):\penalty0 213--244, 1999.

\bibitem[Rousseeuw and Struyf(2004)]{RousseeuwStruyf2004}
P.~J. Rousseeuw and A.~Struyf.
\newblock Characterizing angular symmetry and regression symmetry.
\newblock \emph{Journal of Statistical Planning and Inference}, 122\penalty0
  (1--2):\penalty0 161--173, 2004.

\bibitem[Stanfill et~al.(2014)Stanfill, Hofmann, and
  Genschel]{StanfillEtAl2014}
B.~Stanfill, H.~Hofmann, and U.~Genschel.
\newblock rotations: An {R} package for {$\mathrm{SO}(3)$} data.
\newblock \emph{The R Journal}, 6\penalty0 (1):\penalty0 68--78, 2014.

\bibitem[Tukey(1975)]{Tukey1975}
J.~W. Tukey.
\newblock Mathematics and the picturing of data.
\newblock In \emph{Proceedings of the International Congress of Mathematicians,
  Vancouver, 1974}, volume~2, pages 523--531, Montreal, 1975. Canadian
  Mathematical Congress.

\bibitem[Virta(2026)]{Virta2026}
J.~Virta.
\newblock Spatial depth for data in metric spaces.
\newblock \emph{Scandinavian Journal of Statistics}, 53\penalty0 (2):\penalty0
  684--711, 2026.

\bibitem[Zamanifarizhandi and Virta(2026)]{ZamanifarizhandiVirta2026}
V.~Zamanifarizhandi and J.~Virta.
\newblock Metric {Oja} depth, new statistical tool for estimating the most
  central objects.
\newblock \emph{Computational Statistics \& Data Analysis}, 224:\penalty0
  108447, 2026.

\bibitem[Zuo and Serfling(2000{\natexlab{a}})]{ZuoSerfling2000}
Y.~Zuo and R.~Serfling.
\newblock General notions of statistical depth function.
\newblock \emph{The Annals of Statistics}, 28\penalty0 (2):\penalty0 461--482,
  2000{\natexlab{a}}.

\bibitem[Zuo and Serfling(2000{\natexlab{b}})]{ZuoSerfling2000Symmetry}
Y.~Zuo and R.~Serfling.
\newblock On the performance of some robust nonparametric location measures
  relative to a general concept of multivariate symmetry.
\newblock \emph{Journal of Statistical Planning and Inference}, 84\penalty0
  (1--2):\penalty0 55--79, 2000{\natexlab{b}}.

\end{thebibliography}


\begin{thebibliography}{13}
\providecommand{\natexlab}[1]{#1}
\providecommand{\url}[1]{\texttt{#1}}
\expandafter\ifx\csname urlstyle\endcsname\relax
  \providecommand{\doi}[1]{doi: #1}\else
  \providecommand{\doi}{doi: \begingroup \urlstyle{rm}\Url}\fi

\bibitem[Ba{\v{c}}{\'a}k(2014)]{Bacak2014}
M.~Ba{\v{c}}{\'a}k.
\newblock \emph{Convex Analysis and Optimization in {Hadamard} Spaces},
  volume~22 of \emph{De Gruyter Series in Nonlinear Analysis and Applications}.
\newblock De Gruyter, Berlin, 2014.

\bibitem[Beem(1975)]{Beem1975}
J.~K. Beem.
\newblock Pseudo-{Riemannian} manifolds with totally geodesic bisectors.
\newblock \emph{Proceedings of the American Mathematical Society}, 49\penalty0
  (1):\penalty0 212--215, 1975.

\bibitem[Dai and Lopez-Pintado(2023)]{DaiLopezPintado2023}
X.~Dai and S.~Lopez-Pintado.
\newblock {Tukey}'s depth for object data.
\newblock \emph{Journal of the American Statistical Association}, 118\penalty0
  (543):\penalty0 1760--1772, 2023.

\bibitem[Danzer et~al.(1963)Danzer, Gr{\"u}nbaum, and Klee]{DGK1963}
L.~Danzer, B.~Gr{\"u}nbaum, and V.~Klee.
\newblock {Helly}'s theorem and its relatives.
\newblock In V.~Klee, editor, \emph{Convexity}, volume~7 of \emph{Proceedings
  of Symposia in Pure Mathematics}, pages 101--180. American Mathematical
  Society, Providence, RI, 1963.

\bibitem[Jeuris et~al.(2012)Jeuris, Vandebril, and
  Vandereycken]{JeurisVandebrilVandereycken2012}
B.~Jeuris, R.~Vandebril, and B.~Vandereycken.
\newblock A survey and comparison of contemporary algorithms for computing the
  matrix geometric mean.
\newblock \emph{Electronic Transactions on Numerical Analysis}, 39:\penalty0
  379--402, 2012.

\bibitem[Lee(2018)]{Lee2018}
J.~M. Lee.
\newblock \emph{Introduction to {Riemannian} Manifolds}, volume 176 of
  \emph{Graduate Texts in Mathematics}.
\newblock Springer, Cham, 2nd edition, 2018.

\bibitem[Lim et~al.(2019)Lim, Sepulchre, and Ye]{LimSepulchreYe2019}
L.-H. Lim, R.~Sepulchre, and K.~Ye.
\newblock Geometric distance between positive definite matrices of different
  dimensions.
\newblock \emph{IEEE Transactions on Information Theory}, 65\penalty0
  (9):\penalty0 5401--5405, 2019.

\bibitem[Moakher(2005)]{Moakher2005}
M.~Moakher.
\newblock A differential geometric approach to the geometric mean of symmetric
  positive-definite matrices.
\newblock \emph{SIAM Journal on Matrix Analysis and Applications}, 26\penalty0
  (3):\penalty0 735--747, 2005.

\bibitem[Onshuus and Quiroz(2015)]{OnshuusQuiroz2015}
A.~Onshuus and A.~J. Quiroz.
\newblock Metric entropy estimation using o-minimality theory.
\newblock \emph{ALEA, Latin American Journal of Probability and Mathematical
  Statistics}, 12:\penalty0 955--970, 2015.

\bibitem[Ratcliffe(2019)]{Ratcliffe2019}
J.~G. Ratcliffe.
\newblock \emph{Foundations of Hyperbolic Manifolds}, volume 149 of
  \emph{Graduate Texts in Mathematics}.
\newblock Springer, Cham, 3rd edition, 2019.

\bibitem[Rockafellar(1970)]{Rockafellar1970}
R.~T. Rockafellar.
\newblock \emph{Convex Analysis}, volume~28 of \emph{Princeton Mathematical
  Series}.
\newblock Princeton University Press, Princeton, NJ, 1970.

\bibitem[Tumpach and Larotonda(2024)]{TumpachLarotonda2024}
A.~B. Tumpach and G.~Larotonda.
\newblock Totally geodesic submanifolds in the manifold {SPD} of symmetric
  positive-definite real matrices.
\newblock \emph{Information Geometry}, 7:\penalty0 913--942, 2024.

\bibitem[van~der Vaart and Wellner(2023)]{VanDerVaartWellner2023}
A.~W. van~der Vaart and J.~A. Wellner.
\newblock \emph{Weak Convergence and Empirical Processes: With Applications to
  Statistics}.
\newblock Springer, Cham, 2nd edition, 2023.

\end{thebibliography}
\end{document}